\documentclass[11pt,a4paper]{article}
\usepackage[T1]{fontenc}
\usepackage{lmodern}
\usepackage[utf8]{inputenc}
\usepackage[margin=2.7cm]{geometry}
\usepackage{amsmath,amssymb,amsthm,mathtools}
\usepackage{booktabs}
\usepackage{enumitem}
\usepackage{xcolor}
\usepackage[colorlinks,linkcolor=blue!50!black,citecolor=blue!50!black,urlcolor=blue!50!black]{hyperref}

\newtheorem{theorem}{Theorem}[section]
\newtheorem{lemma}[theorem]{Lemma}
\newtheorem{proposition}[theorem]{Proposition}
\newtheorem{corollary}[theorem]{Corollary}

\theoremstyle{definition}

\newtheorem{assumption}{Assumption}

\theoremstyle{remark}
\newtheorem{remark}[theorem]{Remark}
\numberwithin{equation}{section}
\theoremstyle{definition}
\newtheorem{fact}{Input}
\theoremstyle{plain}

\newcommand{\R}{\mathbb{R}}

\newcommand{\PP}{\mathbb{P}}
\newcommand{\EE}{\mathbb{E}}
\newcommand{\Sd}{\mathbb{S}^{d-1}}
\newcommand{\cH}{\mathcal{H}}
\newcommand{\Hone}{\textup{(H1)}}
\newcommand{\Htwo}{\textup{(H2)}}
\newcommand{\Htwop}{\textup{(H2$'$)}}
\newcommand{\Hthree}{\textup{(H3)}}
\newcommand{\CH}{\textup{(CH)}}
\newcommand{\Cone}{\textup{(C1)}}
\newcommand{\Ctwo}{\textup{(C2)}}
\newcommand{\Cthree}{\textup{(C3)}}
\newcommand{\cS}{\mathcal{S}}
\newcommand{\cU}{\mathcal{U}}
\newcommand{\cT}{\mathcal{T}}
\newcommand{\ind}{\mathbf{1}}
\newcommand{\eps}{\varepsilon}
\newcommand{\sca}[2]{\langle #1,#2\rangle}
\newcommand{\norm}[1]{\lVert #1\rVert}
\newcommand{\abs}[1]{\lvert #1\rvert}
\newcommand{\Lam}{\Lambda_n}
\newcommand{\Om}{\Omega_n}
\newcommand{\En}{E_n}
\newcommand{\Kn}{K_n}
\newcommand{\Rn}{R_n}
\providecommand{\cD}{\mathcal D}\providecommand{\cG}{\mathcal G}\providecommand{\cC}{\mathcal C}\providecommand{\cE}{\mathcal E}\providecommand{\cN}{\mathcal N}
\providecommand{\LL}{\log\log}\providecommand{\Phibar}{\bar\Phi}\providecommand{\Poi}{\mathrm{Poi}}
\newcommand{\MSW}{\mathrm{MSW}}

\title{Bahadur--Kiefer theory for the sliced quantile process}
\author{Adil Ahidar-Coutrix\thanks{Complex Systems and Interactions Research Center, \'Ecole Centrale Casablanca.\newline
E-mail: \href{mailto:adil.ahidar-coutrix@centrale-casablanca.ma}{\texttt{adil.ahidar-coutrix@centrale-casablanca.ma}}}}
\date{5 December 2026}

\begin{document}
\emergencystretch=3em
\maketitle
\sloppy

\begin{abstract}
We establish Bahadur--Kiefer bounds for empirical directional quantiles in $\R^d$, uniformly over directions and
all probability levels in $(0,1)$. We study the probability-scale remainder, which compares the probability content
of an empirical projection quantile with the half-space empirical process. Under continuity of the projected
distributions alone, we obtain finite-sample bounds with explicit dimension dependence, without density or moment
assumptions. In fixed dimension, the optimal almost-sure rate is $n^{-1/4}(\log n)^{1/2}(\log\log n)^{1/4}$.

Our main result identifies the exact constants for distributions with bounded connected support. If the sampling law
has a bounded density, continuous and positive on a bounded connected open set carrying full probability, and the
directions form a compact embedded $C^1$ manifold of dimension $k$, the self-normalised remainder converges in
probability to $\sqrt{k+1}$, and its almost-sure limsup at the above rate equals $2^{-1/4}\sqrt{k+1}$. Both results
hold over the full level range $(0,1)$. The constants therefore depend on the intrinsic dimension of the direction
family. Fixed finite direction sets retain the one-dimensional constants.

The proof combines a deterministic reduction to empirical increments over small-probability slabs, sharp covering
estimates, and a conditional second-moment construction that yields matching lower bounds. We also derive
quantile-scale bounds under local regularity assumptions on the projected distributions.
\end{abstract}

\section{Introduction}\label{sec:intro}
Let $X,X_1,X_2,\dots$ be independent random vectors in $\R^d$ with common law $P$. For a direction $u\in\Sd$, let $F_u$ be the distribution function of
the projection $\sca Xu$. For $\alpha\in(0,1)$, let $Q(u,\alpha)$ be the $\alpha$-quantile of $F_u$ and $Q_n(u,\alpha)$
the corresponding empirical quantile. Directional quantiles describe a multivariate law through its one-dimensional
projections. Their envelopes are closely related to the regions of Tukey's halfspace depth~\cite{Tuk75,KM12,KZ16}.
Directional quantiles also enter the quantile representations of sliced Wasserstein distances~\cite{RPDB12,BRPP15}
(see Remark~\ref{rem:msw} for the trimmed case). This paper studies Bahadur--Kiefer approximations for directional
quantiles. Our primary object is the probability-scale remainder, which we control uniformly over directions and all
levels in $(0,1)$. We also derive bounds for the density-weighted quantile remainder on trimmed level ranges.

Strong laws and laws of the iterated logarithm for empirical
halfspace depth-trimmed regions have been established in~\cite{IMT25}. Measure transportation provides an alternative
notion of multivariate quantile, for which consistency and convergence rates of empirical quantile maps have been
investigated in~\cite{HdBCM21,GS22}. For sliced Wasserstein distances, convergence rates, confidence intervals and
limit laws have been studied in~\cite{MBW22,NSGK22,XNW22}.

In dimension one, Bahadur~\cite{Bah66} showed that a sample quantile admits a linear approximation in terms of the
empirical distribution function at the true quantile. Kiefer determined the exact order of the remainder,
first at a fixed level~\cite{Kie67} and then uniformly in the level~\cite{Kie70}. For a uniform sample on $(0,1)$,
with empirical and quantile processes $\mathbb U_n$ and $\mathbb V_n$,
\begin{equation}\label{eq:kiefer}
\begin{aligned}
\limsup_{n\to\infty}\frac{n^{1/4}\,\norm{\mathbb U_n+\mathbb V_n}_{(0,1)}}{(\log n)^{1/2}(\log\log n)^{1/4}}&=2^{-1/4}\quad\text{a.s.},\\[6pt]
\frac{n^{1/4}\,\norm{\mathbb U_n+\mathbb V_n}_{(0,1)}}{(\log n)^{1/2}\,\norm{\mathbb U_n}_{(0,1)}^{1/2}}&\xrightarrow[n\to\infty]{\mathrm{a.s.}}1.
\end{aligned}
\end{equation}
The first assertion is due to Kiefer~\cite{Kie70}. Kiefer proved the second in probability. Its almost-sure form
follows from the upper bound of Shorack~\cite{Sho82} and the lower bound of Deheuvels and Mason~\cite{DM90}, and
Einmahl~\cite{Ein96} gave a short and elementary proof. A classical route to the upper bounds goes through the
oscillation modulus of the uniform empirical process~\cite{Stu82}. Up to a term of order $n^{-1/2}$, the remainder is
an empirical-process increment between the true and the empirical quantile. Bahadur--Kiefer
representations have since been obtained in other settings, including the empirical copula process~\cite{Deh09} and
time-dependent quantile processes~\cite{KM18}.

For directional quantiles, the remainder is indexed by a direction and a level. Let $\En(u,\alpha)$ be the centred and
scaled empirical measure of the half-space $\{x:\sca xu\le Q(u,\alpha)\}$. The probability-scale remainder
$\Kn(u,\alpha)$, defined in~\eqref{eq:Kn}, compares the fluctuation of $F_u(Q_n(u,\alpha))$ around $\alpha$ with its
linear approximation $-\En(u,\alpha)$. In each fixed direction with continuous projection, the probability
transformation identifies this remainder with $\mathbb U_n+\mathbb V_n$ (Lemma~\ref{lem:onedir}). Ahidar-Coutrix and
Berthet~\cite{AB16} established a functional central limit theorem and Bahadur--Kiefer upper bounds for directional
quantiles on trimmed level ranges under regularity assumptions on the projected distributions. Their approach
controls slabs (regions between parallel hyperplanes) through their geometric width. Kuelbs and Zinn~\cite{KZ16}
obtain a quantile central limit theorem indexed by directions and levels under density assumptions.

Two questions arise. The first is what bounds hold under continuity of the projections alone, uniformly over all levels and with
explicit dependence on the dimension. The second is how the family of directions affects the exact constants
in~\eqref{eq:kiefer}.

For the first question, we measure slabs by their $P$-mass. Proposition~\ref{prop:det} bounds $\Kn$, for every
sample, by the oscillation of the half-space empirical process over slabs of small mass. For laws charging no
hyperplane, this gives a finite-sample bound uniform over all directions and all levels in $(0,1)$, with explicit
dependence on $d$ and without density or moment assumptions (Theorem~\ref{thm:prob}). In fixed dimension, it yields
the optimal almost-sure rate $n^{-1/4}(\log n)^{1/2}(\log\log n)^{1/4}$, with normalised almost-sure limsup between
$2^{-1/4}$ and $C\sqrt d$ (Corollary~\ref{cor:as}). When the dimension grows with $n$, the supremum of the remainder
over directions and levels is $o_\PP(\sqrt{d_n})$ whenever $d_n\log^2n=o(n)$ (Corollary~\ref{cor:highdim}).

Our main result answers the second question for laws with bounded connected support. Suppose that $P$ has a bounded
Lebesgue density, continuous and positive on a bounded connected open set of full mass, and that the directions form a
non-empty compact embedded $C^1$ submanifold $\cU$ of $\Sd$ of dimension $k\in\{1,\dots,d-1\}$, with or without
boundary. Then
\[
\begin{aligned}
\frac{n^{1/4}\,\norm{\Kn}_{\cU\times(0,1)}}{(\log n)^{1/2}\,\norm{\En}_{\cU\times(0,1)}^{1/2}}&\xrightarrow[n\to\infty]{\PP}\sqrt{k+1},\\[6pt]
\limsup_{n\to\infty}\frac{n^{1/4}\,\norm{\Kn}_{\cU\times(0,1)}}{(\log n)^{1/2}(\log\log n)^{1/4}}&=2^{-1/4}\sqrt{k+1}\quad\text{a.s.}
\end{aligned}
\]
Both assertions hold over the full level range $(0,1)$ (Theorem~\ref{thm:sharp}). Taking the supremum over a $k$-dimensional family of directions preserves the classical
Bahadur--Kiefer rate and multiplies both one-dimensional constants by $\sqrt{k+1}$. For every law and direction family
satisfying the hypotheses, this factor depends only on the intrinsic dimension $k$ of the direction family, not on the
sampling law or on the ambient dimension. For the full sphere, $k=d-1$ and the factor is $\sqrt d$. A fixed finite set
of directions retains the one-dimensional constants, with almost-sure convergence also in the self-normalised
statement (Proposition~\ref{prop:finite}). Outside the class covered by the main theorem, the constants may differ. The line-supported example in Remark~\ref{rem:line} retains the one-dimensional constants despite a
positive-dimensional direction family.

The directional factor is obtained from sharp covering and packing estimates for small-probability slabs.
Section~\ref{sec:proofoutline} outlines the argument. These estimates connect the argument with classical oscillation results, including Stute's treatment of
rectangles~\cite{Stu84} and Alexander's results for empirical processes indexed by Vapnik--Chervonenkis
classes~\cite{Ale87}. The matching lower bound must additionally account for the dependence between the empirical
quantile endpoints and the local empirical increments. We handle this dependence through a conditional construction
based on the sample points outside a small reference slab, followed by Poissonisation and a second-moment argument.
The corresponding dependence in dimension one is treated in~\cite{DM90,Ein96}.

We also obtain bounds for the density-weighted quantile remainder on trimmed level ranges, under local regularity and
positivity assumptions on the projected distributions (Theorem~\ref{thm:quant}). The almost-sure rate above holds
when the uniform Taylor remainder is of order $\gamma^{1+r}$ with $r\ge1/2$ (Corollary~\ref{cor:asq}). This recovers the fixed-dimensional rate of~\cite{AB16} without assuming a global upper bound on the projected densities.
Their condition \textup{(A$_3$)} implies the Taylor-remainder condition used here. The threshold
cannot be lowered on the basis of the H\"older exponent alone (Remark~\ref{rem:critical}).

\paragraph{Organisation of the paper.}
Section~\ref{sec:main} introduces the framework and states the general probability-scale bounds and the
exact-asymptotics theorem, together with its finite-direction counterpart. Section~\ref{sec:det} proves the general
bounds and develops preliminary estimates for the sharp asymptotics. Section~\ref{sec:upper} establishes the sharp
upper bounds, Section~\ref{sec:lower} develops the conditional lower-bound construction, and
Section~\ref{sec:complete} completes the proofs of the full-range limit in probability and the almost-sure limsup.
It also discusses the role of bounded support. Section~\ref{sec:quant} derives quantile-scale bounds under local
regularity assumptions. Supporting results and technical proofs are collected in
the appendices.

\section{Framework and main results}\label{sec:main}
\subsection{Framework and notation}\label{sec:setting}

Let $X,X_1,X_2,\dots$ be independent random vectors in $\R^d$, $d\ge1$, with common law $P$. Let $\PP$ and
$\EE$ denote the underlying probability and expectation. For $n\ge1$ let
\[
P_n=\frac1n\sum_{i=1}^n\delta_{X_i},\qquad \Lam=\sqrt n\,(P_n-P),
\]
and, for a Borel set $A$, $\Lam(A)=\sqrt n\,\bigl(P_n(A)-P(A)\bigr)$.

\paragraph{Directions and half-spaces.}
$\Sd$ is the unit sphere of $\R^d$, and a \emph{direction set} is a non-empty Borel set $\cU\subseteq\Sd$.
For $u\in\Sd$ and $y\in\R$,
\[
H(u,y)=\{x\in\R^d:\ \sca xu\le y\},\qquad \cH_\cU=\{H(u,y):\ u\in\cU,\ y\in\R\},
\]
and $\norm{\Lam}_\cU=\sup_{H\in\cH_\cU}\abs{\Lam(H)}$.
In particular $\norm\Lam_{\Sd}$ is the supremum over all closed half-spaces.
We write $\cH=\cH_{\Sd}$ for the class of all closed half-spaces.

\paragraph{Projections and quantiles.}
For $u\in\Sd$ and $y\in\R$, let $F_u(y)=P(H(u,y))=\PP(\sca Xu\le y)$ and $F_{n,u}(y)=P_n(H(u,y))$. For
$\alpha\in(0,1)$,
\[
Q(u,\alpha)=\inf\{y\in\R:\ F_u(y)\ge\alpha\},\qquad Q_n(u,\alpha)=\inf\{y\in\R:\ F_{n,u}(y)\ge\alpha\}.
\]
Thus $Q_n(u,\alpha)$ is the $\lceil n\alpha\rceil$-th smallest of $\sca{X_1}u,\dots,\sca{X_n}u$. We call $Q$ the
\emph{sliced quantile function} and $(u,\alpha)\mapsto\sqrt n\,\bigl(Q_n(u,\alpha)-Q(u,\alpha)\bigr)$ the
\emph{sliced quantile process}.

\paragraph{The two processes.}
For $u\in\Sd$ and $\alpha\in(0,1)$, let
\begin{align}
\En(u,\alpha)&=\Lam\bigl(H(u,Q(u,\alpha))\bigr),\label{eq:En}\\
\Kn(u,\alpha)&=\sqrt n\,\bigl(F_u(Q_n(u,\alpha))-\alpha\bigr)+\En(u,\alpha).\label{eq:Kn}
\end{align}
We call $\Kn$ the \emph{probability-scale remainder}. If $F_u$ is continuous at $Q(u,\alpha)$, then
$F_u(Q(u,\alpha))=\alpha$ and $\En(u,\alpha)=\sqrt n\,\bigl(F_{n,u}(Q(u,\alpha))-\alpha\bigr)$.
For a function $z$ on a set $A$, $\norm z_A=\sup_{a\in A}\abs{z(a)}$, with $\sup\emptyset=0$.
In dimension one, after the quantile transformation, $\En$ is the uniform empirical process and $\Kn$ the
Bahadur--Kiefer remainder of the uniform quantile process (Lemma~\ref{lem:onedir}).

\paragraph{Slabs.}
For $u\in\Sd$ and $a\le b$, write
\[
S(u,a,b)=\{x\in\R^d:\ a<\sca xu\le b\}=H(u,b)\setminus H(u,a).
\]
The slab between the true and empirical quantiles is
\[
\widehat S_n(u,\alpha)=S\bigl(u,\ Q(u,\alpha)\wedge Q_n(u,\alpha),\ Q(u,\alpha)\vee Q_n(u,\alpha)\bigr).
\]
It is empty when the two quantiles coincide.

\paragraph{Conventions.}
The scalar suprema considered in this paper are universally measurable (Appendix~\ref{sec:meas}). We work on the
completion of the underlying probability space. $C$ denotes a universal constant, independent of
$n$, $d$, $P$ and $\cU$, and may change from line to line unless explicitly identified with the constant in an earlier
estimate.
$\Phi$ and $\varphi$ are the standard normal distribution function and density, and $\Phibar=1-\Phi$.

\paragraph{Continuity of the projections.}
The general probability-scale bounds below require only the following assumption on $P$.

\begin{assumption}[no mass on hyperplanes]\label{ass:A}
For every $u\in\cU$ the function $F_u$ is continuous on $\R$, or equivalently, $P(\partial H)=0$ for every
$H\in\cH_\cU$.
\end{assumption}

\subsection{General probability-scale bounds}\label{sec:general}
Under Assumption~\ref{ass:A}, the probability-scale remainder admits bounds uniform over $\cU\times(0,1)$,
without density, support or moment assumptions.

\begin{theorem}[uniform sliced Bahadur--Kiefer bound]\label{thm:prob}
There is a universal constant $C$ such that for all $d\ge1$, $n\ge2$, every direction set $\cU$, every $P$
satisfying Assumption~\ref{ass:A}, and every $t\ge0$, with probability at least $1-2e^{-t}$,
\begin{equation}\label{eq:thmprob}
\norm{\Kn}_{\cU\times(0,1)}\ \le\ B_n(d,t):=C\Bigl\{(d+t)^{1/4}\,(d\log n+t)^{1/2}\,n^{-1/4}+(d\log n+t)\,n^{-1/2}\Bigr\}.
\end{equation}
\end{theorem}

\begin{corollary}[exact almost-sure rate in fixed dimension]\label{cor:as}
Fix $d\ge1$ and a direction set $\cU$. Under Assumption~\ref{ass:A},
\[
2^{-1/4}\le
\limsup_{n\to\infty}\frac{n^{1/4}\,\norm{\Kn}_{\cU\times(0,1)}}
{(\log n)^{1/2}(\log\log n)^{1/4}}\le C\sqrt d\qquad\text{a.s.}
\]
\end{corollary}

The proofs are given in Section~\ref{sec:contalone}. A consequence for growing dimension is stated in
Corollary~\ref{cor:highdim}.

\subsection{Exact asymptotics}\label{sec:mainresult}
Our main result identifies the exact asymptotic constants under additional geometric assumptions on the
sampling law and the direction family.

\begin{theorem}[exact constant for bounded connected support]\label{thm:sharp}
Let $d\ge2$ and let $P$ have a bounded Lebesgue density that is continuous and positive
on a \emph{bounded} connected open set $D\subset\R^d$, with $P(D)=1$. Let $\cU\subseteq\Sd$ be a non-empty
compact embedded $C^1$ submanifold of dimension $k\in\{1,\dots,d-1\}$, with or without boundary, including the
full sphere when $k=d-1$. Then
\begin{align}
\frac{n^{1/4}\,\norm{\Kn}_{\cU\times(0,1)}}
{(\log n)^{1/2}\,\norm{\En}_{\cU\times(0,1)}^{1/2}}
&\xrightarrow[n\to\infty]{\ \PP\ }\sqrt{k+1},\label{eq:sharp1}\\
\limsup_{n\to\infty}\frac{n^{1/4}\,\norm{\Kn}_{\cU\times(0,1)}}
{(\log n)^{1/2}(\log\log n)^{1/4}}
&=\frac{\sqrt{k+1}}{2^{1/4}}\qquad\text{a.s.}\label{eq:sharp2}
\end{align}
\end{theorem}

\noindent The proof is given in Section~\ref{sec:assembly}.

Relations~\eqref{eq:sharp1} and~\eqref{eq:sharp2} hold over the full level range $(0,1)$ for each pair
$(P,\cU)$ satisfying the hypotheses. Their constants are those in the classical relations~\eqref{eq:kiefer} multiplied
by $\sqrt{k+1}$. For the full sphere, $k=d-1$ and this factor is $\sqrt d$.

We refer to the hypotheses of Theorem~\ref{thm:sharp} as \CH{}. In the proof we denote the density by $f$,
take the version with $f=0$ outside $D$, and fix $R$ with $D\subseteq B(0,R)$.

Convergence in probability in~\eqref{eq:sharp1} is understood with inner and outer probabilities. Since the scalar
suprema are universally measurable (Appendix~\ref{sec:meas}), this is ordinary convergence in probability on the
completed space. The constant in~\eqref{eq:sharp2} is consistent with the normalisation in~\eqref{eq:sharp1} and the
sharp law of the iterated logarithm for $\En$, $\limsup\norm{\En}/\sqrt{2\log\log n}=1/2$. The almost-sure assertion
nevertheless requires a separate proof, given in Section~\ref{sec:lowas}.

For a fixed finite set of directions the constants are the one-dimensional ones: each direction is a classical
Bahadur--Kiefer process, and a finite maximum does not change the limit.

\begin{proposition}\label{prop:finite}
Let $\cU\subseteq\Sd$ be fixed, finite and non-empty, and assume that $F_u$ is continuous on $\R$ for every $u\in\cU$. Then
\begin{align*}
\frac{n^{1/4}\,\norm{\Kn}_{\cU\times(0,1)}}
{(\log n)^{1/2}\,\norm{\En}_{\cU\times(0,1)}^{1/2}}
&\longrightarrow1\qquad\text{a.s.},\\
\limsup_{n\to\infty}\frac{n^{1/4}\,\norm{\Kn}_{\cU\times(0,1)}}
{(\log n)^{1/2}(\log\log n)^{1/4}}
&=2^{-1/4}\qquad\text{a.s.}
\end{align*}
\end{proposition}

\noindent The proof, given in Appendix~\ref{app:finite}, applies the classical one-dimensional theorems in each
direction. Proposition~\ref{prop:finite} gives the corresponding zero-dimensional result. It needs only continuous
projections, and both of its limits hold almost surely.

Under Assumption~\ref{ass:A} alone, Corollary~\ref{cor:as} gives the same optimal rate, with normalised almost-sure
limsup between $2^{-1/4}$ and $C\sqrt d$. Outside the class of Theorem~\ref{thm:sharp}, the constants may differ. The following example retains the
one-dimensional constants despite a positive-dimensional direction family.

\begin{remark}[the constant is not distribution-free]\label{rem:line}
Let $d\ge3$, fix $e\in\Sd$ and $\theta_0\in(0,\pi/2)$, and put $b=\cos\theta_0$. The set
\[
\cU=\{u\in\Sd:\ \sca eu=b\}
\]
is a compact embedded $C^1$ submanifold of dimension $k=d-2\ge1$. Let $T,T_1,T_2,\dots$ be i.i.d.\ with continuous
distribution function $F_T$, and set $X=Te$ and $X_i=T_ie$. Write $F_{T,n}$ for the empirical distribution function of
$T_1,\dots,T_n$.

For every $u\in\cU$, we have $\sca Xu=bT$. Since $b>0$,
\[
F_u(y)=F_T(y/b),\qquad Q(u,\alpha)=bF_T^{-1}(\alpha),\qquad Q_n(u,\alpha)=bF_{T,n}^{-1}(\alpha).
\]
Thus Assumption~\ref{ass:A} holds on $\cU$, and both $\En(u,\alpha)$ and $\Kn(u,\alpha)$ coincide with their
one-dimensional counterparts for the sample $T_1,\dots,T_n$. By Lemma~\ref{lem:onedir} and the classical
relations~\eqref{eq:kiefer}, the self-normalised ratio in~\eqref{eq:sharp1} converges to $1$ almost surely, in particular
in probability, and the almost-sure limsup in~\eqref{eq:sharp2} equals $2^{-1/4}$. The corresponding constants in
Theorem~\ref{thm:sharp} are $\sqrt{k+1}$ and $2^{-1/4}\sqrt{k+1}$. Here all directions give the same projected sample
because $P$ is supported on the line spanned by $e$.
\end{remark}

\subsection{Outline of the proof}\label{sec:proofoutline}
Under the density assumption, almost surely no affine hyperplane contains more than $d$ sample points, and the
interpolation identity of Lemma~\ref{lem:detpoint}(c) then shows that $\abs{\Kn(u,\alpha)}$ equals
$\abs{\Lam(\widehat S_n(u,\alpha))}$ up to $d\,n^{-1/2}$, with
$P(\widehat S_n(u,\alpha))=n^{-1/2}\abs{\En(u,\alpha)-\Kn(u,\alpha)}$ (Section~\ref{sec:red}).

Heuristically, the remainder at
$(u,\alpha)$ is an increment of $\Lam$ over the slab $\widehat S_n(u,\alpha)$, of mass about
$\delta=n^{-1/2}\abs{\En(u,\alpha)}$. A $k$-dimensional family of directions, together with the level, contains about $\delta^{-(k+1)}$ such slabs with small pairwise overlap. The maximum of that many nearly independent
increments of variance $\delta$ is $\sqrt{2(k+1)\,\delta\log(1/\delta)}$. With $\log(1/\delta)\sim\frac12\log n$ this gives
the factor $\sqrt{k+1}$. The case $k=0$ is consistent with the finite-direction result of Proposition~\ref{prop:finite}. This heuristic
concerns increments of $\Lam$ over arbitrary slabs. For $\Kn$, the slab is $\widehat S_n(u,\alpha)$, which is
determined by the sample. The lower bound therefore also requires a slab with a large increment to share an endpoint
with some $\widehat S_n(u,\alpha)$ and to have nearly the same mass. The anchor and window construction of
Section~\ref{sec:lower} provides this.

\emph{Upper bounds} (Section~\ref{sec:upper}). We establish a sharp bound for empirical increments over slabs with normal
in $\cU$ and probability mass at most $\delta$. At scales of order $n^{-1/2}$, these increments are bounded, with high
probability, by $(1+\eps)\sqrt{2(k+1)\delta\log(1/\delta)}$. The proof combines an approximation by a finite family of slabs, of cardinality of order
$\delta^{-(k+1)}$, Bernstein's inequality, and an empirical-process modulus that controls the approximation
error. Taking $\delta$ slightly above
$n^{-1/2}\norm{\En}$ gives the upper half of~\eqref{eq:sharp1}. Combined with the sharp law of the iterated
logarithm of Lemma~\ref{lem:blil} and a block argument, the same choice gives the upper half of~\eqref{eq:sharp2}.

\emph{Lower bounds} (Sections~\ref{sec:lower} and~\ref{sec:complete}). Near a point $(u_0,\alpha_0)$ where $\abs{\En}$ is nearly maximal, a cell of directions and
levels contains $\delta^{-(k+1)+o(1)}$ slabs of mass $\delta=n^{-1/2}\abs{\En(u_0,\alpha_0)}$ with negligible pairwise
overlap. This uses the bounded density and a local packing property of $\cU$. Conditionally on the sample points
outside a reference slab containing the cell, the counts in these slabs are those of an i.i.d.\ sample. After
Poissonisation, a second-moment argument with moderate-deviation estimates shows that one of them reaches
$(1-\eps)\sqrt{2(k+1)\delta\log(1/\delta)}$, and this increment is transferred to $\Kn$. For~\eqref{eq:sharp2} the
anchor is $\alpha_0=1/2$, where $\En$ satisfies a one-sided law of the iterated logarithm along a geometric
subsequence. The extreme levels are controlled by the small-mass empirical-process bound of Section~\ref{sec:bounds}.
This bound allows the trimming to be removed in Section~\ref{sec:assembly}. The role of bounded support in these estimates, and the obstacles to extending them to
unbounded laws, are discussed in Section~\ref{sec:remarks}.

\section{Slab representation and general bounds}\label{sec:det}
This section proves the general probability-scale bounds stated in Section~\ref{sec:general}.
Sections~\ref{sec:detred}--\ref{sec:contalone} develop the deterministic reduction and empirical-process estimates
that yield these bounds under continuity of the projected distributions alone, without density, support or moment
assumptions. These estimates also prepare the proof of the exact asymptotics. Section~\ref{sec:red} specialises
the reduction under \Hone{}, which assumes a bounded density and bounded support.

\subsection{Deterministic slab representation}\label{sec:detred}

The remainder $\Kn$ compares two quantities at the same level $\alpha$: the probability content
$F_u(Q_n(u,\alpha))$ of the empirical quantile, and the half-space process $\En(u,\alpha)$. In dimension one,
for a uniform sample on $(0,1)$, the classical way of controlling this difference goes back to Kiefer.
The empirical quantile lies within $n^{-1/2}$ times the supremum of the uniform empirical process from the
true one, so the remainder is, up to a term of order $n^{-1/2}$, an increment of the uniform empirical
process over an interval of at most that length. It is therefore bounded by the oscillation modulus of
this process at that scale (see Stute~\cite[\S3]{Stu82} and Einmahl~\cite[eq.~(4)]{Ein96}). For a general
continuous distribution function, the same argument applies after the quantile transformation.

In dimension $d\ge2$ this route is not available uniformly in the direction: each projection has its own
distribution function $F_u$, and no single transformation sends all projections to the uniform law. We
therefore measure increments by their $P$-mass rather than their geometric width. With the slab notation of
Section~\ref{sec:setting}, let $\cS_\cU=\{S(u,a,b):\ u\in\cU,\ a\le b\}$.
The corresponding oscillation modulus, the \emph{slab oscillation}, is
\[
\Om(\delta)=\sup\bigl\{\abs{\Lam(S)}:\ S\in\cS_\cU,\ P(S)\le\delta\bigr\},\qquad\delta\ge0.
\]
Its dependence on $\cU$ is not shown in the notation. Since $S(u,a,b)=H(u,b)\setminus H(u,a)$,
\begin{equation}\label{eq:trivial}
\Om(\delta)\le2\norm{\Lam}_\cU\qquad\text{for all }\delta\ge0 .
\end{equation}
We also use the open half-space $H^-(u,y)=\{x\in\R^d:\ \sca xu<y\}$.

The next two results extend the one-dimensional argument. The lemma gives a pointwise reduction for every
sample. It requires continuity of $F_u$ only at the true and empirical quantiles, and it handles ties
through an interpolation. Under Assumption~\ref{ass:A}, Proposition~\ref{prop:det} then yields a bound uniform over
$\cU\times(0,1)$. This reduces the general probability-scale bounds to estimates of the slab oscillation $\Om(\delta)$
at scales of order $n^{-1/2}\norm\Lam_\cU$, developed in Section~\ref{sec:bounds}.

\begin{lemma}\label{lem:detpoint}
Fix $n\ge1$, $X_1,\dots,X_n\in\R^d$, $u\in\cU$, and $\alpha\in(0,1)$. Set $q=Q(u,\alpha)$, $q_n=Q_n(u,\alpha)$, and
$\widehat S_n=\widehat S_n(u,\alpha)$. Assume that $F_u$ is continuous at $q$ and $q_n$. Then the following hold.
\begin{enumerate}[label=\textup{(\alph*)}]
\item \emph{Mass of the quantile slab.} $P(\widehat S_n)=\abs{F_u(q_n)-\alpha}=n^{-1/2}\abs{\En(u,\alpha)-\Kn(u,\alpha)}$, and
\[
P(\widehat S_n)\le n^{-1/2}\sup_{y\in\R}\abs{\Lam(H(u,y))}\le n^{-1/2}\norm{\Lam}_\cU .
\]
\item \emph{Slab bound.} $\abs{\Kn(u,\alpha)}\le\Om(\delta)$ for every $\delta>P(\widehat S_n)$.
\item \emph{Interpolation identity.} There is $\theta\in[0,1]$ such that
\[
\Kn(u,\alpha)=-(1-\theta)\bigl\{\Lam\bigl(H^-(u,q_n)\bigr)-\Lam\bigl(H(u,q)\bigr)\bigr\}
-\theta\bigl\{\Lam\bigl(H(u,q_n)\bigr)-\Lam\bigl(H(u,q)\bigr)\bigr\}.
\]
\end{enumerate}
\end{lemma}

\begin{proof}
Write $F=F_u$ and $F_n=F_{n,u}$, and put $H_n=H(u,q_n)$ and $H_n^-=H^-(u,q_n)$. For every $y\in\R$,
$\abs{F_n(y)-F(y)}=n^{-1/2}\abs{\Lam(H(u,y))}$. We prove (a) and (c) first. Part (b) then follows from (c).

\emph{(a).} Since $q_n=\inf\{y:F_n(y)\ge\alpha\}$ and $F_n$ is right-continuous,
\begin{equation}\label{eq:quantilebracket}
F_n(q_n-)\le\alpha\le F_n(q_n),
\end{equation}
where $F_n(q_n-)=P_n(H_n^-)$ is the left limit of $F_n$ at $q_n$. Put $D=n^{-1/2}\sup_y\abs{\Lam(H(u,y))}$. Both $F_n(q_n)$
and $F_n(q_n-)$ lie within $D$ of $F(q_n)$, the latter by continuity of $F$ at $q_n$. By~\eqref{eq:quantilebracket},
$\alpha$ also lies within $D$ of $F(q_n)$. Since $F$ is continuous at $q$, $F(q)=\alpha$, and we obtain
\[
P(\widehat S_n)=\abs{F(q_n)-\alpha}\le D\le n^{-1/2}\norm\Lam_\cU .
\]
By~\eqref{eq:Kn}, $\Kn(u,\alpha)-\En(u,\alpha)=\sqrt n\,(F(q_n)-\alpha)$, so
\[
P(\widehat S_n)=n^{-1/2}\abs{\En(u,\alpha)-\Kn(u,\alpha)}.
\]

\emph{(c).} By~\eqref{eq:quantilebracket}, there is $\theta\in[0,1]$ such that
\[
\alpha=(1-\theta)P_n(H_n^-)+\theta P_n(H_n).
\]
This interpolation remains valid when several observations have projected value $q_n$. Since $F$ is continuous at
$q_n$, $P(H_n^-)=P(H_n)=F(q_n)$, and subtracting $F(q_n)$ gives
\[
\alpha-F(q_n)=n^{-1/2}\bigl\{(1-\theta)\Lam(H_n^-)+\theta\Lam(H_n)\bigr\}.
\]
Since $\En(u,\alpha)=\Lam(H(u,q))$, definition~\eqref{eq:Kn} gives
\[
\begin{aligned}
\Kn(u,\alpha)&=\sqrt n\,\bigl(F(q_n)-\alpha\bigr)+\Lam(H(u,q))\\
&=-(1-\theta)\bigl\{\Lam(H_n^-)-\Lam(H(u,q))\bigr\}-\theta\bigl\{\Lam(H_n)-\Lam(H(u,q))\bigr\}.
\end{aligned}
\]

\emph{(b).} Fix $\delta>P(\widehat S_n)$. By (c), it suffices to bound $\abs{\Lam(H_n)-\Lam(H(u,q))}$ and
$\abs{\Lam(H_n^-)-\Lam(H(u,q))}$ by $\Om(\delta)$. For the closed half-space $H_n$,
\[
\bigl\lvert\Lam(H_n)-\Lam(H(u,q))\bigr\rvert=\bigl\lvert\Lam(\widehat S_n)\bigr\rvert\le\Om(\delta).
\]
For the open half-space $H_n^-$, let $y\uparrow q_n$. The difference $\Lam(H(u,y))-\Lam(H(u,q))$ is a signed increment
over a slab of $P$-mass $\abs{F(y)-F(q)}$. By continuity of $F$ at $q_n$, $\abs{F(y)-F(q)}\to P(\widehat S_n)<\delta$.
Hence $\abs{\Lam(H(u,y))-\Lam(H(u,q))}\le\Om(\delta)$ for $y$ sufficiently close to $q_n$. Since $H(u,y)\uparrow H_n^-$,
letting $y\uparrow q_n$ gives $\abs{\Lam(H_n^-)-\Lam(H(u,q))}\le\Om(\delta)$. This proves (b).
\end{proof}

\begin{proposition}\label{prop:det}
Under Assumption~\ref{ass:A}, for every $n\ge1$ and every sample,
\begin{equation}\label{eq:det}
\norm{\Kn}_{\cU\times(0,1)}\le\Om(\delta)\qquad\text{whenever }\delta>n^{-1/2}\norm{\Lam}_\cU .
\end{equation}
\end{proposition}

\begin{proof}
Under Assumption~\ref{ass:A}, $F_u$ is continuous for every $u\in\cU$, so Lemma~\ref{lem:detpoint} applies at every
$(u,\alpha)\in\cU\times(0,1)$. If $\delta>n^{-1/2}\norm\Lam_\cU$, then $\delta>P(\widehat S_n(u,\alpha))$ by part (a), and
part (b) gives $\abs{\Kn(u,\alpha)}\le\Om(\delta)$. Taking the supremum over $(u,\alpha)\in\cU\times(0,1)$
gives~\eqref{eq:det}.
\end{proof}

The inequality in~\eqref{eq:det} is strict because Lemma~\ref{lem:detpoint}(b) requires $\delta>P(\widehat S_n(u,\alpha))$.
The probabilistic bounds below use a fixed enlargement of $n^{-1/2}\norm\Lam_\cU$.

Lemma~\ref{lem:detpoint} and Proposition~\ref{prop:det} are used for upper bounds. For lower bounds we use the classical one-dimensional
theory directly: along a single direction with continuous projected distribution function, $\En$ and $\Kn$
coincide, outside a null set, with the uniform empirical process and the uniform Bahadur--Kiefer remainder.
This is the content of the next lemma, which is used for the lower bound of Corollary~\ref{cor:as} and for
Proposition~\ref{prop:finite}.

\begin{lemma}\label{lem:onedir}
Let $u_0\in\Sd$ be such that $F=F_{u_0}$ is continuous, and let $U_i=F(\sca{X_i}{u_0})$. Then
$U_1,U_2,\dots$ are independent and uniform on $(0,1)$. Let $\mathbb G_n$ be the empirical distribution function of
$U_1,\dots,U_n$ and $\mathbb G_n^{-1}(\alpha)=\inf\{s:\ \mathbb G_n(s)\ge\alpha\}$. Almost surely, for all $n\ge1$ and
$\alpha\in(0,1)$,
\begin{equation}\label{eq:onedir}
F\bigl(Q_n(u_0,\alpha)\bigr)=\mathbb G_n^{-1}(\alpha),\qquad F_{n,u_0}\bigl(Q(u_0,\alpha)\bigr)=\mathbb G_n(\alpha).
\end{equation}
Consequently, with the uniform empirical and quantile processes
$\mathbb U_n(\alpha)=\sqrt n\,(\mathbb G_n(\alpha)-\alpha)$ and $\mathbb V_n(\alpha)=\sqrt n\,(\mathbb G_n^{-1}(\alpha)-\alpha)$,
\[
\En(u_0,\alpha)=\mathbb U_n(\alpha),\qquad \Kn(u_0,\alpha)=\mathbb U_n(\alpha)+\mathbb V_n(\alpha).
\]
\end{lemma}

\noindent The proof is given in Appendix~\ref{app:onedir}.

On $(0,1)$, the empirical quantile function in~\cite[p.~526]{Ein96} agrees with $\mathbb G_n^{-1}$ in
Lemma~\ref{lem:onedir}. Its endpoint values are $\mathbb G_n^{-1}(0)=0$ and $\mathbb G_n^{-1}(1)=U_{(n)}$. Almost surely all $U_i$ lie in
$(0,1)$, so both $\mathbb U_n$ and $\mathbb U_n+\mathbb V_n$ vanish at $0$ and are left-continuous at $1$, so their
supremum norms over $[0,1]$ equal those over $(0,1)$.

\subsection{Empirical-process estimates}\label{sec:bounds}
By Proposition~\ref{prop:det}, a bound on $\norm{\Kn}_{\cU\times(0,1)}$ follows from two facts about the
half-space process: the size of $\norm\Lam_\cU$, which fixes the scale $\delta$ at which the slab oscillation must
be evaluated, and the size of $\Om(\delta)$ at that scale. Both are standard for the class of half-spaces, which
has VC dimension at most $d+1$. We state them, together with a law of the iterated logarithm for $\norm\Lam_\cU$, with explicit
constants and explicit dependence on $d$, since the dimension enters every subsequent bound through them.

The first bound controls the global size of $\Lam$.

\begin{proposition}\label{prop:global}
There is a universal constant $C_0\ge1$ such that for all $n,d\ge1$, every direction set $\cU$, every $P$ and
every $t\ge0$,
\[
\PP\bigl(\norm{\Lam}_\cU>\lambda_t\bigr)\le e^{-t},\qquad \lambda_t:=C_0\sqrt d+\sqrt{t/2}.
\]
Moreover $\EE\norm\Lam_\cU\le C_0\sqrt d$.
\end{proposition}

\noindent The proof is given in Appendix~\ref{app:global}.

The deviation term $\sqrt{t/2}$ is the Gaussian one: the weak variance of $\cH_\cU$ is
$\sup_HP(H)(1-P(H))\le1/4$, and McDiarmid's inequality gives this scale uniformly over $P$, without a
correction of order $t/\sqrt n$.

The second bound controls the oscillation of $\Lam$ over sets of small mass. It is convenient to state it for a
class slightly larger than the slabs, the differences of two half-spaces with arbitrary normals,
\[
\cD=\{H\setminus H':\ H,H'\in\cH\},
\]
which contains every slab, whatever its normal. This larger class is also needed in Sections~\ref{sec:upper}--\ref{sec:complete}.
To have a measurable supremum we use a countable subclass: let $\cU_0$ be a fixed countable dense subset of
$\Sd$, $\cH_0=\{H(u,y):\ u\in\cU_0,\ y\in\mathbb Q\}$ and $\cD_0=\{H\setminus H':\ H,H'\in\cH_0\}$. The
\emph{modulus of the half-space process} is
\[
\omega_n(\gamma)=\sup\bigl\{\abs{\Lam(A)}:\ A\in\cD_0,\ P(A)\le\min(2\gamma,1)\bigr\},\qquad\gamma>0 .
\]
The enlargement from $\gamma$ to $\min(2\gamma,1)$ allows the countable supremum to dominate every set
of $\cD$ of mass at most $\gamma$, without assuming that the approximation preserves the mass constraint.

\begin{proposition}\label{prop:osc}
The modulus $\omega_n$ has the following properties.
\begin{enumerate}[label=\textup{(\alph*)}]
\item \emph{Domination.} $\omega_n$ is non-decreasing and measurable. For every sample, every $\gamma>0$ and
every $A\in\cD$ with $P(A)\le\gamma$, $\abs{\Lam(A)}\le\omega_n(\gamma)$. In particular $\Om(\delta)\le\omega_n(\delta)$
for every direction set $\cU$ and every $\delta>0$.
\item \emph{Tail bound.} There is a universal constant $C_1\ge1$ such that for all $n,d\ge1$, every $P$, every
$\gamma\in(0,1]$ and every $x\ge0$,
\[
\PP\biggl(\omega_n(\gamma)>C_1\Bigl\{\sqrt{\gamma\,\bigl(d\log(e/\gamma)+x\bigr)}+\frac{d\log(e/\gamma)+x}{\sqrt n}\Bigr\}\biggr)\le e^{-x}.
\]
The same bound holds for $\Om(\gamma)$, for every direction set $\cU$.
\item \emph{Increments between half-spaces.} Let $\gamma>0$ and $H,H'\in\cH$ with $P(H\triangle H')\le\gamma$.
Then $\abs{\Lam(H')-\Lam(H)}\le2\omega_n(\gamma)$. If moreover $H\subseteq H'$, then $\abs{\Lam(H')-\Lam(H)}\le\omega_n(\gamma)$.
\end{enumerate}
\end{proposition}

\noindent The proof is given in Appendix~\ref{app:osc}.

For almost-sure statements the exponential bound of Proposition~\ref{prop:global} is replaced by a law of the
iterated logarithm for $\norm\Lam_\cU$. We prove it with the sharp constant, which is needed in
Sections~\ref{sec:upper} and~\ref{sec:complete}. The proof combines Bousquet's inequality along a geometric subsequence with the
L\'evy--Ottaviani maximal inequality.

\begin{lemma}[bounded law of the iterated logarithm]\label{lem:blil}
For each fixed $d\ge1$, every direction set $\cU$ and every $P$,
\[
\limsup_{n\to\infty}\frac{\norm{\Lam}_\cU}{\sqrt{2\log\log n}}\le\frac12\qquad\text{a.s.}
\]
In particular, almost surely, $\norm{\Lam}_\cU\le\sqrt{\log\log n}$ for all sufficiently large $n$.
\end{lemma}

\noindent The proof is given in Appendix~\ref{app:blil}.

\subsection{Proofs of the general bounds and a growing-dimensional consequence}\label{sec:contalone}
We combine the deterministic reduction with the empirical-process estimates to prove Theorem~\ref{thm:prob}
and Corollary~\ref{cor:as}. We then derive a consequence for growing dimension.

\begin{proof}[Proof of Theorem~\ref{thm:prob}]
Fix $t\ge0$ and put $\delta_t=2\lambda_t/\sqrt n$, where $\lambda_t=C_0\sqrt d+\sqrt{t/2}$. By
Proposition~\ref{prop:global}, the event
\[
A_t=\bigl\{\norm{\Lam}_\cU\le\lambda_t\bigr\}
\]
has probability at least $1-e^{-t}$. On $A_t$, we have $n^{-1/2}\norm{\Lam}_\cU\le\delta_t/2<\delta_t$, so
Proposition~\ref{prop:det} gives
\[
\norm{\Kn}_{\cU\times(0,1)}\le\Om(\delta_t).
\]
Suppose first that $\delta_t\le1$. Since $\lambda_t\ge C_0\ge1$ and $n\ge2$,
\[
\log(e/\delta_t)\le1+\tfrac12\log n\le3\log n.
\]
Proposition~\ref{prop:osc}(b), applied at the deterministic scale $\delta_t$ with $x=t$, gives, with probability at
least $1-e^{-t}$,
\[
\Om(\delta_t)\le C_1\Bigl\{\sqrt{\delta_t\,(3d\log n+t)}+\frac{3d\log n+t}{\sqrt n}\Bigr\}.
\]
Substituting $\delta_t=2\lambda_t/\sqrt n$ and using $\lambda_t\le(C_0+1)\sqrt{d+t}$, we obtain
\[
\Om(\delta_t)\le C\Bigl\{(d+t)^{1/4}(d\log n+t)^{1/2}n^{-1/4}+(d\log n+t)\,n^{-1/2}\Bigr\}=B_n(d,t).
\]
Intersecting this event with $A_t$ gives the asserted bound with probability at least $1-2e^{-t}$.

If $\delta_t>1$, then $\sqrt n<2\lambda_t$. On $A_t$, by~\eqref{eq:trivial},
\[
\Om(\delta_t)\le2\norm{\Lam}_\cU\le2\lambda_t\le\frac{4\lambda_t^2}{\sqrt n}\le\frac{4(C_0+1)^2(d+t)}{\sqrt n}.
\]
Since $n\ge2$, we have $d+t\le(d\log n+t)/\log2$. Enlarging $C$ if necessary so that $C\ge4(C_0+1)^2/\log2$, we
obtain
\[
\Om(\delta_t)\le C(d\log n+t)\,n^{-1/2}\le B_n(d,t).
\]
Hence $\norm{\Kn}_{\cU\times(0,1)}\le B_n(d,t)$ on $A_t$, an event of probability at least $1-e^{-t}\ge1-2e^{-t}$.

For every $P$, the bounds
\begin{equation}\label{eq:joint}
\norm{\Lam}_\cU\le\lambda_t,\qquad\Om(\delta_t)\le B_n(d,t),\qquad\delta_t=2\lambda_t/\sqrt n,
\end{equation}
hold simultaneously with probability at least $1-2e^{-t}$. Assumption~\ref{ass:A} enters only when
Proposition~\ref{prop:det} is applied to $\Kn$.
\end{proof}

The dimension dependence in Propositions~\ref{prop:global} and~\ref{prop:osc} comes from the VC entropy bound for
half-spaces. Let $V_\cU$ be the VC dimension of $\cH_\cU$. The proofs of Propositions~\ref{prop:global}
and~\ref{prop:osc} apply to the countable class $\cH_0'$ of Appendix~\ref{sec:meas}, whose VC dimension is at most
$V_\cU$. To obtain the bound with $V_\cU$, we restrict $\omega_n$ to differences of members of $\cH_0'$. The argument of
Proposition~\ref{prop:osc}(a) carries over, since these differences approximate every $H\setminus H'$ with
$H,H'\in\cH_\cU$ pointwise and in $P$-mass. The bounds in Propositions~\ref{prop:global} and~\ref{prop:osc}(b) then
hold with $d$ replaced by $V_\cU$, up to universal constants. Since $S(u,a,b)=H(u,b)\setminus H(u,a)$, the same
replacement holds in Theorem~\ref{thm:prob}.

If $\cU$ consists of $N$ directions, the half-spaces with a fixed normal induce at most $m+1$
distinct subsets on any $m$ points. Thus $2^{V_\cU}\le N(V_\cU+1)$, and
\[
V_\cU\le\min\{d+1,\,2\log_2N+2\}.
\]

\paragraph{Almost-sure rate.}
For the upper bound, Proposition~\ref{prop:det} requires a scale strictly larger than $n^{-1/2}\norm{\Lam}_\cU$. By
Lemma~\ref{lem:blil}, this quantity is at most $\sqrt{(\log\log n)/n}$ almost surely for all sufficiently large $n$. The
lower bound follows from Kiefer's limsup formula in a single direction.

\begin{proof}[Proof of Corollary~\ref{cor:as}]
Put $\delta_n=2\sqrt{(\log\log n)/n}$ for $n\ge3$. This sequence is deterministic, and for all sufficiently large
$n$ we have $0<\delta_n\le1$ and $\log(e/\delta_n)\le\log n$. By Lemma~\ref{lem:blil}, almost surely, for all
sufficiently large $n$,
\[
n^{-1/2}\norm{\Lam}_\cU\le\delta_n/2<\delta_n.
\]
Proposition~\ref{prop:det} then gives $\norm{\Kn}_{\cU\times(0,1)}\le\Om(\delta_n)$.

Apply Proposition~\ref{prop:osc}(b) with $\gamma=\delta_n$ and $x=2\log n$. The exceptional probability is at most
$n^{-2}$, and $d\log(e/\delta_n)+2\log n\le(d+2)\log n$ for all sufficiently large $n$. Hence, by the Borel--Cantelli
lemma, almost surely, for all sufficiently large $n$,
\[
\Om(\delta_n)\le C'\sqrt{d+2}\,n^{-1/4}(\log n)^{1/2}(\log\log n)^{1/4}+C'(d+2)\,n^{-1/2}\log n,
\]
where $C'$ is universal. Since $d$ is fixed, the second term is $o\bigl(n^{-1/4}(\log n)^{1/2}(\log\log n)^{1/4}\bigr)$.
Using $\sqrt{d+2}\le\sqrt{3d}$, we obtain
\[
\limsup_{n\to\infty}\frac{n^{1/4}\norm{\Kn}_{\cU\times(0,1)}}{(\log n)^{1/2}(\log\log n)^{1/4}}\le C\sqrt d
\qquad\text{almost surely},
\]
with the universal constant $C=\sqrt3\,C'$.

For the lower bound, fix $u_0\in\cU$. By Assumption~\ref{ass:A}, $F_{u_0}$ is continuous. By
Lemma~\ref{lem:onedir} and Kiefer's limsup formula in~\eqref{eq:kiefer},
\[
\limsup_{n\to\infty}\frac{n^{1/4}\sup_{\alpha\in(0,1)}\abs{\Kn(u_0,\alpha)}}{(\log n)^{1/2}(\log\log n)^{1/4}}=2^{-1/4}
\qquad\text{almost surely}.
\]
Since $\norm{\Kn}_{\cU\times(0,1)}\ge\sup_{\alpha\in(0,1)}\abs{\Kn(u_0,\alpha)}$ for every $n$, the asserted lower bound
follows.

For every $P$, almost surely, for all sufficiently large $n$,
\begin{equation}\label{eq:asOm}
\begin{aligned}
\Om(\delta_n)&\le C'\sqrt{d+2}\,n^{-1/4}(\log n)^{1/2}(\log\log n)^{1/4}+C'(d+2)\,n^{-1/2}\log n,\\
\delta_n&=2\sqrt{(\log\log n)/n}.
\end{aligned}
\end{equation}
This bound does not use Assumption~\ref{ass:A}.
\end{proof}

The rate $n^{-1/4}(\log n)^{1/2}(\log\log n)^{1/4}$ is therefore exact in every fixed dimension. For $d\ge2$ and
$\cU=\Sd$, under the hypotheses of Theorem~\ref{thm:sharp},~\eqref{eq:sharp2} gives the limsup constant
$2^{-1/4}\sqrt d$, so the factor $\sqrt d$ in the general upper bound is also sharp in order.

\paragraph{Growing dimension.}
Since $B_n(d,t)$ is explicit in $d$, Theorem~\ref{thm:prob} also applies when the dimension grows with the sample
size.

\begin{corollary}\label{cor:highdim}
For each $n$, let $\Kn$ be the remainder in~\eqref{eq:Kn} for an i.i.d.\ sample of size $n$ from a law $P^{(n)}$ on
$\R^{d_n}$. Suppose each $P^{(n)}$ satisfies Assumption~\ref{ass:A} with $\cU=\mathbb S^{d_n-1}$. If $n\ge2$ and
$d_n\log^2 n\le n$, then for every $t\ge0$, with probability at least $1-2e^{-t}$,
\begin{equation}\label{eq:highdim}
\norm{\Kn}_{\mathbb S^{d_n-1}\times(0,1)}
\le C(1+t)\,d_n^{3/4}(\log n)^{1/2}n^{-1/4}.
\end{equation}
Consequently, if $d_n\log^2 n\le n$ for all sufficiently large $n$,
then
\[
\norm{\Kn}_{\mathbb S^{d_n-1}\times(0,1)}
=O_\PP\bigl(\sqrt{d_n}\,(d_n\log^2 n/n)^{1/4}\bigr).
\]
In particular, if $d_n\log^2 n=o(n)$, then
$\norm{\Kn}_{\mathbb S^{d_n-1}\times(0,1)}=o_\PP(\sqrt{d_n})$.
\end{corollary}

\begin{proof}
Write $d=d_n$ and fix $n\ge2$ with $d\log^2n\le n$. Since $d\ge1$ and $n\ge2$, for every $t\ge0$ we have
\[
d+t\le(1+t)d,\qquad d\log n+t\le\frac{(1+t)\,d\log n}{\log2}.
\]
Substituting in $B_n(d,t)$ and using $(1+t)^{3/4}\le1+t$, we obtain
\[
B_n(d,t)\le C(1+t)\Bigl\{d^{3/4}(\log n)^{1/2}n^{-1/4}+d(\log n)\,n^{-1/2}\Bigr\}.
\]
The ratio of the second term in braces to the first is $(d\log^2n/n)^{1/4}\le1$. Theorem~\ref{thm:prob} therefore
gives~\eqref{eq:highdim}, after enlarging $C$.

Suppose now that $d_n\log^2n\le n$ for all sufficiently large $n$. Given $\varepsilon>0$, fix $t\ge0$ such that
$2e^{-t}<\varepsilon$. For each sufficiently large $n$,~\eqref{eq:highdim} gives
\[
\PP\biggl(\norm{\Kn}_{\mathbb S^{d_n-1}\times(0,1)}>C(1+t)\sqrt{d_n}\Bigl(\frac{d_n\log^2n}{n}\Bigr)^{1/4}\biggr)
\le2e^{-t}<\varepsilon.
\]
This gives the asserted $O_\PP$ bound. If $d_n\log^2n=o(n)$, then $(d_n\log^2n/n)^{1/4}\to0$, and hence
\[
\norm{\Kn}_{\mathbb S^{d_n-1}\times(0,1)}=o_\PP(\sqrt{d_n}).\qedhere
\]
\end{proof}

By Proposition~\ref{prop:global}, $\norm\Lam_{\mathbb S^{d_n-1}}/\sqrt{d_n}$ is bounded in probability. By
Corollary~\ref{cor:highdim}, $\norm{\Kn}_{\mathbb S^{d_n-1}\times(0,1)}/\sqrt{d_n}$ converges to zero in probability
whenever $d_n\log^2n=o(n)$. Under the stronger condition $d_n^3\log^2n=o(n)$, the unnormalised remainder satisfies
$\norm{\Kn}_{\mathbb S^{d_n-1}\times(0,1)}\to0$ in probability.

\subsection{Slab increments under bounded densities}\label{sec:red}
Throughout this subsection and Sections~\ref{sec:upper}--\ref{sec:complete}, we assume \Hone{}, which follows from the
hypotheses of Theorem~\ref{thm:sharp}.
\begin{itemize}[leftmargin=3.2em]
\item[\Hone{}] $P$ has a density $f$ with $\norm f_\infty<\infty$, and there is a closed ball $B=B(0,R)$ such that $P(B)=1$.
\end{itemize}
We write $\abs{B^j}$ for the Lebesgue measure of the unit ball in $\R^j$, with $\abs{B^0}=1$.

\paragraph{Consequences of \Hone{}.}
\begin{enumerate}[label=(C\arabic*),leftmargin=3em]
\item \emph{Projected densities.} For every $u\in\Sd$, the distribution function $F_u$ has a density bounded by
\[
M=\norm f_\infty\,\abs{B^{d-1}}R^{d-1}.
\]
Indeed, every hyperplane section of $B$ has $(d-1)$-dimensional volume at most $\abs{B^{d-1}}R^{d-1}$, so the bound
follows by Fubini's theorem. Hence $F_u$ is $M$-Lipschitz. In particular, $F_u(Q(u,\alpha))=\alpha$ for $\alpha\in(0,1)$,
and $P(\partial H)=0$ for every $H\in\cH$.
\item \emph{Restriction to $B$.} Since $P(B)=1$, we have $P(A)=P(A\cap B)$ for every Borel set $A$. Almost surely,
$X_i\in B$ for every $i\ge1$. On this event, $P_n(A)=P_n(A\cap B)$ for every Borel set $A$ and every $n\ge1$.
\item \emph{General position.} Almost surely, for every $n\ge1$, each affine hyperplane contains at most $d$ of the
observations $X_1,\dots,X_n$. Indeed, for distinct indices $i_0,\dots,i_d$, the corresponding observations lie in a
common affine hyperplane if and only if
\[
\det\bigl(X_{i_1}-X_{i_0},\dots,X_{i_d}-X_{i_0}\bigr)=0.
\]
The determinant is a non-zero polynomial in the $d(d+1)$ coordinates, so its zero set is Lebesgue-null. By
independence, the tuple has joint density $f^{\otimes(d+1)}$, so this event has probability zero. The assertion follows
by taking the countable union over all such tuples.
\end{enumerate}

In the interpolation identity of Lemma~\ref{lem:detpoint}(c), the open and closed half-spaces at $Q_n(u,\alpha)$ differ
only on their common boundary. By \Cone{} and \Cthree{}, this hyperplane has $P$-mass zero and, almost surely, contains
at most $d$ observations. Thus $\Kn(u,\alpha)$ equals the signed increment of $\Lam$ over $\widehat S_n(u,\alpha)$ up to
an error of at most $dn^{-1/2}$.

\begin{lemma}\label{lem:slabred}
Assume \Hone{}. Almost surely, for all $n\ge1$, all $u\in\Sd$ and $\alpha\in(0,1)$, with $q=Q(u,\alpha)$ and $q_n=Q_n(u,\alpha)$, the
following hold.
\begin{enumerate}[label=\textup{(\alph*)}]
\item $\Kn(u,\alpha)-\En(u,\alpha)=\sqrt n(F_u(q_n)-\alpha)$. If $\Kn(u,\alpha)<\En(u,\alpha)$, then $q_n<q$. If $\Kn(u,\alpha)>\En(u,\alpha)$, then $q_n>q$.
\item $P(\widehat S_n(u,\alpha))=n^{-1/2}\abs{\En(u,\alpha)-\Kn(u,\alpha)}\le n^{-1/2}\norm\Lam_{\Sd}$ and
\[
\bigl\lvert\,\abs{\Kn(u,\alpha)}-\abs{\Lam(\widehat S_n(u,\alpha))}\,\bigr\rvert\le d\,n^{-1/2}.
\]
\item The remainder satisfies
\begin{equation}\label{eq:red}
\abs{\Kn(u,\alpha)}\le\omega_n(n^{-1/2}\norm\Lam_{\Sd})+d\,n^{-1/2}.
\end{equation}
\end{enumerate}
\end{lemma}
\begin{proof}
Work on the probability-one event of \Cthree{}. Fix $n\ge1$, $u\in\Sd$ and $\alpha\in(0,1)$. Write $q=Q(u,\alpha)$,
$q_n=Q_n(u,\alpha)$ and $\widehat S_n=\widehat S_n(u,\alpha)$.

\emph{(a).} By~\eqref{eq:Kn},
\[
\Kn(u,\alpha)-\En(u,\alpha)=\sqrt n\,\bigl(F_u(q_n)-\alpha\bigr).
\]
Since $F_u(q)=\alpha$ by \Cone{}, monotonicity of $F_u$ gives $q_n<q$ if $\Kn(u,\alpha)<\En(u,\alpha)$, and $q_n>q$ if
$\Kn(u,\alpha)>\En(u,\alpha)$.

\emph{(b).} By (a) and Lemma~\ref{lem:detpoint}(a),
\[
P(\widehat S_n)=\abs{F_u(q_n)-F_u(q)}=n^{-1/2}\abs{\En(u,\alpha)-\Kn(u,\alpha)}\le n^{-1/2}\norm\Lam_{\Sd}.
\]
Put $H=H(u,q)$, $H_n=H(u,q_n)$ and $H_n^-=H^-(u,q_n)$. By Lemma~\ref{lem:detpoint}(c), for some $\theta\in[0,1]$,
\[
\Kn(u,\alpha)=\Lam(H)-\Lam(H_n)+(1-\theta)\Lam(H_n\setminus H_n^-).
\]
The difference $\Lam(H)-\Lam(H_n)$ equals $\operatorname{sgn}(q-q_n)\Lam(\widehat S_n)$, with $\operatorname{sgn}(0)=0$. By
\Cone{}, the hyperplane $\{x:\sca xu=q_n\}$ has $P$-mass zero. Hence, by \Cthree{},
\[
0\le\Lam(H_n\setminus H_n^-)=n^{-1/2}\#\{i\le n:\sca{X_i}u=q_n\}\le dn^{-1/2}.
\]
It follows that
\[
\bigl\lvert\Kn(u,\alpha)-\operatorname{sgn}(q-q_n)\Lam(\widehat S_n)\bigr\rvert\le dn^{-1/2}.
\]
In particular, $\bigl\lvert\abs{\Kn(u,\alpha)}-\abs{\Lam(\widehat S_n)}\bigr\rvert\le dn^{-1/2}$.

\emph{(c).} Put $\gamma_n=n^{-1/2}\norm\Lam_{\Sd}$. By \Cone{}, $F_u\bigl(Q(u,\tfrac1{2n})\bigr)=\tfrac1{2n}$. Since
$nF_{n,u}\bigl(Q(u,\tfrac1{2n})\bigr)$ is an integer, $\norm\Lam_{\Sd}\ge1/(2\sqrt n)$, so $\gamma_n>0$. The slab $\widehat S_n$ is a difference of two half-spaces, and by (b)
its mass is at most $\gamma_n$. Proposition~\ref{prop:osc}(a) gives
\[
\abs{\Lam(\widehat S_n)}\le\omega_n(\gamma_n).
\]
Combining
this with (b) gives
\[
\abs{\Kn(u,\alpha)}\le\omega_n(\gamma_n)+dn^{-1/2},
\]
which proves~\eqref{eq:red}.
\end{proof}

Fix $n\ge1$ and let
\[
\delta\ge n^{-1/2}\bigl(\norm{\En}_{\cU\times(0,1)}+\norm{\Kn}_{\cU\times(0,1)}\bigr).
\]
On the probability-one event of Lemma~\ref{lem:slabred}, part (b) gives $P(\widehat S_n(u,\alpha))\le\delta$ for every
$(u,\alpha)\in\cU\times(0,1)$. Since $\widehat S_n(u,\alpha)$ has normal $u\in\cU$, it follows that
$\abs{\Lam(\widehat S_n(u,\alpha))}\le\Om(\delta)$. Taking the supremum in Lemma~\ref{lem:slabred}(b) gives
\begin{equation}\label{eq:red2}
\norm{\Kn}_{\cU\times(0,1)}\le\Om(\delta)+dn^{-1/2}.
\end{equation}

\section{Geometry of small slabs and sharp upper bounds}\label{sec:upper}
Sections~\ref{sec:upper}--\ref{sec:complete} prove Theorem~\ref{thm:sharp}. The intermediate results are stated under
the working hypotheses \Hone{}, introduced in Section~\ref{sec:red}, and \Htwo{}, \Htwop{} and \Hthree{}, introduced below. The
relevant implications of \CH{} are established in Lemmas~\ref{lem:hypP} and~\ref{lem:hypU}.
Remark~\ref{rem:hyp} records the assumptions needed for each conclusion.

By~\eqref{eq:red2}, an upper bound for $\norm{\Kn}_{\cU\times(0,1)}$ follows from an upper bound for $\Om(\delta)$ at a
scale $\delta$ slightly above $n^{-1/2}\norm{\En}_{\cU\times(0,1)}$. Proposition~\ref{prop:osc} gives the order
$\sqrt{d\,\delta\log(1/\delta)}$, with an unspecified constant. For the sharp upper bound, Lemma~\ref{lem:net} constructs a finite family of slabs with control of both endpoint
errors. Proposition~\ref{prop:tail} applies Bernstein's inequality on this family and uses $\omega_n$ to control the
approximation error.

\subsection{Direction sets and two geometric estimates}\label{sec:elem}
Throughout Sections~\ref{sec:upper}--\ref{sec:complete}, let $d\ge2$ and $1\le k\le d-1$, as in
Theorem~\ref{thm:sharp}. The upper bounds use a covering of $\cU$ by Euclidean balls. The lower-bound construction in
Section~\ref{sec:lower} also requires, near each $u_0\in\cU$, a family of directions separated up to sign. For
$u,u'\in\Sd$, put
\[
d_\pm(u,u')=\min\{\norm{u-u'},\norm{u+u'}\}.
\]
\begin{itemize}[leftmargin=3.2em]
\item[\Htwo{}] \emph{Covering.} The set $\cU\subseteq\Sd$ is compact. There exists $C_\cU>0$ such that, for every
$0<\varepsilon\le1$, $\cU$ can be covered by at most $C_\cU\varepsilon^{-k}$ closed balls of radius $\varepsilon$ centred at
points of $\cU$.
\item[\Htwop{}] \emph{Local packing.} There are $c_\cU,r_\cU>0$ such that, for every $u_0\in\cU$ and
$0<\varepsilon\le r\le r_\cU$, the set $\cU\cap B(u_0,r)$ contains at least $c_\cU(r/\varepsilon)^k$ points that are
pairwise at $d_\pm$-distance at least $\varepsilon$.
\end{itemize}
By Lemma~\ref{lem:hypU} (Appendix~\ref{app:hyp}), every non-empty compact embedded $C^1$ submanifold of $\Sd$ of
dimension $k$, with or without boundary, satisfies \Htwo{} and \Htwop{}. Under \Hone{}, Lemma~\ref{lem:dirint} bounds the mass of the symmetric
difference of two half-spaces at a common threshold in terms of the distance between their normals. For two slabs, it
bounds the mass of their intersection in terms of their widths and the $d_\pm$-separation of their normals.

\begin{lemma}\label{lem:dirint}
Assume \Hone{} and let $u,u'\in\Sd$.
\begin{enumerate}[label=\textup{(\alph*)}]
\item For every $y\in\R$,
\[
P\bigl(H(u,y)\triangle H(u',y)\bigr)\le2MR\,\norm{u-u'}.
\]
\item If $u'\ne\pm u$, then for all $a<b$ and $a'<b'$,
\[
P\bigl(S(u,a,b)\cap S(u',a',b')\bigr)\le\sqrt2\,\norm f_\infty\,\abs{B^{d-2}}R^{d-2}\,\frac{(b-a)(b'-a')}{d_\pm(u,u')}.
\]
\end{enumerate}
\end{lemma}

\noindent On $B(0,R)$, changing the normal from $u$ to $u'$ changes the projection by at most $R\norm{u-u'}$. The
projected-density bound \Cone{} then gives part (a). For part (b), the intersection $S(u,a,b)\cap S(u',a',b')$ projects onto a
parallelogram in $\operatorname{span}\{u,u'\}$ of area $(b-a)(b'-a')/\sin\theta$, where $\theta$ is the angle between the
normals. Each section of $B(0,R)$ orthogonal to this plane has $(d-2)$-dimensional volume at most $\abs{B^{d-2}}R^{d-2}$.
The intersection probability is therefore bounded by the area of the parallelogram times
$\norm f_\infty\abs{B^{d-2}}R^{d-2}$. The estimate in part (b) follows from $\sin\theta\ge d_\pm(u,u')/\sqrt2$. The proof is
given in Appendix~\ref{app:dirint}.

\subsection{The sharp oscillation bound}\label{sec:osc}

Throughout this subsection, assume \Hone{} and \Htwo{}. By \Hone{} and \Cone{}, $1=F_u(R)-F_u(-R)\le2MR$, so
$MR\ge\frac12$.

\begin{lemma}\label{lem:net}
For every $0<\eta,\delta\le1$, there is a finite family $\cN=\cN(\eta,\delta)$ of slabs with normals in $\cU$ such that
\begin{enumerate}[label=\textup{(\alph*)}]
\item \emph{Size and mass.}
\[
\abs{\cN}\le60\,C_\cU(8MR)^k\eta^{-(k+2)}\delta^{-(k+1)},
\]
and $P(S')\le(1+\eta)\delta$ for every $S'\in\cN$.
\item \emph{Endpoint approximation.} For every slab $S(u,a,b)$ with $u\in\cU$, $a<b$ and $P(S(u,a,b))\le\delta$, there
is a slab $S(u',a',b')\in\cN$ such that
\[
P\bigl(H(u,a)\triangle H(u',a')\bigr)\le\eta\delta/2\qquad\text{and}\qquad P\bigl(H(u,b)\triangle H(u',b')\bigr)\le\eta\delta/2 .
\]
\end{enumerate}
\end{lemma}

\noindent The construction combines an $\eta\delta/(8MR)$-net of $\cU$ with a grid of probability levels of mesh
$\eta\delta/4$. For fixed $\eta$, there are $O_\eta(\delta^{-k})$ directions and $O_\eta(\delta^{-1})$ lower levels per
direction, while the mass constraint leaves only $O_\eta(1)$ upper levels for each lower level. The proof is given in
Appendix~\ref{app:net}.

\begin{proposition}\label{prop:tail}
There is a universal constant $K_0$ such that, for every $\varepsilon\in(0,1]$, there are $\delta_1(\varepsilon)>0$, depending only on
$\varepsilon$, $k$ and $d$, and $C_\varepsilon<\infty$, depending only on $\varepsilon$, $k$, $d$, $C_\cU$, $M$ and $R$, with the
following property. If $n\ge1$ and $\delta\in(0,\delta_1(\varepsilon)]$ satisfy
\[
n\delta\ge K_0d^2\varepsilon^{-2}\log(1/\delta),
\]
then, with probability at least $1-C_\varepsilon\delta^{\varepsilon(k+1)}$,
\[
\Om(\delta)\le(1+4\varepsilon)\sqrt{2(k+1)\,\delta\log(1/\delta)} .
\]
\end{proposition}
\begin{proof}
Fix $0<\varepsilon\le1$. Let $C_1\ge1$ be the universal constant in Proposition~\ref{prop:osc}(b), and put
\[
\eta=\frac{\varepsilon^2(k+1)}{12C_1^2d},\qquad\delta_1(\varepsilon)=\frac{\eta}{2e},\qquad K_0=72C_1^2,\qquad
C_\varepsilon=120\,C_\cU(8MR)^k\eta^{-(k+2)}+1.
\]
Since $k+1\le d$ and $C_1\ge1$, we have $\eta\le\varepsilon^2\le1$. Fix $0<\delta\le\delta_1(\varepsilon)$, write
$L=\log(1/\delta)$, and suppose $n\delta\ge K_0d^2\varepsilon^{-2}L$. Let $\cN=\cN(\eta,\delta)$ be the family of
Lemma~\ref{lem:net}.

\emph{Step 1: Reduction to the net.} Let $S=S(u,a,b)$ be a slab with $u\in\cU$, $a<b$ and $P(S)\le\delta$, and choose
$S'=S(u',a',b')\in\cN$ as in Lemma~\ref{lem:net}(b). Then
\[
\Lam(S)-\Lam(S')=\bigl[\Lam(H(u,b))-\Lam(H(u',b'))\bigr]-\bigl[\Lam(H(u,a))-\Lam(H(u',a'))\bigr].
\]
By Lemma~\ref{lem:net}(b), $H(u,a)\triangle H(u',a')$ and $H(u,b)\triangle H(u',b')$ have $P$-mass at most
$\eta\delta/2$. Proposition~\ref{prop:osc}(c) therefore bounds each bracket in absolute value by
$2\omega_n(\eta\delta/2)$, and
\[
\Om(\delta)\le\max_{S'\in\cN}\abs{\Lam(S')}+4\omega_n(\eta\delta/2).
\]

\emph{Step 2: Maximum over the net.} Put $v=(1+\eta)\delta$ and $r=(1+\varepsilon)\sqrt{2(k+1)vL}$. By
Lemma~\ref{lem:net}(a), $P(S')\le v$ for every $S'\in\cN$. Since $K_0d^2\ge k+1$, the hypothesis on $n\delta$ gives
$n\delta\ge(k+1)L/\varepsilon^2$. Using also $1+\varepsilon\le2$ and $v\ge\delta$,
\[
\frac r{3\sqrt n\,v}=\frac{1+\varepsilon}3\sqrt{\frac{2(k+1)L}{nv}}\le\frac23\sqrt{\frac{2(k+1)L}{n\delta}}
\le\frac{2\sqrt2}3\,\varepsilon\le\varepsilon.
\]
Bernstein's inequality (Input~\ref{inp:bern}(a)), applied to $nP_n(S')$, yields
\[
\begin{aligned}
\PP\bigl(\abs{\Lam(S')}\ge r\bigr)&\le2\exp\Bigl(-\frac{r^2}{2(v+r/(3\sqrt n))}\Bigr)\\
&\le2\exp\Bigl(-\frac{r^2}{2v(1+\varepsilon)}\Bigr)=2\delta^{(1+\varepsilon)(k+1)}.
\end{aligned}
\]
A union bound and the cardinality estimate in Lemma~\ref{lem:net}(a) therefore give
\[
\PP\Bigl(\max_{S'\in\cN}\abs{\Lam(S')}\ge r\Bigr)\le120\,C_\cU(8MR)^k\eta^{-(k+2)}\delta^{\varepsilon(k+1)}.
\]

\emph{Step 3: Approximation error.} Apply Proposition~\ref{prop:osc}(b) with $\gamma=\eta\delta/2$ and $x=\varepsilon(k+1)L$.
Since $\delta\le\eta/(2e)$ and $\varepsilon(k+1)\le d$,
\[
\log(e/\gamma)=L+\log(2e/\eta)\le2L,\qquad d\log(e/\gamma)+x\le3dL.
\]
Thus, outside an event of probability at most $e^{-x}=\delta^{\varepsilon(k+1)}$,
\[
4\omega_n(\eta\delta/2)\le4C_1\sqrt{\frac{3d\eta\delta L}2}+\frac{12C_1dL}{\sqrt n}\le2\varepsilon\sqrt{2(k+1)\delta L}.
\]
By the choice of $\eta$, $4C_1\sqrt{3d\eta\delta L/2}=\varepsilon\sqrt{2(k+1)\delta L}$. Since
$n\delta\ge72C_1^2d^2L/\varepsilon^2$, also $12C_1dL/\sqrt n\le\varepsilon\sqrt{2(k+1)\delta L}$.

Combining the bounds on the net maximum and the approximation error gives, with probability at least
$1-C_\varepsilon\delta^{\varepsilon(k+1)}$,
\[
\Om(\delta)\le\bigl[(1+\varepsilon)\sqrt{1+\eta}+2\varepsilon\bigr]\sqrt{2(k+1)\delta L}\le(1+4\varepsilon)\sqrt{2(k+1)\delta L},
\]
since $\sqrt{1+\eta}\le1+\eta/2\le1+\varepsilon^2/2$ and $(1+\varepsilon)(1+\varepsilon^2/2)\le1+2\varepsilon$ for
$0<\varepsilon\le1$.
\end{proof}

The next lemma gives the almost-sure bound on $\Om(\delta_n)$ needed in Theorem~\ref{thm:upas} for all sufficiently
large $n$, with $\delta_n=c\sqrt{\LL n/n}$ and $c>0$ fixed. For small $\varepsilon>0$, the upper bound $C_\varepsilon\delta_n^{\varepsilon(k+1)}$ on the failure probability in Proposition~\ref{prop:tail} is not summable over $n$, so the
Borel--Cantelli lemma does not apply directly.

\begin{lemma}\label{lem:block}
Let $c>0$ and $\delta_n=c\sqrt{\LL n/n}$. For every $\varepsilon\in(0,1]$, almost surely, for all sufficiently large $n$,
\[
\Om(\delta_n)\le(1+5\varepsilon)\sqrt{2(k+1)\,\delta_n\log(1/\delta_n)} .
\]
\end{lemma}

\noindent The proof, given in Appendix~\ref{app:block}, applies Proposition~\ref{prop:tail} along the geometric
subsequence $n_j=\lfloor(1+\tau)^j\rfloor$, with $\tau$ of order $\varepsilon^2(k+1)/d$, and uses a maximal inequality to
control the increments between $n_j$ and $n_{j+1}$.

\subsection{Upper bounds}\label{sec:upperbd}
We now use the slab oscillation bounds to estimate $\norm{\Kn}$ over $\cU\times(0,1)$. By~\eqref{eq:red2},
almost surely,
\[
\norm{\Kn}\le\Om(\delta)+dn^{-1/2}\qquad\text{whenever}\qquad\delta\ge n^{-1/2}\bigl(\norm{\En}+\norm{\Kn}\bigr),
\]
where both norms are taken over $\cU\times(0,1)$. For the upper bound in probability, we apply
Proposition~\ref{prop:tail} on a finite grid of deterministic scales and choose a grid point just above this random
threshold. For the almost-sure upper bound, the iterated-logarithm bound of Lemma~\ref{lem:blil} allows us to apply
Lemma~\ref{lem:block} at a deterministic scale of order $\sqrt{(\LL n)/n}$.

\begin{theorem}\label{thm:upprob}
Assume \Hone{} and \Htwo{}. Then, for every $\varepsilon\in(0,1]$,
\[
\PP^*\Bigl(n^{1/4}\norm{\Kn}_{\cU\times(0,1)}>(1+8\varepsilon)\sqrt{k+1}\,(\log n)^{1/2}\norm{\En}_{\cU\times(0,1)}^{1/2}\Bigr)\longrightarrow0.
\]
\end{theorem}
\begin{proof}
Fix $0<\varepsilon\le1$ and $0<t_0<1\le T_0$. Throughout the proof, the norms of $\En$ and $\Kn$ are taken over
$\cU\times(0,1)$. By \Cone{}, Assumption~\ref{ass:A} holds. Since $d$ is fixed, Corollary~\ref{cor:as} gives, almost
surely, for all sufficiently large $n$,
\[
\norm{\Kn}\le\frac1{\log n}.
\]

\emph{Step 1: Choice of scale.} Put
\[
\delta_i=\frac{t_0}{\sqrt n}(1+\varepsilon)^i,\qquad0\le i\le I,\qquad
I=\Bigl\lceil\frac{\log(2T_0/t_0)}{\log(1+\varepsilon)}\Bigr\rceil.
\]
The number of scales is independent of $n$, and
\[
\frac{t_0}{\sqrt n}=\delta_0\le\frac{2T_0}{\sqrt n}\le\delta_I\le\frac{2(1+\varepsilon)T_0}{\sqrt n}.
\]
Since $\delta_I\to0$ and $n\delta_0/\log(1/\delta_0)\to\infty$, Proposition~\ref{prop:tail} applies at every grid point
for all sufficiently large $n$. Let $G_n$ be the event on which
\[
\Om(\delta_i)\le(1+4\varepsilon)\sqrt{2(k+1)\delta_i\log(1/\delta_i)}\qquad\text{for all }0\le i\le I.
\]
By a union bound,
\[
\PP(G_n^c)\le(I+1)C_\varepsilon\delta_I^{\varepsilon(k+1)}\longrightarrow0.
\]
On $G_n$, suppose that $t_0\le\norm{\En}\le T_0$ and $\norm{\Kn}\le1/\log n$. For all sufficiently large $n$,
\[
\widehat\delta=n^{-1/2}\bigl(\norm{\En}+\norm{\Kn}\bigr)\in[\delta_0,\delta_I].
\]
Choose the smallest grid point $\delta_i\ge\widehat\delta$. Then $\delta_i\le(1+\varepsilon)\widehat\delta$,
and~\eqref{eq:red2} gives
\[
\begin{aligned}
\norm{\Kn}&\le\Om(\delta_i)+\frac d{\sqrt n}\\
&\le(1+4\varepsilon)\sqrt{1+\varepsilon}\,\sqrt{2(k+1)\widehat\delta\log(1/\widehat\delta)}+\frac d{\sqrt n}.
\end{aligned}
\]
Since $\norm{\En}\ge t_0$,
\[
\widehat\delta\le\frac{\norm{\En}}{\sqrt n}\Bigl(1+\frac1{t_0\log n}\Bigr),\qquad
\log(1/\widehat\delta)\le\tfrac12\log n+\log(1/t_0).
\]
Consequently,
\[
\frac{n^{1/4}\norm{\Kn}}{\sqrt{k+1}\,(\log n)^{1/2}\norm{\En}^{1/2}}\le(1+4\varepsilon)\sqrt{1+\varepsilon}+o(1),
\]
where the $o(1)$ is deterministic and depends only on $n$, $t_0$ and $d$. For $0<\varepsilon\le1$,
\[
(1+4\varepsilon)\sqrt{1+\varepsilon}\le(1+4\varepsilon)(1+\varepsilon/2)\le1+\tfrac{13}2\varepsilon<1+8\varepsilon.
\]
Thus the asserted upper bound holds on these events for all sufficiently large $n$.

\emph{Step 2: Removal of the cutoffs.} Let
\[
D_n=\Bigl\{n^{1/4}\norm{\Kn}>(1+8\varepsilon)\sqrt{k+1}\,(\log n)^{1/2}\norm{\En}^{1/2}\Bigr\}.
\]
The argument above shows that, for all sufficiently large $n$, outside the null event of Lemma~\ref{lem:slabred},
\[
D_n\subseteq G_n^c\cup\{\norm{\Kn}>1/\log n\}\cup\{\norm{\En}<t_0\}\cup\{\norm{\En}>T_0\}.
\]
The grid estimate gives $\PP(G_n^c)\to0$. Since $\norm{\Kn}\le1/\log n$ almost surely for all sufficiently large $n$,
we have $\PP(\norm{\Kn}>1/\log n)\to0$. By the Donsker property of the half-spaces (Input~\ref{inp:vw}),
\[
\norm{\En}\rightsquigarrow\Sigma=\sup_{(u,\alpha)\in\cU\times(0,1)}\bigl\lvert\mathbb B_P(H(u,Q(u,\alpha)))\bigr\rvert.
\]
Hence, by the portmanteau theorem,
\[
\limsup_{n\to\infty}\PP^*(D_n)\le\PP(\Sigma\le t_0)+\PP(\Sigma\ge T_0).
\]
For any fixed $u_0\in\cU$, the half-space $H(u_0,Q(u_0,\tfrac12))$ has mass $\tfrac12$ by \Cone{}. Its Brownian bridge
coordinate has law $\mathcal N(0,\tfrac14)$, so $\PP(\Sigma=0)=0$. Since $\Sigma$ is finite almost surely and $D_n$ does
not depend on $t_0$ and $T_0$, letting $t_0\downarrow0$ and $T_0\uparrow\infty$ gives $\PP^*(D_n)\to0$.
\end{proof}

\begin{theorem}\label{thm:upas}
Assume \Hone{} and \Htwo{}. Then
\[
\limsup_{n\to\infty}\frac{n^{1/4}\norm{\Kn}_{\cU\times(0,1)}}{(\log n)^{1/2}(\LL n)^{1/4}}\le2^{-1/4}\sqrt{k+1}\qquad\text{a.s.}
\]
\end{theorem}
\begin{proof}
Fix $0<\varepsilon\le1$ and put
\[
\delta_n=(1+2\varepsilon)\sqrt{\frac{\LL n}{2n}}.
\]
Throughout, the norms of $\En$ and $\Kn$ are taken over $\cU\times(0,1)$. By \Cone{}, Assumption~\ref{ass:A} holds.
Since $d$ is fixed, Corollary~\ref{cor:as} and Lemma~\ref{lem:blil} give, almost surely, for all sufficiently large $n$,
\[
\norm{\Kn}\le\frac1{\log n},\qquad\norm{\En}\le\norm\Lam_\cU\le(1+\varepsilon)\sqrt{\frac{\LL n}2}.
\]
Consequently,
\[
n^{-1/2}\bigl(\norm{\En}+\norm{\Kn}\bigr)\le n^{-1/2}\Bigl((1+\varepsilon)\sqrt{\frac{\LL n}2}+\frac1{\log n}\Bigr)\le\delta_n
\]
for all sufficiently large $n$. On the probability-one event of Lemma~\ref{lem:slabred}, \eqref{eq:red2} therefore
gives $\norm{\Kn}\le\Om(\delta_n)+dn^{-1/2}$.

Apply Lemma~\ref{lem:block} with $c=(1+2\varepsilon)/\sqrt2$. Since $\delta_n\ge n^{-1/2}$ for all sufficiently large
$n$, we have $\log(1/\delta_n)\le\frac12\log n$. Thus, almost surely, for all sufficiently large $n$,
\[
\begin{aligned}
\norm{\Kn}&\le(1+5\varepsilon)\sqrt{(k+1)\delta_n\log n}+dn^{-1/2}\\
&=(1+5\varepsilon)(1+2\varepsilon)^{1/2}\,2^{-1/4}\sqrt{k+1}\,n^{-1/4}(\log n)^{1/2}(\LL n)^{1/4}+dn^{-1/2}.
\end{aligned}
\]
Since $dn^{-1/2}=o\bigl(n^{-1/4}(\log n)^{1/2}(\LL n)^{1/4}\bigr)$, the limsup in the theorem is at most
\[
(1+5\varepsilon)(1+2\varepsilon)^{1/2}\,2^{-1/4}\sqrt{k+1}\qquad\text{almost surely}.
\]
Letting $\varepsilon\downarrow0$ along a sequence gives the claim.
\end{proof}

\section{Conditional lower bounds}\label{sec:lower}
The lower bound is the main difficulty. The quantile slab $\widehat S_n(u,\alpha)$ has random endpoints, determined by
the same observations that produce its empirical increment, so a large-deviation bound for a fixed family of slabs
does not apply to it directly. In addition, its mass $n^{-1/2}\abs{\En(u,\alpha)-\Kn(u,\alpha)}$ is itself random. We proceed in
four steps.

\emph{(i) Localisation} (Section~\ref{sec:geo}). We fix an \emph{anchor} $(u_0,\alpha_0)$, put $q_0=Q(u_0,\alpha_0)$ and
$\zeta=1/\log n$, and choose a side of $\alpha_0$.

The \emph{cell} consists of the directions within a distance $r_n$ of $u_0$, with $r_n$ of order $\zeta$, and the levels on
that side of $\alpha_0$ at distance between $\zeta/4$ and $\zeta$. The \emph{window} $W$ is the intersection of the ball $B$
of \Hone{} with a slab of normal $u_0$, adjacent to the hyperplane $\{x:\sca x{u_0}=q_0\}$ on the corresponding side. Its
mass is of order $1/\log n$.

For every $(u,\alpha)$ in the cell, the restrictions of $H(u,Q(u,\alpha))$ and $H_0=H(u_0,q_0)$ to $B$ are nested and
differ only in $W$. Hence, almost surely, $\En(u,\alpha)$ is within $\omega_n(P(W))$ of the anchor value
$c_n=\En(u_0,\alpha_0)$, and $c_n$ depends only on which observations lie outside $W$ and on their positions.

\emph{(ii) Conditioning and packing} (Section~\ref{sec:geo}). Conditionally on which observations lie outside $W$ and
on their positions, the observations in $W$ are independent with common law $P(\cdot\mid W)$, and the anchor value $c_n$
is fixed. On the lower side we consider positive anchor values, and on the upper side negative ones.

For $v=\abs{c_n}/\sqrt n$ with $\abs{c_n}$ between a positive constant and $\log n$, we construct $v^{-(k+1)+o(1)}$ slabs
of mass $v$, indexed by points of the cell and contained in $W$. The local packing bound \Htwop{} and
Lemma~\ref{lem:dirint}(b) allow us to choose these slabs with pairwise intersections of mass at most $(\log n)^{-a}v$,
for a fixed $a\ge6$.

\emph{(iii) A large increment} (Sections~\ref{sec:core}--\ref{sec:approx}). Fix $0<\varepsilon\le\tfrac14$. When
the anchor value satisfies the conditions above and $\abs{\Lam(W)}\le1$, a conditional second-moment argument for weakly
overlapping counts shows that, with high conditional probability, one of these slabs $T$ satisfies
\[
\Lam(T)\ge(1-2\varepsilon)\sqrt{(k+1)\,v\log n}.
\]

\emph{(iv) Transfer} (Section~\ref{sec:approx}). Since $\Kn$ is small compared with $c_n$, the quantile slab at the
chosen $(u,\alpha)$ has mass close to $v$ and shares an endpoint with the packed slab. The difference of the two
increments is controlled by $\omega_n$, and Lemma~\ref{lem:slabred} transfers the increment to $\Kn$.

\smallskip
Besides \Hone{} and \Htwop{}, the construction needs a lower bound on the increments of the projected distribution
functions on a trimmed range of levels:
\begin{itemize}[leftmargin=3.2em]

\item[\Hthree{}] Let $0<\alpha_-<\alpha_+<1$ and $\Delta=[\alpha_-,\alpha_+]$. There are $m>0$ and $\gamma_0\in(0,1]$ such that for every $u\in\cU$ and
$Q(u,\alpha_-)-\gamma_0\le y\le y'\le Q(u,\alpha_+)+\gamma_0$: $\ F_u(y')-F_u(y)\ge m(y'-y)$.
\end{itemize}
Under the hypotheses of Theorem~\ref{thm:sharp}, \Hthree{} holds on every trimmed range $[\delta,1-\delta]$
(Lemma~\ref{lem:hypP}, Appendix~\ref{app:hyp}). The construction is carried out on a fixed trimmed interval.
Section~\ref{sec:complete} removes this restriction by combining the construction with control of the extreme
levels, which establishes~\eqref{eq:sharp1} over $\cU\times(0,1)$. For~\eqref{eq:sharp2}, the lower bound obtained on a
trimmed interval also bounds the full-range supremum from below. Together with the full-range upper bound, it
yields the almost-sure assertion.

\subsection{Cells, windows, conditioning and packing}\label{sec:geo}

The scale $\zeta$ controls the variation of the quantile level within a cell, and $r_n$ is the radius of its direction
ball. The window has width $w$. By Lemma~\ref{lem:geo}(c), it contains every slab of the cell. Throughout this
section, for $n\ge2$, we put
\[
\zeta=\zeta_n=\frac1{\log n},\qquad r_n=\frac{\zeta}{8MR},\qquad w=w_n=\frac{2\zeta}{m}+2R\,r_n=\Bigl(\frac2m+\frac1{4M}\Bigr)\zeta,
\]
so that $2MR\,r_n=\zeta/4$ and $2R\,r_n=\zeta/(4M)$. We assume in this section that $n$ is large enough that
\[
w\le\gamma_0,\qquad r_n\le1,\qquad 6\zeta<\alpha_+-\alpha_-.
\]
Whenever \Htwop{} is assumed, we also require $r_n\le r_\cU$. Recall that $B=B(0,R)$ is the closed ball in \Hone{}.

An \emph{anchor} is a pair $(u_0,\alpha_0)$ with $u_0\in\cU$ and $\alpha_0\in[\alpha_-+3\zeta,\alpha_+-3\zeta]$. For an
anchor we write
\[
q_0=Q(u_0,\alpha_0),\qquad H_0=H(u_0,q_0),\qquad c_n=\En(u_0,\alpha_0)=\Lam(H_0),
\]
and we call $c_n$ the \emph{anchor value}.

We associate two \emph{configurations} with an anchor: the lower configuration $\sigma=+1$ and the upper configuration
$\sigma=-1$. Each consists of a cell $\cC$ of directions and levels, a window $W$, and a family of slabs $T(u,\alpha,v)$.

The cell restricts directions to distance $r_n$ from $u_0$, and levels to one side of $\alpha_0$:
\[
\cC=\{u\in\cU:\norm{u-u_0}\le r_n\}\times
\begin{cases}
[\alpha_0-\zeta,\alpha_0-\zeta/4], & \sigma=+1,\\[2pt]
[\alpha_0+\zeta/4,\alpha_0+\zeta], & \sigma=-1.
\end{cases}
\]
The window lies on the same side of the hyperplane $\{\sca x{u_0}=q_0\}$:
\[
W=
\begin{cases}
\{x\in B:q_0-w<\sca x{u_0}\le q_0\}, & \sigma=+1,\\[2pt]
\{x\in B:q_0<\sca x{u_0}\le q_0+w\}, & \sigma=-1.
\end{cases}
\]
For $(u,\alpha)\in\cC$ and $0<v\le\zeta$, define
\[
T(u,\alpha,v)=
\begin{cases}
B\cap S\bigl(u,Q(u,\alpha-v),Q(u,\alpha)\bigr), & \sigma=+1,\\[2pt]
B\cap S\bigl(u,Q(u,\alpha),Q(u,\alpha+v)\bigr), & \sigma=-1.
\end{cases}
\]
The lower configuration is used on $\{c_n>0\}$, the upper one on $\{c_n<0\}$.

\begin{lemma}\label{lem:geo}
Assume \Hone{} and \Hthree{}. Fix an anchor and a configuration $\sigma$, and let $(u,\alpha)\in\cC$ and $0<v\le\zeta$. Write
$H_\alpha=H(u,Q(u,\alpha))$. Then the following hold.
\begin{enumerate}[label=\textup{(\alph*)}]
\item \emph{Quantile comparisons.} For every $\beta\in(0,1)$,
\[
\abs{Q(u,\beta)-Q(u_0,\beta)}\le R\norm{u-u_0}.
\]
For $\beta\in\Delta$,
\[
\frac{\abs{\beta-\alpha_0}}{M}\le\abs{Q(u_0,\beta)-q_0}\le\frac{\abs{\beta-\alpha_0}}{m},
\]
and $Q(u_0,\beta)-q_0$ has the sign of $\beta-\alpha_0$.
\item \emph{Half-space inclusions.} Inside $B$,
\[
\begin{array}{lll}
\sigma=+1: & H_\alpha\subseteq H_0, & H_0\setminus H_\alpha\subseteq W,\\[2pt]
\sigma=-1: & H_0\subseteq H_\alpha, & H_\alpha\setminus H_0\subseteq W.
\end{array}
\]
\item \emph{Slab containment, mass and width.}
\[
T(u,\alpha,v)\subseteq W,\qquad P(T(u,\alpha,v))=v.
\]
The width of $T(u,\alpha,v)$ satisfies
\[
\abs{Q(u,\alpha-\sigma v)-Q(u,\alpha)}\le\frac vm.
\]
\item \emph{Window mass.}
\[
2\zeta\le mw\le P(W)\le Mw=C_W\zeta,\qquad C_W=\frac{2M}{m}+\frac14.
\]
\end{enumerate}
\end{lemma}

\noindent Changing the normal from $u_0$ to $u$ moves the projection and its quantile by at most $R\,r_n$ each. The gap
of $\zeta/4$ between the cell levels and $\alpha_0$ separates the corresponding quantiles in direction $u_0$ by at least
$\zeta/(4M)=2R\,r_n$, which gives the nesting in part (b). The slab endpoints are at most $2\zeta$ from $\alpha_0$ on the
probability scale, so $w=2\zeta/m+2R\,r_n$ suffices to contain the slabs in $W$. The proof is given in
Appendix~\ref{app:geo}.

\paragraph{The outside $\sigma$-field.}\label{par:outside}
Fix an anchor and a configuration. Let $Y_i=X_i$ if $X_i\notin W$, and $Y_i=\partial$ (a cemetery point) otherwise, and put
\[
\cG=\sigma(Y_1,\dots,Y_n),\qquad N=\#\{i\le n:\ X_i\in W\},\qquad P_W=P(\cdot\cap W)/P(W).
\]
Thus $\cG$ is generated by the sample points outside $W$ and by the indices of the points inside $W$. By
Lemma~\ref{lem:geo}(d), $0<P(W)<1$ for $n$ large. Conditionally on $\cG$, the $N$ points in $W$ are i.i.d.\ with law
$P_W$. Indeed, for every $I_0\subseteq\{1,\dots,n\}$ and Borel sets $A_i,B_i$, independence gives
\[
\PP\bigl(X_i\in A_i\cap W\ (i\in I_0),\ X_i\in B_i\setminus W\ (i\notin I_0)\bigr)=\prod_{i\in I_0}P(A_i\cap W)\prod_{i\notin I_0}P(B_i\setminus W).
\]
Since $P(A_i\cap W)=P(W)\,P_W(A_i)$, on each event $\{\{i:X_i\in W\}=I_0\}$ the inside coordinates are independent of the
outside ones, with law $P_W^{\otimes\abs{I_0}}$.

\begin{lemma}\label{lem:cond}
Assume \Hone{} and \Hthree{}. Fix an anchor and a configuration, with $\cG$, $N$ and $P_W$ as defined above. Then the
following hold.
\begin{enumerate}[label=\textup{(\alph*)}]
\item \emph{Measurability.} $c_n$ and $\Lam(W)=(N-nP(W))/\sqrt n$ are $\cG$-measurable, and $c_n$ takes at most $n+1$
values.
\item \emph{Decomposition.} Let $P^W_N$ be the empirical measure of the $N$ points in $W$, and
$\Lambda^W_N=\sqrt N(P^W_N-P_W)$. On $\{N\ge1\}$, for every Borel $T\subseteq W$,
\[
\Lam(T)=\sqrt{N/n}\,\Lambda^W_N(T)+P_W(T)\,\Lam(W).
\]
\item \emph{Localisation.} Almost surely, for every $(u,\alpha)\in\cC$,
\[
\abs{\En(u,\alpha)-c_n}\le\omega_n(P(W)).
\]
\end{enumerate}
\end{lemma}
\begin{proof}
\emph{(a).} The variables $Y_1,\dots,Y_n$ determine $N=\#\{i:Y_i=\partial\}$, so $\Lam(W)=(N-nP(W))/\sqrt n$
is $\cG$-measurable. In the lower configuration ($\sigma=+1$), $W\subseteq H_0$. In the upper configuration ($\sigma=-1$),
$W\cap H_0=\emptyset$. Hence
\[
nP_n(H_0)=\sum_{i:\,Y_i\ne\partial}\ind_{H_0}(Y_i)+\ind_{\{\sigma=+1\}}N.
\]
Thus the anchor value $c_n=\sqrt n\bigl(P_n(H_0)-P(H_0)\bigr)$ is $\cG$-measurable. Since $nP_n(H_0)$ is an integer
between $0$ and $n$, $c_n$ takes at most $n+1$ values.

\emph{(b).} On $\{N\ge1\}$, every Borel set $T\subseteq W$ satisfies $P_n(T)=(N/n)P^W_N(T)$ and
$P(T)=P(W)P_W(T)$. Therefore
\[
\begin{aligned}
\Lam(T)&=\frac N{\sqrt n}\bigl(P^W_N(T)-P_W(T)\bigr)+\sqrt n\Bigl(\frac Nn-P(W)\Bigr)P_W(T)\\
&=\sqrt{\frac Nn}\,\Lambda^W_N(T)+P_W(T)\,\Lam(W).
\end{aligned}
\]

\emph{(c).} Work on the probability-one event of \Ctwo{}, and fix $(u,\alpha)\in\cC$. Write
$H_\alpha=H(u,Q(u,\alpha))$. Put $D=H_0\setminus H_\alpha$ and $D'=H_\alpha\setminus H_0$ in the lower configuration
($\sigma=+1$), and $D=H_\alpha\setminus H_0$ and $D'=H_0\setminus H_\alpha$ in the upper configuration ($\sigma=-1$). By
Lemma~\ref{lem:geo}(b), $D\cap B\subseteq W$ and $D'\cap B=\emptyset$. By \Ctwo{}, $D'$ has zero $P$- and $P_n$-mass,
while $P(D)\le P(W)$. Since $D$ is a difference of two half-spaces, Proposition~\ref{prop:osc}(a) gives
\[
\abs{\En(u,\alpha)-c_n}=\abs{\Lam(H_\alpha)-\Lam(H_0)}=\abs{\Lam(D)-\Lam(D')}=\abs{\Lam(D)}\le\omega_n(P(W)).
\]
\end{proof}

\begin{lemma}\label{lem:pack}
Assume \Hone{}, \Htwop{} and \Hthree{}. Let $\eta'\in(0,1)$, and put
\[
c_2=\frac{\sqrt2\,\norm f_\infty\abs{B^{d-2}}R^{d-2}}{m^2},\qquad c_1=\frac{c_2}{\eta'}.
\]
For every $v>0$ satisfying
\[
v\le\frac{\zeta}{8},\qquad c_1v\le r_n,
\]
define
\[
L(v)=\Bigl\lceil c_\cU\Bigl(\frac{r_n}{c_1v}\Bigr)^k\frac{\zeta}{4v}\Bigr\rceil .
\]
For every anchor and configuration, there is a family
\[
\cT(v)=\{T_l=T(u_l,\alpha_l,v):1\le l\le L(v)\},\qquad(u_l,\alpha_l)\in\cC,
\]
such that
\[
T_l\subseteq W,\qquad P(T_l)=v,\qquad P(T_l\cap T_{l'})\le\eta'v\quad(l\ne l').
\]
If $\eta'=(\log n)^{-a}$ with $a>0$, then
\[
\log L(v)\ge(k+1)\log\frac1v-\bigl(k(1+a)+1\bigr)\LL n-C_3,
\]
where $C_3$ depends only on $k$, $c_\cU$, $M$, $R$ and $c_2$.
\end{lemma}
\begin{proof}
By \Htwop{} with $r=r_n\le r_\cU$ and $\varepsilon=c_1v\le r_n$, choose
\[
\Bigl\lceil c_\cU\Bigl(\frac{r_n}{c_1v}\Bigr)^k\Bigr\rceil
\]
directions in $\cU\cap B(u_0,r_n)$, pairwise at $d_\pm$-distance at least $c_1v$. For each direction, choose the levels
\[
\alpha_i=
\begin{cases}
\alpha_0-\zeta/4-2iv, & \sigma=+1,\\
\alpha_0+\zeta/4+2iv, & \sigma=-1,
\end{cases}
\qquad 0\le i<\Bigl\lfloor\frac{3\zeta}{8v}\Bigr\rfloor.
\]
These levels satisfy $2iv\le3\zeta/4-2v$ for every index $i$, so they lie in the level interval of $\cC$. Since
$v\le\zeta/8$,
\[
\Bigl\lfloor\frac{3\zeta}{8v}\Bigr\rfloor\ge\frac{3\zeta}{8v}-1\ge\frac{\zeta}{4v}.
\]
The product of the direction and level counts is an integer that is at least
\[
c_\cU\Bigl(\frac{r_n}{c_1v}\Bigr)^k\frac{\zeta}{4v},
\]
and hence at least its ceiling $L(v)$. We may therefore choose $L(v)$ distinct pairs $(u_l,\alpha_l)\in\cC$ and set
$T_l=T(u_l,\alpha_l,v)$ for $1\le l\le L(v)$. By Lemma~\ref{lem:geo}(c), each $T_l$ lies in $W$, has mass $v$ and has
width at most $v/m$.

Slabs with the same normal are disjoint. Indeed, their level intervals, $(\alpha_i-v,\alpha_i]$ in the lower
configuration and $(\alpha_i,\alpha_i+v]$ in the upper configuration, are disjoint, and $Q(u,\cdot)$ is non-decreasing.
For slabs with different normals, $d_\pm(u_l,u_{l'})\ge c_1v>0$, so $u_{l'}\ne\pm u_l$. Each $T_l$ is the intersection
of $B$ with a slab of normal $u_l$ and width at most $v/m$, so Lemma~\ref{lem:dirint}(b) gives
\[
P(T_l\cap T_{l'})\le\frac{\sqrt2\,\norm f_\infty\abs{B^{d-2}}R^{d-2}}{c_1v}\Bigl(\frac vm\Bigr)^2=\frac{c_2}{c_1}\,v=\eta'v.
\]
Finally, by the definition of $L(v)$,
\[
\log L(v)\ge(k+1)\log\frac1v+\log c_\cU+k\log r_n-k\log c_1+\log\zeta-\log4.
\]
For $\eta'=(\log n)^{-a}$, substituting $r_n=(8MR\log n)^{-1}$, $\zeta=(\log n)^{-1}$ and $c_1=c_2(\log n)^a$ gives the
stated bound.
\end{proof}

\subsection{The second-moment lemma}\label{sec:core}
Lemma~\ref{lem:pack} provides a large family of slabs of equal probability mass with small pairwise intersections. To
obtain the lower bound, we need at least one of these slabs to have a large positive empirical increment. The following
lemma bounds the probability that all the increments remain below
\[
(1-\varepsilon)\sqrt{2\vartheta\log L},
\]
where $L$ is the number of sets and $\vartheta$ their common probability mass. For fixed $\varepsilon>0$, the bound
becomes small as $L$ grows, provided the pairwise intersections are sufficiently small and the expected number of
observations in each set is sufficiently large. We state the result for general measurable sets and apply it in
Section~\ref{sec:approx}, conditionally on $\cG$, to the observations in $W$.

\begin{lemma}\label{lem:core}
Let $P'$ be a probability measure and $T_1,\dots,T_L$ measurable sets, with $L\ge8$, such that
\[
P'(T_l)=\vartheta,\qquad P'(T_l\cap T_{l'})\le\eta'\vartheta\quad(l\ne l'),
\]
where $\vartheta\in(0,1]$ and $\eta'\in(0,1)$. Let $Y_1,\dots,Y_N$, $N\ge1$, be i.i.d.\ with law $P'$ and empirical
measure $P'_N$, and set
\[
\Lambda_N=\sqrt N(P'_N-P'),\qquad\mu=N\vartheta.
\]
Then, for every $\varepsilon\in(0,\tfrac12]$,
\[
\PP\Bigl(\max_{1\le l\le L}\Lambda_N(T_l)\le z\sqrt\vartheta\Bigr)\le C_\star\Bigl\{\sqrt{\log L}\,L^{-(2\varepsilon-\varepsilon^2)}+\Theta_L\Bigr\},
\]
where
\[
z=(1-\varepsilon)\sqrt{2\log L},\qquad\Theta_L=\sqrt{\eta'}\,\log L+\frac{(\log L)^{3/2}}{\sqrt\mu},
\]
and $C_\star$ is a universal constant.
\end{lemma}

\noindent The proof is given in Appendix~\ref{app:core}. After Poissonisation, we count the sets whose empirical
increments exceed the threshold $z\sqrt\vartheta$. The moderate-deviation estimate of Lemma~\ref{lem:poi} controls the
expected number of these exceedances, while the bound on pairwise intersections controls their dependence. A
second-moment estimate then bounds the probability that there are no exceedances.

\subsection{Large slab increments and the remainder}\label{sec:approx}

We now connect the slab families constructed above to the remainder $\Kn$. For a fixed anchor, we choose the slab mass
$v=\abs{c_n}/\sqrt n$. Lemma~\ref{lem:approx} compares the increment over $T(u,\alpha,v)$ with $\Kn(u,\alpha)$, with
an error controlled by the empirical-process modulus. Lemma~\ref{lem:family} then combines the packing of
Lemma~\ref{lem:pack} with the second-moment bound of Lemma~\ref{lem:core}, conditionally on $\cG$. It shows that,
except on an event of small probability, the family contains a slab with a large positive increment whenever $\sigma c_n$
lies in a prescribed range $[c_-,c_+]$ and $\abs{\Lam(W)}\le1$. Together, these lemmas yield the lower bounds in
probability and almost surely proved in Section~\ref{sec:complete}.

\begin{lemma}\label{lem:approx}
Assume \Hone{} and \Hthree{}, and let $n$ satisfy the conditions of Section~\ref{sec:geo}. On the probability-one event of \Ctwo{}
and \Cthree{}, the following holds for every anchor and configuration $\sigma$. Let $(u,\alpha)\in\cC$, put
$v=\abs{c_n}/\sqrt n$, and suppose that
\[
\sigma c_n>\omega_n(P(W))+\abs{\Kn(u,\alpha)},\qquad v\le\zeta.
\]
Then, for every $\gamma'>0$ satisfying
\[
\gamma'\ge\frac{\omega_n(P(W))+\abs{\Kn(u,\alpha)}}{\sqrt n},
\]
we have
\[
\abs{\Kn(u,\alpha)}\ge\abs{\Lam(T(u,\alpha,v))}-\omega_n(\gamma')-\frac d{\sqrt n}.
\]
\end{lemma}
\begin{proof}
We work on the probability-one event of \Ctwo{} and \Cthree{}, and set
\[
q=Q(u,\alpha),\qquad q_n=Q_n(u,\alpha),\qquad q_v=Q(u,\alpha-\sigma v),
\]
with the notation $\widehat S_n=\widehat S_n(u,\alpha)$ and $T=T(u,\alpha,v)$. The level $\alpha-\sigma v$ lies in $\Delta$
by the definition of $\cC$ and the condition $v\le\zeta$.

\emph{Step 1: Position of the empirical quantile.} By Lemma~\ref{lem:cond}(c) and the assumption
$\sigma c_n>\omega_n(P(W))+\abs{\Kn(u,\alpha)}$,
\[
\sigma\En(u,\alpha)\ge\sigma c_n-\omega_n(P(W))>\abs{\Kn(u,\alpha)}.
\]
Since $\sigma\Kn(u,\alpha)\le\abs{\Kn(u,\alpha)}$, it follows that $\sigma(\En(u,\alpha)-\Kn(u,\alpha))>0$.
Lemma~\ref{lem:slabred}(a) gives $q_n<q$ when $\sigma=+1$, and $q_n>q$ when $\sigma=-1$.

\emph{Step 2: Comparison of the slabs.} The slabs $\widehat S_n$ and $T$ share the endpoint $q$. By \Ctwo{}, since $T\subseteq B$,
\[
\Lam(\widehat S_n)-\Lam(T)=\sigma\bigl\{\Lam(H(u,q_v))-\Lam(H(u,q_n))\bigr\}.
\]
The half-spaces $H(u,q_v)$ and $H(u,q_n)$ have the same normal and are therefore nested. Their symmetric difference
has mass
\[
\abs{F_u(q_v)-F_u(q_n)}=\abs{P(\widehat S_n)-v}.
\]
Since $\sigma(\En(u,\alpha)-\Kn(u,\alpha))>0$ and $v=\sigma c_n/\sqrt n$, Lemma~\ref{lem:slabred}(b) gives
\[
P(\widehat S_n)-v=\frac{\sigma}{\sqrt n}\bigl(\En(u,\alpha)-c_n-\Kn(u,\alpha)\bigr).
\]
Since $\abs{\En(u,\alpha)-c_n}\le\omega_n(P(W))$ by Lemma~\ref{lem:cond}(c),
\[
\abs{P(\widehat S_n)-v}\le\frac{\omega_n(P(W))+\abs{\Kn(u,\alpha)}}{\sqrt n}\le\gamma'.
\]
Proposition~\ref{prop:osc}(c) gives
\[
\abs{\Lam(\widehat S_n)-\Lam(T)}\le\omega_n(\gamma').
\]

\emph{Step 3: Conclusion.} By Lemma~\ref{lem:slabred}(b),
\[
\begin{aligned}
\abs{\Kn(u,\alpha)}&\ge\abs{\Lam(\widehat S_n)}-\frac d{\sqrt n}\\
&\ge\abs{\Lam(T)}-\omega_n(\gamma')-\frac d{\sqrt n},
\end{aligned}
\]
which proves the claim.
\end{proof}

\paragraph{Setting of Lemma~\ref{lem:family}.}
Assume \Hone{}, \Htwop{} and \Hthree{}. As in Section~\ref{sec:elem}, $d$ is the ambient dimension and $k$ is the
exponent in the local packing bound \Htwop{}. Fix $a\ge6$ and $0<\varepsilon\le\tfrac14$.

At sample size $n$, let $g=(u_0,\alpha_0)$ be an anchor and $\sigma\in\{-1,+1\}$ a configuration as in
Section~\ref{sec:geo}. Write $W$ for the corresponding window. Let $0<c_-\le c_+\le\log n$. We use Lemma~\ref{lem:pack} with $\eta'=(\log n)^{-a}$, so that $c_1=c_2(\log n)^a$.
Recall that $\zeta=1/\log n$ and $r_n=\zeta/(8MR)$. For all sufficiently large $n$, every $s\in[c_-/\sqrt n,c_+/\sqrt n]$
satisfies
\[
s\le\frac{\log n}{\sqrt n}\le\frac{\zeta}{8},\qquad c_1s\le\frac{c_2(\log n)^{a+1}}{\sqrt n}\le r_n.
\]
Put
\[
c_n=\Lam\bigl(H(u_0,Q(u_0,\alpha_0))\bigr),\qquad v=\frac{\abs{c_n}}{\sqrt n}.
\]
By Lemma~\ref{lem:cond}(a), $v$ takes at most $n+1$ values. For each possible value $s$ in this interval, fix a
deterministic family $\cT(s)$ given by Lemma~\ref{lem:pack}. Let
\[
\mathcal V=\bigl\{c_-\le\sigma c_n\le c_+,\ \abs{\Lam(W)}\le1\bigr\}.
\]
Let $\cE$ be the event that $c_-\le\abs{c_n}\le c_+$ and the selected family $\cT(v)$ contains a slab $T$ satisfying
\[
\Lam(T)\ge(1-2\varepsilon)\sqrt{(k+1)v\log n}.
\]

\begin{lemma}\label{lem:family}
For every $c_{\rm low}>0$, there exists $n_0$, depending only on $a$, $c_{\rm low}$, $\varepsilon$, $k$, $d$ and the
constants in \Hone{}, \Htwop{} and \Hthree{}, such that for every $n\ge n_0$,
\[
\PP(\mathcal V\setminus\cE)\le C_\star(k+3)(\log n)^{1-a/2}
\]
uniformly over all anchors and configurations at sample size $n$ and all thresholds $c_{\rm low}\le c_-\le c_+\le\log n$.
Here $C_\star$ is the universal constant of Lemma~\ref{lem:core}.
\end{lemma}
\begin{proof}
On $\mathcal V$, we have $c_-\le\sigma c_n=\abs{c_n}\le c_+$, so $v=\abs{c_n}/\sqrt n$ lies in the interval on which the
families were chosen. Throughout the proof, $n_0$ may be increased with the dependence stated in the lemma.

\emph{Step 1: Size of the families.} On $\mathcal V$, write $L=L(v)=\abs{\cT(v)}$. Since
\[
\frac{c_{\rm low}}{\sqrt n}\le v\le\frac{\log n}{\sqrt n},\qquad\log(1/v)\ge\tfrac12\log n-\LL n,
\]
the lower bound of Lemma~\ref{lem:pack} gives
\[
\log L\ge\frac{k+1}2\log n-\bigl[(k+1)+k(1+a)+1\bigr]\LL n-C_3.\tag{$*$}
\]
For the upper bound, $r_n\le1$, $\zeta/4\le1$ and $c_1=c_2(\log n)^a\ge1$ for all sufficiently large $n$. The definition
of $L(v)$ therefore gives
\[
L\le c_\cU v^{-(k+1)}+1\le c_\cU\Bigl(\frac{\sqrt n}{c_{\rm low}}\Bigr)^{k+1}+1\le n^{k+1}.
\]
Consequently, for $n\ge n_0$,
\[
\frac{k+1}4\log n\le\log L\le(k+1)\log n,\qquad L\ge8.
\]

\emph{Step 2: Probability of the bad event.} Let $\cG$, $N$, $P_W$ and $\Lambda^W_N$ be as in Lemma~\ref{lem:cond}. By part
(a) of that lemma, $c_n$ and $\Lam(W)$ are $\cG$-measurable. Thus $\mathcal V\in\cG$, and $N$ is $\cG$-measurable by
definition. Conditioning on $\cG$ therefore fixes $N$ and, on $\mathcal V$, the family $\cT(v)$, since a deterministic
family was chosen for each possible value of $v$.

On $\mathcal V$, we have $\abs{\Lam(W)}\le1$, and Lemma~\ref{lem:geo}(d) gives $P(W)\ge2/\log n$. Hence
\[
\frac N{nP(W)}=1+\frac{\Lam(W)}{\sqrt n\,P(W)}\ge1-\frac{\log n}{2\sqrt n}\ge\frac12.\tag{$**$}
\]
In particular, $N\ge1$. Conditionally on $\cG$, the $N$ observations in $W$ are independent with common law $P_W$.
Each $T\in\cT(v)$ lies in $W$ and has $P$-mass $v$. Thus, by Lemma~\ref{lem:pack},
\[
P_W(T)=\vartheta:=\frac v{P(W)}\in(0,1],\qquad P_W(T\cap T')\le(\log n)^{-a}\vartheta\quad(T\ne T').
\]
By $(**)$, the mean count in each slab satisfies
\[
\mu:=N\vartheta\ge\frac{nv}2\ge\frac{c_{\rm low}\sqrt n}2.
\]
Put $z=(1-\varepsilon)\sqrt{2\log L}$. Let $F$ be the event that $\mathcal V$ holds and
\[
\max_{T\in\cT(v)}\Lambda^W_N(T)\le z\sqrt\vartheta.
\]
On $\mathcal V$, we have $L\ge8$, $N\ge1$ and $0<\varepsilon\le\tfrac12$. Since $\mathcal V\in\cG$, Lemma~\ref{lem:core}
applied conditionally on $\cG$, with $P'=P_W$ and $\eta'=(\log n)^{-a}$, gives, on $\mathcal V$,
\[
\begin{aligned}
&\PP(F\mid\cG)\\
&\qquad\le C_\star\Bigl\{\sqrt{\log L}\,L^{-(2\varepsilon-\varepsilon^2)}+(\log n)^{-a/2}\log L+\frac{(\log L)^{3/2}}{\sqrt\mu}\Bigr\}.
\end{aligned}
\]
By Step~1 and the lower bound on $\mu$, for $n\ge n_0$,
\[
\begin{aligned}
\sqrt{\log L}\,L^{-(2\varepsilon-\varepsilon^2)}&\le\sqrt{(k+1)\log n}\,n^{-(k+1)(2\varepsilon-\varepsilon^2)/4}\le(\log n)^{1-a/2},\\
(\log n)^{-a/2}\log L&\le(k+1)(\log n)^{1-a/2},\\
\frac{(\log L)^{3/2}}{\sqrt\mu}&\le\sqrt{\frac2{c_{\rm low}}}\,\bigl((k+1)\log n\bigr)^{3/2}n^{-1/4}\le(\log n)^{1-a/2}.
\end{aligned}
\]
Since $F\subseteq\mathcal V$, integrating the conditional bound over $\mathcal V$ gives
\[
\PP(F)\le C_\star(k+3)(\log n)^{1-a/2}.\tag{$***$}
\]

\emph{Step 3: From the window process to $\Lam$.} On $\mathcal V\setminus F$, some $T\in\cT(v)$ satisfies
$\Lambda^W_N(T)>z\sqrt\vartheta$. By Lemma~\ref{lem:cond}(b),
\[
\Lam(T)=\sqrt{\frac Nn}\,\Lambda^W_N(T)+\vartheta\,\Lam(W).
\]
Since $\sqrt{N/n}\,\sqrt\vartheta=\sqrt{N/(nP(W))}\,\sqrt v$, inequality $(**)$, together with $\abs{\Lam(W)}\le1$ and
$\vartheta\le v\log n/2$ from Lemma~\ref{lem:geo}(d), gives
\[
\Lam(T)\ge(1-\varepsilon)\sqrt{2v\log L}\,\sqrt{1-\frac{\log n}{2\sqrt n}}-\frac{v\log n}2.
\]
By $(*)$,
\[
\frac{2\log L}{(k+1)\log n}\ge1-\tau_n,\qquad\tau_n=\frac{2\bigl(k(2+a)+2\bigr)\LL n+2C_3}{(k+1)\log n}\longrightarrow0,
\]
and $v\le\log n/\sqrt n$ gives $\tfrac12\sqrt{v\log n/(k+1)}\le\log n/(2n^{1/4})$. Dividing by $\sqrt{(k+1)v\log n}$, we
obtain
\[
\frac{\Lam(T)}{\sqrt{(k+1)v\log n}}\ge(1-\varepsilon)\sqrt{1-\tau_n}\,\sqrt{1-\frac{\log n}{2\sqrt n}}-\frac{\log n}{2n^{1/4}}\ge1-2\varepsilon
\]
for $n\ge n_0$.

Thus $\cE$ holds on $\mathcal V\setminus F$, so $\mathcal V\setminus\cE\subseteq F$. The asserted bound follows from
$(***)$.
\end{proof}

\section{Completion of the exact asymptotics}\label{sec:complete}
Section~\ref{sec:upper} proved the upper bounds in Theorem~\ref{thm:sharp}, and Section~\ref{sec:lower} constructed the
slab families needed for the lower bounds. Section~\ref{sec:lowprob} uses a grid of anchors to prove the lower bound in
probability on a trimmed range $\Delta$. Section~\ref{sec:lowas} uses a single anchor at the median and a recurrence
argument along a geometric subsequence to prove the almost-sure lower bound. In Section~\ref{sec:assembly}, control of
the half-space process at extreme levels allows us to remove the trimming in~\eqref{eq:sharp1}. We then combine the lower
bounds with Theorems~\ref{thm:upprob} and~\ref{thm:upas} to complete the proof of Theorem~\ref{thm:sharp}.
Section~\ref{sec:remarks} identifies the hypotheses used in each part of the proof and discusses which estimates would
need to change for a non-degenerate Gaussian law.

\subsection{Lower bound in probability on a trimmed range}\label{sec:lowprob}

\begin{theorem}\label{thm:lowprob}
Assume \Hone{}, \Htwo{}, \Htwop{} and \Hthree{}. Then, for every $\varepsilon>0$,
\[
\PP_*\Bigl(n^{1/4}\norm{\Kn}_{\cU\times\Delta}\ \ge\ (1-\varepsilon)\sqrt{k+1}\,(\log n)^{1/2}\norm{\En}_{\cU\times\Delta}^{1/2}\Bigr)\longrightarrow1\qquad(n\to\infty).
\]
\end{theorem}
Here $\PP_*$ denotes inner probability. By Appendix~\ref{sec:meas}, the scalar suprema are universally measurable, so
$\PP_*=\PP$ for the event of the theorem on the completed probability space.

\begin{proof}[Proof of Theorem~\ref{thm:lowprob}]
Fix $0<\varepsilon\le\tfrac14$ and $0<2t_0<T_0<\infty$. Throughout the proof, the norms of $\En$ and $\Kn$ are taken over
$\cU\times\Delta$. Write
\[
s_n=n^{-1/4}(\log n)^{1/2},\qquad\zeta=\frac1{\log n},\qquad r_n=\frac{\zeta}{8MR}.
\]
We work on the probability-one event of \Ctwo{} and \Cthree{}.

\emph{Step 1: Approximation by anchors.} Take $n$ sufficiently large that the standing conditions of
Section~\ref{sec:geo} hold and $T_0\le1/\zeta=\log n$. Put
\[
\Delta'_n=[\alpha_-+3\zeta,\alpha_+-3\zeta].
\]
By \Htwo{}, there is an $r_n$-net $\cU_n\subseteq\cU$ with at most $C_\cU r_n^{-k}$ points. Choose a $\zeta$-net
$A_n\subseteq\Delta'_n$ with at most $\log n+2$ points, and put $\Gamma_n=\cU_n\times A_n$. Then
\[
\abs{\Gamma_n}\le C_\Gamma(\log n)^{k+1}.
\]

For every $(u,\alpha)\in\cU\times\Delta$, there is $g=(u_0,\alpha_0)\in\Gamma_n$ with $\norm{u-u_0}\le r_n$ and
$\abs{\alpha-\alpha_0}\le4\zeta$. To compare the two quantile half-spaces, put $q'=Q(u_0,\alpha)$. By \Cone{},
$F_{u_0}(q')=\alpha$, so Lemma~\ref{lem:dirint}(a) gives
\[
\abs{F_u(q')-\alpha}\le P\bigl(H(u,q')\triangle H(u_0,q')\bigr)\le2MR\,r_n.
\]
Changing first the threshold to $q'$, then the direction to $u_0$, and finally the level to $\alpha_0$, we obtain
\[
P\bigl(H(u,Q(u,\alpha))\triangle H(u_0,Q(u_0,\alpha_0))\bigr)\le4MR\,r_n+\abs{\alpha-\alpha_0}\le\tfrac92\zeta.
\]

By Lemma~\ref{lem:geo}(d), $P(W_{g,\sigma})\le C_W\zeta$ for every anchor and configuration. Put
$C_W'=\max\{5,C_W\}$, so that both the half-space symmetric difference and each window have mass at most $C_W'\zeta$. By Proposition~\ref{prop:osc}(c),
\[
\max_{g\in\Gamma_n}\abs{c_n(g)}\ge\norm{\En}-2\omega_n(C_W'\zeta).\tag{$*$}
\]

The same modulus controls every window. With $q_0=Q(u_0,\alpha_0)$, we have $W_{g,\sigma}=B\cap S$, where
$S=S(u_0,q_0-w,q_0)$ if $\sigma=+1$ and $S=S(u_0,q_0,q_0+w)$ if $\sigma=-1$. By \Ctwo{}, $\Lam(W_{g,\sigma})=\Lam(S)$.
The slab $S$ is a difference of two half-spaces, and $P(S)=P(W_{g,\sigma})\le C_W\zeta$ by
Lemma~\ref{lem:geo}(d). Proposition~\ref{prop:osc}(a) gives
\[
\max_{g,\sigma}\abs{\Lam(W_{g,\sigma})}\le\omega_n(C_W'\zeta).
\]

\emph{Step 2: Good events.} Put
\[
\beta_n=(\log n)^{-1/4},\qquad\gamma_n=\frac{2\beta_n}{\sqrt n}.
\]
By Proposition~\ref{prop:osc}(b) with $x=\LL n$, with probability tending to one,
\[
\omega_n(C_W'\zeta)\le\beta_n,\qquad\omega_n(\gamma_n)+\frac d{\sqrt n}\le\varepsilon\sqrt{(k+1)t_0}\,s_n.\tag{$**$}
\]
Indeed, for fixed $d$, the proposition gives a bound of order $\sqrt{\LL n/\log n}=o(\beta_n)$ at the first scale. At
the second scale it gives
\[
O\bigl(n^{-1/4}(\log n)^{3/8}+n^{-1/2}\log n\bigr)=o(s_n).
\]

Also, \Cone{} implies Assumption~\ref{ass:A}. Since $n^{-1/4}(\log n)^{1/2}(\LL n)^{1/4}=o(\beta_n)$,
Corollary~\ref{cor:as} gives $\norm{\Kn}\le\beta_n$ almost surely for all sufficiently large $n$.

For each $g\in\Gamma_n$ and $\sigma\in\{-1,+1\}$, fix the families $\cT_{g,\sigma}(s)$ as in the setting of
Lemma~\ref{lem:family}, with $a=2k+8$, $c_-=t_0$ and $c_+=T_0$. Consider the inequality
\[
\Lam(T)\ge(1-2\varepsilon)\sqrt{(k+1)v\log n},\qquad v=\abs{c_n(g)}/\sqrt n.\tag{$***$}
\]
Let $\cE_*$ be the event that every pair $(g,\sigma)$ satisfying $t_0\le\sigma c_n(g)\le T_0$ and
$\abs{\Lam(W_{g,\sigma})}\le1$ admits a slab $T\in\cT_{g,\sigma}(v)$ satisfying $(***)$. For each fixed pair $(g,\sigma)$, Lemma~\ref{lem:family} with $c_{\rm low}=t_0$ bounds the probability that these
conditions hold and the selected family contains no such slab by $C_\star(k+3)(\log n)^{-k-3}$. A union bound gives
\[
\PP(\cE_*^c)\le2\abs{\Gamma_n}\,C_\star(k+3)(\log n)^{-k-3}=O\bigl((\log n)^{-2}\bigr).
\]

\emph{Step 3: Choice of the anchor and configuration.} Suppose that $2t_0\le\norm{\En}\le T_0$, that $(**)$ and $\norm{\Kn}\le\beta_n$ hold, and that $\cE_*$ occurs. Choose
$g\in\Gamma_n$ maximising $\abs{c_n(g)}$. By $(*)$ and $(**)$, for all sufficiently large $n$,
\[
t_0\le(1-\varepsilon)\norm{\En}\le\abs{c_n(g)}\le\norm{\En}\le T_0.
\]

Take $\sigma=\operatorname{sgn}(c_n(g))$. Since $\abs{\Lam(W_{g,\sigma})}\le\beta_n\le1$, the event $\cE_*$ gives a slab
$T=T(u,\alpha,v)$ satisfying $(***)$, with $(u,\alpha)\in\cC_{g,\sigma}$.

\emph{Step 4: Transfer to $\Kn$.} The cell $\cC_{g,\sigma}$ is contained in $\cU\times\Delta$, since its levels lie in
$[\alpha_0-\zeta,\alpha_0+\zeta]\subseteq\Delta$. By $(**)$, monotonicity of $\omega_n$, and $\norm{\Kn}\le\beta_n$, we
have, for all sufficiently large $n$,
\[
\omega_n(P(W_{g,\sigma}))+\abs{\Kn(u,\alpha)}\le2\beta_n<t_0\le\sigma c_n(g),\qquad
v=\frac{\abs{c_n(g)}}{\sqrt n}\le\frac{T_0}{\sqrt n}\le\zeta.
\]

Lemma~\ref{lem:approx} therefore applies with $\gamma'=\gamma_n=2\beta_n/\sqrt n$. Using $(**)$, $(***)$, and
$\abs{c_n(g)}\ge t_0$, we obtain
\[
\begin{aligned}
\norm{\Kn}\ge\abs{\Kn(u,\alpha)}&\ge\Lam(T)-\omega_n(\gamma_n)-d/\sqrt n\\
&\ge(1-3\varepsilon)\sqrt{k+1}\,s_n\,\abs{c_n(g)}^{1/2}\\
&\ge(1-3\varepsilon)(1-\varepsilon)^{1/2}\sqrt{k+1}\,s_n\,\norm{\En}^{1/2}\\
&\ge(1-4\varepsilon)\sqrt{k+1}\,s_n\,\norm{\En}^{1/2}.
\end{aligned}
\]

\emph{Step 5: Removal of the cutoffs.} Put
\[
D_n=\Bigl\{n^{1/4}\norm{\Kn}<(1-4\varepsilon)\sqrt{k+1}\,(\log n)^{1/2}\norm{\En}^{1/2}\Bigr\},
\]
and let $\mathcal M_n$ be the event that both inequalities in $(**)$ hold. By Steps~2--4, for all sufficiently large $n$ and outside a null event,
\[
D_n\subseteq\{\norm{\En}<2t_0\}\cup\{\norm{\En}>T_0\}\cup\mathcal M_n^c\cup\{\norm{\Kn}>\beta_n\}\cup\cE_*^c.
\]
The last three events have outer probability tending to $0$, so
\[
\limsup_{n\to\infty}\PP^*(D_n)\le\limsup_{n\to\infty}\PP^*(\norm{\En}<2t_0)+\limsup_{n\to\infty}\PP^*(\norm{\En}>T_0).
\]

For the first term, fix $(u_*,\alpha_*)\in\cU\times\Delta$. By \Cone{} and the binomial central limit theorem,
\[
\En(u_*,\alpha_*)\rightsquigarrow Z,\qquad Z\sim\mathcal N\bigl(0,\alpha_*(1-\alpha_*)\bigr).
\]
Since $\norm{\En}\ge\abs{\En(u_*,\alpha_*)}$, the first limsup is at most $\PP(\abs Z\le2t_0)$, which tends to zero as
$t_0\downarrow0$.

For the second term, $\norm{\En}\le\norm\Lam_\cU$, and Proposition~\ref{prop:global} gives tightness in fixed dimension.

Since $D_n$ does not depend on $t_0$ or $T_0$, letting $t_0\downarrow0$ and $T_0\uparrow\infty$ gives
$\limsup_n\PP^*(D_n)=0$. Since $\varepsilon$ is arbitrary, the asserted lower bound holds with inner probability tending
to one.
\end{proof}

\subsection{Almost-sure lower bound}\label{sec:lowas}
The almost-sure upper bound in~\eqref{eq:sharp2} follows from Theorem~\ref{thm:upas}, which requires only \Hone{} and \Htwo{}.
It remains to prove the matching lower bound, which uses \Htwop{} and \Hthree{} near the median.

\begin{theorem}\label{thm:lowas}
Assume \Hone{}, \Htwop{} and \Hthree{} with $\tfrac12\in(\alpha_-,\alpha_+)$. Then
\[
\limsup_{n\to\infty}\frac{n^{1/4}\,\norm{\Kn}_{\cU\times(0,1)}}{(\log n)^{1/2}(\LL n)^{1/4}}\ \ge\ 2^{-1/4}\sqrt{k+1}\qquad\text{a.s.}
\]
\end{theorem}

\paragraph{Setting of the proof of Theorem~\ref{thm:lowas}.}
For the rest of this subsection, fix $u_0\in\cU$ and take $\alpha_0=\tfrac12$. Since $\tfrac12\in(\alpha_-,\alpha_+)$, the
pair $(u_0,\tfrac12)$ is an anchor for all sufficiently large $n$. As in Section~\ref{sec:geo}, we write
$q_0=Q(u_0,\tfrac12)$ and $H_0=H(u_0,q_0)$. Since $H_0$ does not depend on $n$, the anchor value
\[
c_n=\Lam(H_0)=\sqrt n\,\bigl(P_n(H_0)-\tfrac12\bigr)
\]
is a normalised sum of i.i.d.\ variables. The excursions of $c_n$ used below are positive, so we work with the lower
configuration $\sigma=+1$ of Section~\ref{sec:geo}. 

Fix $\varepsilon\in(0,\tfrac14]$ and $\theta\ge9$, and consider the geometric subsequence
\[
n_j=\lfloor\theta^j\rfloor,
\]
which is strictly increasing in $j$. Finally, set
\[
\kappa_\theta=\sqrt{1-1/\theta}-\frac1{\sqrt\theta},\qquad c_\theta=\frac{(1-\varepsilon)\kappa_\theta}{\sqrt2}.
\]
Note that $\kappa_\theta\ge0.6$ for $\theta\ge9$, and $\kappa_\theta\to1$ as $\theta\to\infty$. The next lemma shows that
the anchor value $c_{n_j}$ exceeds $c_\theta\sqrt{\LL n_j}$ infinitely often, almost surely. These positive excursions
allow us to apply Lemma~\ref{lem:family} in the lower configuration.

\begin{lemma}\label{lem:lil}
Assume \Hone{}. Then, almost surely,
\[
c_{n_j}=\Lambda_{n_j}(H_0)\ge c_\theta\sqrt{\LL n_j}\qquad\text{for infinitely many }j.
\]
\end{lemma}

\noindent The proof, given in Appendix~\ref{app:lil}, applies Petrov's moderate-deviation theorem to the independent
centred sums over the blocks $(n_{j-1},n_j]$. By the second Borel--Cantelli lemma, these sums exceed a positive multiple of
$\sqrt{n_j\LL n_j}$ for infinitely many $j$, almost surely. The Hartman--Wintner law of the iterated logarithm gives the
required lower bound for the centred sum up to $n_{j-1}$.

\begin{proof}[Proof of Theorem~\ref{thm:lowas}]
Fix $0<\varepsilon\le\tfrac14$ and $\theta\ge9$ as in the setting of Section~\ref{sec:lowas}. We use the anchor
$(u_0,\tfrac12)$ and the lower configuration $\sigma=+1$. Throughout the proof, $n=n_j=\lfloor\theta^j\rfloor$, with $j$
sufficiently large that the standing conditions of Section~\ref{sec:geo} hold for $n=n_j$ and $(u_0,\tfrac12)$ is an
anchor, which is possible since $\tfrac12\in(\alpha_-,\alpha_+)$. We write
\[
\ell_n=n^{-1/4}(\log n)^{1/2}(\LL n)^{1/4}.
\]
We work on the probability-one event of \Ctwo{} and \Cthree{} and of the almost-sure statements below.

By Lemma~\ref{lem:geo}(d), $P(W)\le C_W/\log n$. By \Ctwo{}, $\Lam(W)=\Lam(S)$ with $S=S(u_0,q_0-w,q_0)$, a difference
of two half-spaces with $P(S)=P(W)$. Proposition~\ref{prop:osc}(a) gives
\[
\abs{\Lam(W)}\le\omega_n(C_W/\log n).
\]

For all sufficiently large $n$, the two deterministic scales $C_W/\log n$ and $2/\sqrt n$ lie in $(0,1]$. Apply
Proposition~\ref{prop:osc}(b) at both scales with $x=2\LL n$. At each scale the exceptional probability is at most
$e^{-x}=(\log n)^{-2}$, which is summable along $n_j$ since $\log n_j\sim j\log\theta$. By the Borel--Cantelli lemma,
almost surely, for all sufficiently large $j$,
\[
\omega_n(C_W/\log n)\le C_{d,W}\sqrt{\frac{\LL n}{\log n}},\qquad\omega_n(2/\sqrt n)\le C_{d,W}\,n^{-1/4}\sqrt{\log n},\qquad
n=n_j,
\]
where $C_{d,W}$ depends only on $d$ and $C_W$. The first bound tends to zero, and the second is $o(\ell_n)$. Also,
\Cone{} implies Assumption~\ref{ass:A}, so Corollary~\ref{cor:as} gives $\norm{\Kn}_{\cU\times(0,1)}\to0$ almost surely.

Take $a=6$, $c_{\rm low}=1$, $c_-=c_\theta\sqrt{\LL n}$ and $c_+=\sqrt{\LL n}$, with $n=n_j$. Let $\mathcal V_n$ and
$\cE_n$ denote the events defined in the setting of Lemma~\ref{lem:family} for these thresholds. Since $0<c_\theta<1$,
we have $1\le c_-\le c_+\le\log n$ for all sufficiently large $j$. Lemma~\ref{lem:family} therefore gives, for all
sufficiently large $j$,
\[
\PP(\mathcal V_n\setminus\cE_n)\le C_\star(k+3)(\log n)^{-2}.
\]
Since $\log n_j\sim j\log\theta$, the bound is summable in $j$. By the Borel--Cantelli lemma, almost surely,
$\mathcal V_n\setminus\cE_n$ occurs for only finitely many $j$.

By Lemma~\ref{lem:lil}, $c_n\ge c_\theta\sqrt{\LL n}$ for infinitely many $j$, almost surely. Since $u_0\in\cU$,
$c_n=\Lam(H_0)\le\norm\Lam_\cU$, and Lemma~\ref{lem:blil} gives $\norm\Lam_\cU\le\sqrt{\LL n}$ for all sufficiently large
$j$. The bound $\abs{\Lam(W)}\le\omega_n(C_W/\log n)$ gives $\abs{\Lam(W)}\le1$ for all sufficiently large $j$. Thus
$\mathcal V_n\cap\cE_n$ occurs for infinitely many $j$.

At each sufficiently large such index, put $v=c_n/\sqrt n$. By the definition of $\cE_n$, there is a slab
$T=T(u,\alpha,v)$, with $(u,\alpha)\in\cC$, such that
\[
\Lam(T)\ge(1-2\varepsilon)\sqrt{(k+1)v\log n}.
\]
Since $\omega_n$ is non-decreasing and $P(W)\le C_W/\log n$, the bound on $\omega_n(C_W/\log n)$ and
$\norm{\Kn}_{\cU\times(0,1)}\to0$ give
\[
\omega_n(P(W))+\abs{\Kn(u,\alpha)}\le2<c_n,\qquad0<v\le\sqrt{\frac{\LL n}n}\le\zeta
\]
for all sufficiently large such indices, since $c_n\ge c_\theta\sqrt{\LL n}$ there. Lemma~\ref{lem:approx} therefore
applies with $\gamma'=2/\sqrt n$. Since $(u,\alpha)\in\cU\times(0,1)$,
\[
\begin{aligned}
\norm{\Kn}_{\cU\times(0,1)}\ge\abs{\Kn(u,\alpha)}&\ge\Lam(T)-\omega_n(2/\sqrt n)-\frac d{\sqrt n}\\
&\ge(1-2\varepsilon)\sqrt{(k+1)c_\theta}\,\ell_n-o(\ell_n).
\end{aligned}
\]
The second line uses $c_n\ge c_\theta\sqrt{\LL n}$, $\omega_n(2/\sqrt n)=o(\ell_n)$ and $d/\sqrt n=o(\ell_n)$.

This bound holds for infinitely many $n=n_j$. Consequently, almost surely,
\[
\limsup_{n\to\infty}\frac{\norm{\Kn}_{\cU\times(0,1)}}{\ell_n}\ge(1-2\varepsilon)\sqrt{(k+1)c_\theta}.
\]
Since $c_\theta=(1-\varepsilon)\kappa_\theta/\sqrt2$,
\[
(1-2\varepsilon)\sqrt{(k+1)c_\theta}=(1-2\varepsilon)(1-\varepsilon)^{1/2}\kappa_\theta^{1/2}\,2^{-1/4}\sqrt{k+1}.
\]
Taking $\varepsilon\downarrow0$ and $\theta\uparrow\infty$ along countable sequences, and using $\kappa_\theta\to1$, gives
the asserted lower bound $2^{-1/4}\sqrt{k+1}$.
\end{proof}

\subsection{\texorpdfstring{Proof of Theorem~\ref{thm:sharp}}{Proof of the main theorem}}\label{sec:assembly}

Theorem~\ref{thm:sharp} concerns the full range $\cU\times(0,1)$. Theorems~\ref{thm:upas} and~\ref{thm:lowas} already
give the upper and lower bounds in~\eqref{eq:sharp2} over this range. For~\eqref{eq:sharp1}, the lower bound of
Theorem~\ref{thm:lowprob} holds on a trimmed interval $\Delta_\delta$. Lemma~\ref{lem:ext} bounds $\abs{\En}$ at extreme
levels by $\omega_n(\delta)$. Comparing this bound with $\abs{\En}$ at the median in one fixed direction shows that, for
$\delta$ sufficiently small and then $n$ sufficiently large, the full and trimmed suprema coincide with probability
arbitrarily close to one. Theorem~\ref{thm:lowprob} then gives the full-range lower bound in~\eqref{eq:sharp1}.

\begin{lemma}\label{lem:ext}
Assume \Hone{}, let $\delta\in(0,\tfrac12)$, and set $\Delta_\delta=[\delta,1-\delta]$. Then, almost surely, for all $n$,
\[
\norm{\En}_{\cU\times((0,1)\setminus\Delta_\delta)}\le\omega_n(\delta).
\]
\end{lemma}
\begin{proof}
We work on the probability-one event of \Ctwo{}, so that all observations lie in $B=B(0,R)$. Fix $u\in\cU$. The half-spaces
$H(u,-2R)$ and $H(u,2R)$ have $P$- and $P_n$-mass $0$ and $1$ respectively. Hence
\[
\Lam(H(u,-2R))=\Lam(H(u,2R))=0.
\]
Moreover, for $\alpha\in(0,1)$, $-R\le Q(u,\alpha)\le R$ since $P(B)=1$, and $F_u(Q(u,\alpha))=\alpha$ by \Cone{}. If
$\alpha<\delta$, then
\[
H(u,-2R)\subseteq H(u,Q(u,\alpha)),
\]
and $H(u,Q(u,\alpha))\setminus H(u,-2R)$ has mass $\alpha<\delta$. If $\alpha>1-\delta$, then
\[
H(u,Q(u,\alpha))\subseteq H(u,2R),
\]
and $H(u,2R)\setminus H(u,Q(u,\alpha))$ has mass $1-\alpha<\delta$. Since $\En(u,\alpha)=\Lam(H(u,Q(u,\alpha)))$ and
$\Lam$ vanishes on $H(u,-2R)$ and $H(u,2R)$, Proposition~\ref{prop:osc}(c) gives in both cases
\[
\abs{\En(u,\alpha)}\le\omega_n(\delta).
\]
Taking the supremum over $u\in\cU$ and $\alpha\in(0,1)\setminus\Delta_\delta$ gives the claim for every $n$ on the event
of \Ctwo{}.
\end{proof}

For~\eqref{eq:sharp1}, we use Lemma~\ref{lem:ext} to extend the lower bound of Theorem~\ref{thm:lowprob} from the
trimmed interval $\Delta_\delta$ to all levels in $(0,1)$. Relation~\eqref{eq:sharp2} follows directly from
Theorems~\ref{thm:upas} and~\ref{thm:lowas}.

\begin{proof}[Proof of Theorem~\ref{thm:sharp}]
By Lemmas~\ref{lem:hypP} and~\ref{lem:hypU}, \CH{} implies \Hone{}, \Htwo{} and \Htwop{}, as well as \Hthree{} on each
$\Delta_\delta=[\delta,1-\delta]$, $0<\delta<\tfrac12$.

\emph{Relation~\eqref{eq:sharp1}.} We show that
\[
\frac{n^{1/4}\,\norm{\Kn}_{\cU\times(0,1)}}{(\log n)^{1/2}\,\norm{\En}_{\cU\times(0,1)}^{1/2}}\xrightarrow[n\to\infty]{\ \PP\ }\sqrt{k+1}.
\]
Theorem~\ref{thm:upprob} gives the upper bound.

\emph{Step 1: Denominator.} Fix $u\in\cU$ and put $\alpha=1/(2n)$. By \Cone{}, $F_u(Q(u,\alpha))=\alpha$. Since $nF_{n,u}(Q(u,\alpha))$ is an
integer,
\[
\norm{\En}_{\cU\times(0,1)}\ge\abs{\En(u,\alpha)}=\frac1{\sqrt n}\Bigl\lvert nF_{n,u}(Q(u,\alpha))-\frac12\Bigr\rvert
\ge\frac1{2\sqrt n}.
\]
Hence the ratio in~\eqref{eq:sharp1} is well defined for every $n\ge2$ and every sample.

\emph{Step 2: Extreme levels.} Fix $u_*\in\cU$, $0<\delta<\tfrac12$ and $x>0$, and put
\[
c_{\delta,x}=2C_1\sqrt{\delta\bigl(d\log(e/\delta)+x\bigr)}.
\]
By Proposition~\ref{prop:osc}(b), for all sufficiently large $n$,
\[
\PP\bigl(\omega_n(\delta)>c_{\delta,x}\bigr)\le e^{-x},
\]
since $\bigl(d\log(e/\delta)+x\bigr)/\sqrt n\le\sqrt{\delta\bigl(d\log(e/\delta)+x\bigr)}$.

On the probability-one event of Lemma~\ref{lem:ext}, suppose that $\omega_n(\delta)\le c_{\delta,x}<\abs{\En(u_*,\tfrac12)}$.
Since $\tfrac12\in\Delta_\delta$, we have
\[
\norm{\En}_{\cU\times((0,1)\setminus\Delta_\delta)}\le\omega_n(\delta)\le c_{\delta,x}<\abs{\En(u_*,\tfrac12)}
\le\norm{\En}_{\cU\times\Delta_\delta}.
\]
Thus $\norm{\En}_{\cU\times(0,1)}=\norm{\En}_{\cU\times\Delta_\delta}$.

\emph{Step 3: Lower bound.} Fix $0<\varepsilon\le\tfrac14$ and put
\[
D_n=\Bigl\{n^{1/4}\norm{\Kn}_{\cU\times(0,1)}<(1-\varepsilon)\sqrt{k+1}\,(\log n)^{1/2}\norm{\En}_{\cU\times(0,1)}^{1/2}\Bigr\}.
\]
In the situation of Step~2, since $\norm{\Kn}_{\cU\times(0,1)}\ge\norm{\Kn}_{\cU\times\Delta_\delta}$, the lower
bound of Theorem~\ref{thm:lowprob} on $\Delta_\delta$ excludes $D_n$. For fixed $\delta$, this lower bound holds with
inner probability tending to one. By
subadditivity of outer probability,
\[
\limsup_{n\to\infty}\PP^*(D_n)\le e^{-x}+\limsup_{n\to\infty}\PP\bigl(\abs{\En(u_*,\tfrac12)}\le c_{\delta,x}\bigr).
\]
By \Cone{}, the half-space $H(u_*,Q(u_*,\tfrac12))$ has mass $\tfrac12$. The binomial central limit theorem gives
$\En(u_*,\tfrac12)\rightsquigarrow Z$, where $Z\sim\mathcal N(0,\tfrac14)$. By the portmanteau theorem for the closed
set $[-c_{\delta,x},c_{\delta,x}]$,
\[
\limsup_{n\to\infty}\PP\bigl(\abs{\En(u_*,\tfrac12)}\le c_{\delta,x}\bigr)\le\PP\bigl(\abs Z\le c_{\delta,x}\bigr),
\]
and therefore
\[
\limsup_{n\to\infty}\PP^*(D_n)\le e^{-x}+\PP\bigl(\abs Z\le c_{\delta,x}\bigr).
\]
Since $D_n$ depends on neither $\delta$ nor $x$, and since $c_{\delta,x}\to0$ as $\delta\downarrow0$ for fixed $x$ and
$\PP(Z=0)=0$, we obtain $\limsup_n\PP^*(D_n)\le e^{-x}$ for every $x>0$. Letting $x\to\infty$ gives $\PP^*(D_n)\to0$.

By Step~3 and Theorem~\ref{thm:upprob}, the ratio in~\eqref{eq:sharp1} lies in
\[
\bigl[(1-\varepsilon)\sqrt{k+1},\,(1+8\varepsilon)\sqrt{k+1}\bigr]
\]
with inner probability tending to one. Since $\varepsilon\in(0,\tfrac14]$ can be taken arbitrarily small,
\eqref{eq:sharp1} follows.

\emph{Relation~\eqref{eq:sharp2}.} We show that, almost surely,
\[
\limsup_{n\to\infty}\frac{n^{1/4}\,\norm{\Kn}_{\cU\times(0,1)}}{(\log n)^{1/2}(\log\log n)^{1/4}}=\frac{\sqrt{k+1}}{2^{1/4}}.
\]
The upper bound follows from Theorem~\ref{thm:upas}. Since $\tfrac12$ lies in the interior of $\Delta_{1/4}$,
Theorem~\ref{thm:lowas} gives the matching lower bound. This proves~\eqref{eq:sharp2}.
\end{proof}

\subsection{Hypotheses and bounded support}\label{sec:remarks}

\begin{remark}[hypotheses of Theorem~\ref{thm:sharp}]\label{rem:hyp}
\begin{enumerate}[label=\textup{(\alph*)}]
\item The upper bounds of Theorems~\ref{thm:upprob} and~\ref{thm:upas} require only \Hone{} and \Htwo{}: a bounded density with
bounded support, and the covering bound for $\cU$. These bounds require neither connectedness of the support nor continuity or
positivity of the density.
\item The lower bound in probability of Theorem~\ref{thm:lowprob} requires \Hone{}, \Htwo{}, \Htwop{} and \Hthree{} on the trimmed
range under consideration. The almost-sure lower bound of Theorem~\ref{thm:lowas} requires only \Hone{}, \Htwop{} and \Hthree{}
on a neighbourhood of the median level. Connectedness of the support and continuity and positivity of the density enter
through Lemma~\ref{lem:hypP}, which establishes \Hthree{} on every $\Delta_\delta$. This permits the removal of the
trimming in the proof of~\eqref{eq:sharp1}. For~\eqref{eq:sharp2}, a single trimmed interval containing $\tfrac12$ in
its interior suffices. In Lemma~\ref{lem:hypP}, connectedness of $D$ is used only to ensure that its projection onto
each direction is an interval. Under the remaining hypotheses of Theorem~\ref{thm:sharp}, it therefore suffices for
\Hthree{} that $\{\sca xu:x\in D\}$ be an interval for every $u\in\cU$.
\item The dimension of $\cU$ alone does not determine the constants: for the line-supported law in
Remark~\ref{rem:line}, the constants remain one-dimensional even when $\cU$ has positive dimension.
\end{enumerate}
\end{remark}

\paragraph{Role of bounded support.}
In Lemma~\ref{lem:net}, a grid of mesh $\eta\delta/4$ on the probability scale gives $O((\eta\delta)^{-1})$ levels.
Continuity of the projected distributions allows each interior grid level to be realised by a quantile. The support
radius $R$ enters the choice of the direction mesh. On $B(0,R)$, changing the normal from $u$ to $u'$ changes the
projection by at most $R\norm{u-u'}$. The projected-density bound $M$ from \Cone{} then gives
\[
P\bigl(H(u,y)\triangle H(u',y)\bigr)\le2MR\norm{u-u'}
\]
by Lemma~\ref{lem:dirint}(a), so a direction mesh of size $\eta\delta/(8MR)$ suffices. For the lower bound,
Lemma~\ref{lem:dirint}(b) uses the volume bound $\abs{B^{d-2}}R^{d-2}$ for sections of $B(0,R)$ orthogonal to the two
normals. This gives the intersection estimate for slabs with separated normals used in Lemma~\ref{lem:pack}.
Lemma~\ref{lem:geo} uses the displacement bound to compare quantiles in nearby directions and to place the
corresponding slabs inside a common window. The estimates of Sections~\ref{sec:detred}--\ref{sec:contalone} and the
second-moment bound of Lemma~\ref{lem:core} hold without a support restriction.

\paragraph{Unbounded support.}
Do the exact limits~\eqref{eq:sharp1} and~\eqref{eq:sharp2} continue to hold for a non-degenerate Gaussian law? Its
projected densities are uniformly bounded, so a threshold interval of length $h$ has probability $O(h)$ uniformly in the
direction, as required in Lemma~\ref{lem:dirint}(a). The intersection estimate follows from the joint density of the
two projections. For $u'\ne\pm u$, this density is bounded by $C_{\rm cov}/d_\pm(u,u')$, where $C_{\rm cov}$ depends only on the covariance matrix of the Gaussian law. Integrating over the two projection intervals gives a bound of the same form as in
Lemma~\ref{lem:dirint}(b). The remaining issue in Lemmas~\ref{lem:dirint}(a) and~\ref{lem:geo} is that the
projection displacement can no longer be bounded uniformly over the support. Truncation at a radius
$\tilde R_n\to\infty$ gives a displacement bound of $\tilde R_n\norm{u-u'}$ inside $B(0,\tilde R_n)$. Recovering the exact
constants by this approach would require control of the empirical increments outside this ball. It would also require
tracking how $\tilde R_n$ enters the direction mesh and the window construction.

\section{Quantile-scale bounds}\label{sec:quant}
The preceding results concern the probability-scale remainder $\Kn$ over the full level range $(0,1)$. We now consider
empirical quantile displacements on a fixed trimmed interval. Whenever $F_u$ is differentiable at $Q(u,\alpha)$, we set
\[
h(u,\alpha)=F_u'(Q(u,\alpha))
\]
and define the \emph{density-weighted quantile remainder} by
\begin{equation}\label{eq:Rn}
\Rn(u,\alpha)=\sqrt n\,h(u,\alpha)\bigl(Q_n(u,\alpha)-Q(u,\alpha)\bigr)+\En(u,\alpha).
\end{equation}
It differs from $\Kn$ only in that $F_u(Q_n(u,\alpha))-\alpha$ is replaced by its linearisation
$h(u,\alpha)\bigl(Q_n(u,\alpha)-Q(u,\alpha)\bigr)$. The finite-sample bounds and almost-sure rates below follow from the
general empirical-process estimates of Sections~\ref{sec:detred}--\ref{sec:contalone} and control of the Taylor
remainder of $F_u$ at $Q(u,\alpha)$. These results require local assumptions on the projected distributions. Neither
Assumption~\ref{ass:A} nor the hypotheses \CH{} of Theorem~\ref{thm:sharp} are required.

\subsection{Projection densities on a trimmed range}\label{sec:assumptions}

\begin{assumption}[projection densities on a trimmed range]\label{ass:B}
Let $0<\alpha_-<\alpha_+<1$ and $\Delta=[\alpha_-,\alpha_+]$. There exist $\gamma_0>0$ and $m>0$ such that, for every
$u\in\cU$, the function $F_u$ is differentiable at every point of
\[
I_u=\bigl[Q(u,\alpha_-)-\gamma_0,\ Q(u,\alpha_+)+\gamma_0\bigr],
\]
and its derivative $f_u=F_u'$ satisfies $f_u\ge m$ on $I_u$.
\end{assumption}

Under Assumption~\ref{ass:B}, $h(u,\alpha)=f_u(Q(u,\alpha))\ge m$ for all $(u,\alpha)\in\cU\times\Delta$. We define the
uniform Taylor remainder modulus at the true quantiles by
\begin{equation}\label{eq:rho}
\rho(\gamma)=\sup_{(u,\alpha)\in\cU\times\Delta}\ \sup_{\abs{\eps}\le\gamma}
\bigl\lvert F_u(Q(u,\alpha)+\eps)-\alpha-h(u,\alpha)\eps\bigr\rvert,\qquad 0<\gamma\le\gamma_0.
\end{equation}
If there exist $L>0$ and $r\in(0,1]$ such that
\[
\abs{f_u(y)-f_u(y')}\le L\abs{y-y'}^r\qquad\text{for all }u\in\cU\text{ and }y,y'\in I_u,
\]
then
\[
\rho(\gamma)\le\frac L{1+r}\gamma^{1+r},\qquad 0<\gamma\le\gamma_0.
\]

\begin{remark}[weaker assumptions]\label{rem:weakB}
Theorem~\ref{thm:quant} and Corollary~\ref{cor:asq} remain valid if Assumption~\ref{ass:B} is replaced by the following
conditions.
\begin{enumerate}[label=\textup{(\alph*)}]
\item For every $u\in\cU$, $F_u$ is continuous on $I_u$.
\item For every $u\in\cU$ and $y,y'\in I_u$ with $y\le y'$,
\[
F_u(y')-F_u(y)\ge m(y'-y).
\]
\item For every $u\in\cU$ and $\alpha\in\Delta$, the function $F_u$ is differentiable at $Q(u,\alpha)$.
\end{enumerate}
The proofs use only (a) and (b) to localise the empirical quantiles, and (c) to define $h$ and the remainder modulus
$\rho$. Assumption~\ref{ass:B} provides a convenient sufficient condition for these properties.
\end{remark}

Neither Assumption~\ref{ass:A} nor Assumption~\ref{ass:B} requires $P$ to have a density on $\R^d$.
Assumption~\ref{ass:B} is local to the intervals $I_u$. The projected distributions may have atoms outside these
intervals, so the global continuity required by Assumption~\ref{ass:A} is not needed for the quantile-scale bounds.

\begin{remark}[examples]\label{rem:examples}
\begin{enumerate}[label=\textup{(\alph*)}]
\item The uniform law on the unit circle in $\R^2$ has no density with respect to two-dimensional Lebesgue measure.
Every projection has density
\[
f(y)=\frac1{\pi\sqrt{1-y^2}},\qquad -1<y<1.
\]
This density is positive and Lipschitz on every compact subinterval of $(-1,1)$. Thus Assumption~\ref{ass:A} holds,
and on every fixed trimmed range, Assumption~\ref{ass:B} and the uniform H\"older condition with $r=1$ hold for
$\gamma_0$ sufficiently small. The projected densities are nevertheless unbounded near the endpoints of their support.
\item Continuity of the projected distributions alone does not control quantile displacement. In dimension one, take
$\cU=\{1\}$ and suppress the direction from the notation. For the law
\[
P=\tfrac12\operatorname{Unif}[-2,-1]+\tfrac12\operatorname{Unif}[1,2],
\]
the distribution function is continuous and $Q(\tfrac12)=-1$. The empirical median exceeds $1$ whenever fewer than
$\lceil n/2\rceil$ observations fall in the left interval. This event has probability tending to $\tfrac12$. Hence
$\Kn(\tfrac12)\to0$ almost surely by Corollary~\ref{cor:as}, but $Q_n(\tfrac12)-Q(\tfrac12)$ does not converge to zero
in probability. Here $F$ is constant on $[-1,1]$, so an arbitrarily small increase in the probability level above
$\tfrac12$ moves the quantile across the gap. The lower bound in Assumption~\ref{ass:B} excludes such flat intervals.
\end{enumerate}
\end{remark}

\subsection{Finite-sample bounds and almost-sure rates}\label{sec:quantbounds}

Under Assumption~\ref{ass:B}, the lower density bound localises the empirical quantiles. Whenever
\[
\norm\Lam_\cU<m\gamma_0\sqrt n,
\]
we have
\[
\norm{Q_n-Q}_{\cU\times\Delta}\le\frac{\norm\Lam_\cU}{m\sqrt n}.
\]
The empirical quantiles therefore remain in the intervals where the local assumptions apply. With
$\eps=Q_n(u,\alpha)-Q(u,\alpha)$, the definitions of $\Rn$ and $\Kn$ give
\[
\Rn(u,\alpha)-\Kn(u,\alpha)=-\sqrt n\,\bigl[F_u(Q(u,\alpha)+\eps)-\alpha-h(u,\alpha)\eps\bigr].
\]
Thus, for $0<\gamma\le\gamma_0$, on the event $\{\norm{Q_n-Q}_{\cU\times\Delta}\le\gamma\}$,
\[
\norm{\Rn-\Kn}_{\cU\times\Delta}\le\sqrt n\,\rho(\gamma).
\]
Combining this comparison with the general empirical-process estimates gives the following theorem. Recall that
\[
\begin{aligned}
B_n(d,t)&=C\Bigl\{(d+t)^{1/4}(d\log n+t)^{1/2}n^{-1/4}+(d\log n+t)n^{-1/2}\Bigr\},\\
\lambda_t&=C_0\sqrt d+\sqrt{t/2},
\end{aligned}
\]
where $C$ and $C_0$ are the universal constants in~\eqref{eq:joint} and Proposition~\ref{prop:global},
respectively. The bounds in~\eqref{eq:joint} hold for every $P$, so Theorem~\ref{thm:quant} does not require
Assumption~\ref{ass:A}.

\begin{theorem}[quantile-scale Bahadur--Kiefer bound]\label{thm:quant}
Suppose that Assumption~\ref{ass:B} holds, and let $t\ge0$ and $n\ge2$ satisfy $\lambda_t<m\gamma_0\sqrt n$. Then, with
probability at least $1-2e^{-t}$,
\begin{equation}\label{eq:loc}
\norm{Q_n-Q}_{\cU\times\Delta}\le\frac{\lambda_t}{m\sqrt n}
\end{equation}
and
\begin{equation}\label{eq:thmquant}
\norm{\Rn}_{\cU\times\Delta}\le B_n(d,t)+\sqrt n\,\rho\Bigl(\frac{\lambda_t}{m\sqrt n}\Bigr).
\end{equation}
Under the H\"older condition of Section~\ref{sec:assumptions}, with constant $L>0$ and exponent $r\in(0,1]$, we also
have, on the same event,
\[
\norm{\Rn}_{\cU\times\Delta}\le B_n(d,t)+\frac L{1+r}\Bigl(\frac{\lambda_t}m\Bigr)^{1+r}n^{-r/2}.
\]
Consequently, on that event,
\[
\Bigl\lVert\sqrt n\,(Q_n-Q)+\frac{\En}h\Bigr\rVert_{\cU\times\Delta}\le\frac1m\Bigl[B_n(d,t)+\frac L{1+r}\Bigl(\frac{\lambda_t}m\Bigr)^{1+r}n^{-r/2}\Bigr].
\]
\end{theorem}

\begin{proof}
By~\eqref{eq:joint}, with probability at least $1-2e^{-t}$,
\[
\norm\Lam_\cU\le\lambda_t,\qquad\Om(\delta_t)\le B_n(d,t),\qquad\delta_t=\frac{2\lambda_t}{\sqrt n}.
\]
We work on the event where these bounds hold.

\emph{Step 1: Localisation.} By the hypotheses of the theorem, $\lambda_t<m\gamma_0\sqrt n$. Put
\[
\gamma=\frac{\norm\Lam_\cU}{m\sqrt n}\le\frac{\lambda_t}{m\sqrt n}<\gamma_0.
\]
Fix $(u,\alpha)\in\cU\times\Delta$ and write $q=Q(u,\alpha)$ and $q_n=Q_n(u,\alpha)$. By Assumption~\ref{ass:B},
$F_u(q)=\alpha$ and $F_u'\ge m$ on $[q-\gamma_0,q+\gamma_0]$. By the definition of $\Lam$,
\[
\sup_y\abs{F_{n,u}(y)-F_u(y)}=n^{-1/2}\sup_y\abs{\Lam(H(u,y))}\le n^{-1/2}\norm\Lam_\cU=m\gamma.
\]
Hence $F_{n,u}(q+\gamma)\ge F_u(q+\gamma)-m\gamma\ge\alpha$. Similarly, for every $\gamma'\in(\gamma,\gamma_0]$,
\[
F_{n,u}(q-\gamma')\le F_u(q-\gamma')+m\gamma\le\alpha-m(\gamma'-\gamma)<\alpha.
\]
The definition of the empirical quantile gives $q-\gamma'<q_n\le q+\gamma$. Letting $\gamma'\downarrow\gamma$ and taking
the supremum over $(u,\alpha)$ yields
\[
\norm{Q_n-Q}_{\cU\times\Delta}\le\gamma\le\frac{\lambda_t}{m\sqrt n}.
\]
This is~\eqref{eq:loc}.

\emph{Step 2: Probability-scale bound.} By~\eqref{eq:loc}, $\abs{q_n-q}\le\lambda_t/(m\sqrt n)<\gamma_0$, so $q_n$ lies in the
interior of $I_u$. Since $F_u$ is continuous on $I_u$, Lemma~\ref{lem:detpoint}(a) gives
\[
P\bigl(\widehat S_n(u,\alpha)\bigr)\le n^{-1/2}\norm\Lam_\cU<\delta_t.
\]
Lemma~\ref{lem:detpoint}(b) gives $\abs{\Kn(u,\alpha)}\le\Om(\delta_t)$. Taking the supremum over
$(u,\alpha)\in\cU\times\Delta$ and using~\eqref{eq:joint},
\[
\norm{\Kn}_{\cU\times\Delta}\le\Om(\delta_t)\le B_n(d,t).
\]

\emph{Step 3: Change of scale.} By~\eqref{eq:loc} and the definitions of $\Rn$, $\Kn$ and $\rho$,
\[
\begin{aligned}
\norm{\Rn}_{\cU\times\Delta}&\le\norm{\Kn}_{\cU\times\Delta}+\sqrt n\,\rho\Bigl(\frac{\lambda_t}{m\sqrt n}\Bigr)\\
&\le B_n(d,t)+\sqrt n\,\rho\Bigl(\frac{\lambda_t}{m\sqrt n}\Bigr),
\end{aligned}
\]
which is~\eqref{eq:thmquant}. Assumption~\ref{ass:B} gives no upper bound on $h$, so $\rho$ may take the value
$+\infty$, in which case~\eqref{eq:thmquant} holds trivially. Under the H\"older condition of
Section~\ref{sec:assumptions},
\[
\sqrt n\,\rho\Bigl(\frac{\lambda_t}{m\sqrt n}\Bigr)\le\frac L{1+r}\Bigl(\frac{\lambda_t}m\Bigr)^{1+r}n^{-r/2}.
\]
The unweighted bound follows from the identity $\sqrt n\,(Q_n-Q)+\En/h=\Rn/h$ and the inequality $h\ge m$ on
$\cU\times\Delta$.
\end{proof}

Assumption~\ref{ass:A} is not needed in Theorem~\ref{thm:quant}. After localisation, the pointwise reduction
(Lemma~\ref{lem:detpoint}) uses continuity of $F_u$ only at $Q(u,\alpha)$ and $Q_n(u,\alpha)$, while the
empirical-process estimates (Propositions~\ref{prop:global} and~\ref{prop:osc}) hold for every $P$.

Now let $d=d_n$ grow with $n$, and consider the sampling scheme of Corollary~\ref{cor:highdim}, with a direction set
$\cU_n\subseteq\mathbb S^{d_n-1}$. Suppose that each $P^{(n)}$ satisfies Assumption~\ref{ass:B} on $\cU_n\times\Delta$,
with the same trimmed interval $\Delta$, and the H\"older condition, with $m$, $\gamma_0$, $L$ and $r$ independent of
$n$. For fixed $t$, if $d_n=o(n)$, then $\lambda_t<m\gamma_0\sqrt n$ for all
sufficiently large $n$, and the Taylor term satisfies
\[
\sqrt n\,\rho\Bigl(\frac{\lambda_t}{m\sqrt n}\Bigr)=O\Bigl(\sqrt{d_n}\Bigl(\frac{d_n}n\Bigr)^{r/2}\Bigr)=o(\sqrt{d_n}).
\]
If $d_n\log^2n=o(n)$, the estimate used in Corollary~\ref{cor:highdim} also gives $B_n(d_n,t)=o(\sqrt{d_n})$ for each
fixed $t$. Hence, for every $\eta>0$ and $t>0$, Theorem~\ref{thm:quant} gives
\[
\limsup_{n\to\infty}\PP\bigl(\norm{\Rn}_{\cU_n\times\Delta}>\eta\sqrt{d_n}\bigr)\le2e^{-t}.
\]
Letting $t\to\infty$ yields $\norm{\Rn}_{\cU_n\times\Delta}=o_\PP(\sqrt{d_n})$.

We now fix $d$. By Lemma~\ref{lem:blil}, almost surely, for all sufficiently large $n$,
\[
\norm\Lam_\cU\le\sqrt{\LL n}<m\gamma_0\sqrt n.
\]
Under Assumption~\ref{ass:B}, the localisation bound stated before Theorem~\ref{thm:quant} then gives
\[
\norm{Q_n-Q}_{\cU\times\Delta}\le\frac{\norm\Lam_\cU}{m\sqrt n}\le\frac1m\sqrt{\frac{\LL n}n}.
\]

\begin{corollary}\label{cor:asq}
Suppose that Assumption~\ref{ass:B} holds and put
\[
\ell_n=n^{-1/4}(\log n)^{1/2}(\LL n)^{1/4}.
\]
If
\begin{equation}\label{eq:taylorcond}
\sqrt n\,\rho\Bigl(\frac1m\sqrt{\frac{\LL n}n}\Bigr)=o(\ell_n),
\end{equation}
then
\[
\limsup_{n\to\infty}\frac{\norm{\Rn}_{\cU\times\Delta}}{\ell_n}\le C\sqrt d\qquad\text{almost surely},
\]
where $C$ is the universal constant in Corollary~\ref{cor:as}. A sufficient condition for~\eqref{eq:taylorcond} is that
$\rho(\gamma)=O(\gamma^{1+r})$ as $\gamma\downarrow0$ for some $r\ge\tfrac12$.
\end{corollary}

\begin{proof}
Put $\gamma_n=m^{-1}\sqrt{(\LL n)/n}$. By Lemma~\ref{lem:blil} and the localisation bound stated before
Theorem~\ref{thm:quant}, almost surely, for all sufficiently large $n$,
\[
\norm{Q_n-Q}_{\cU\times\Delta}\le\frac{\norm\Lam_\cU}{m\sqrt n}\le\gamma_n<\gamma_0.
\]
By the definition of $\rho$ in~\eqref{eq:rho} and condition~\eqref{eq:taylorcond},
\[
\norm{\Rn-\Kn}_{\cU\times\Delta}\le\sqrt n\,\rho(\gamma_n)=o(\ell_n).
\]
For these $n$, both $Q(u,\alpha)$ and $Q_n(u,\alpha)$ lie in $I_u$, where $F_u$ is continuous. Put
$\delta_n=2\sqrt{(\LL n)/n}$. By Lemma~\ref{lem:blil}, almost surely, for all sufficiently large $n$,
\[
n^{-1/2}\norm\Lam_\cU\le\delta_n/2<\delta_n.
\]
Lemma~\ref{lem:detpoint}(a) and (b), applied at each $(u,\alpha)\in\cU\times\Delta$, give
\[
\norm{\Kn}_{\cU\times\Delta}\le\Om(\delta_n).
\]
By~\eqref{eq:asOm}, almost surely, for all sufficiently large $n$,
\[
\Om(\delta_n)\le C'\sqrt{d+2}\,\ell_n+C'(d+2)\,n^{-1/2}\log n.
\]
Since $d$ is fixed, $n^{-1/2}\log n=o(\ell_n)$ and $\sqrt{d+2}\le\sqrt{3d}$, the triangle inequality gives
\[
\limsup_{n\to\infty}\frac{\norm{\Rn}_{\cU\times\Delta}}{\ell_n}\le\sqrt3\,C'\sqrt d=C\sqrt d\qquad\text{almost surely},
\]
where $C=\sqrt3\,C'$ is the constant of Corollary~\ref{cor:as}.

Finally, if $\rho(\gamma)=O(\gamma^{1+r})$ for some $r\ge\tfrac12$, then $\rho(\gamma)=O(\gamma^{3/2})$ as
$\gamma\downarrow0$. Hence
\[
\frac{\sqrt n\,\rho(\gamma_n)}{\ell_n}=O\Bigl(\sqrt{\frac{\LL n}{\log n}}\Bigr)\longrightarrow0,
\]
which proves~\eqref{eq:taylorcond} under the stated sufficient condition.
\end{proof}

Since $\sqrt n\,(Q_n-Q)+\En/h=\Rn/h$ and $h\ge m$ on $\cU\times\Delta$, Corollary~\ref{cor:asq} gives
\[
\limsup_{n\to\infty}\frac{\bigl\lVert\sqrt n\,(Q_n-Q)+\En/h\bigr\rVert_{\cU\times\Delta}}{\ell_n}\le\frac{C\sqrt d}m
\qquad\text{almost surely}.
\]

\begin{remark}[sharpness of the H\"older threshold]\label{rem:critical}
For every $0<r<\tfrac12$, there is a distribution satisfying Assumption~\ref{ass:B} with an $r$-H\"older density on the
enlarged quantile interval for which the rate of Corollary~\ref{cor:asq} fails even at the median. Take $d=1$,
$\cU=\{1\}$ and $\Delta=[\tfrac14,\tfrac34]$, and let $P$ have density
\[
f_r(y)=c_r(1+\abs y^r)\,\ind_{[-1,1]}(y),\qquad c_r=\frac{r+1}{2(r+2)}.
\]
We suppress the single direction from the notation. By symmetry, $Q(\tfrac12)=0$. Choose $\gamma_0>0$ so that the
enlarged quantile interval $I$ lies in $(-1,1)$. Since $f_r\ge c_r$ and $\abs{f_r(y)-f_r(y')}\le c_r\abs{y-y'}^r$ on
$[-1,1]$, Assumption~\ref{ass:B} and the H\"older condition hold on $I$ with $m=L=c_r$. Theorem~\ref{thm:quant}
therefore gives
\[
\norm{\Rn}_{\cU\times\Delta}=O_\PP(n^{-r/2}).
\]
At the median, Appendix~\ref{app:critical} shows that $n^{r/2}\Rn(\tfrac12)$ converges in distribution to a random
variable with no atom at zero. Since $n^{r/2}\ell_n\to0$, it follows that
\[
\PP\bigl(\abs{\Rn(\tfrac12)}>M\ell_n\bigr)\longrightarrow1
\]
for each positive integer $M$. Hence, almost surely, $\abs{\Rn(\tfrac12)}>M\ell_n$ for infinitely many $n$, since
$\PP(A_n\ \mathrm{i.o.})\ge\limsup_n\PP(A_n)$ for any sequence of events $A_n$. Taking the countable intersection over
$M$ gives
\[
\limsup_{n\to\infty}\frac{\abs{\Rn(\tfrac12)}}{\ell_n}=\infty\qquad\text{almost surely}.
\]
Thus, for $r<\tfrac12$, the bound $\rho(\gamma)=O(\gamma^{1+r})$ alone does not imply the almost-sure rate of
Corollary~\ref{cor:asq}.

The threshold is also visible in the non-asymptotic bound of Theorem~\ref{thm:quant}. For fixed $t$ and $r=\tfrac12$,
the Taylor bound is $O(Lm^{-3/2}d^{3/4}n^{-1/4})$. The first term of $B_n(d,t)$ has the same powers of $d$ and $n$,
with an additional factor $(\log n)^{1/2}$.
\end{remark}

\begin{remark}[trimmed sliced Wasserstein distances]\label{rem:msw}
For $1\le p<\infty$ and probability measures $\mu,\nu$ on $\R^d$, put
\[
\MSW_{p,\Delta}(\mu,\nu)=\sup_{u\in\cU}\bigl\lVert Q_\mu(u,\cdot)-Q_\nu(u,\cdot)\bigr\rVert_{L^p(\Delta)},
\]
where $Q_\mu(u,\cdot)$ is the quantile function of $\sca Xu$ for $X\sim\mu$. For $\Delta=(0,1)$, $\cU=\Sd$ and measures with
finite $p$th moments, this is the max-sliced $p$-Wasserstein distance~\cite{XNW22}.

Suppose that Assumption~\ref{ass:B} holds. On the trimmed interval $\Delta=[\alpha_-,\alpha_+]$, the reverse triangle
inequality in $L^p(\Delta)$ and the bound $\abs{\sup_ua_u-\sup_ub_u}\le\sup_u\abs{a_u-b_u}$ give
\[
\begin{aligned}
\biggl\lvert\sqrt n\,\MSW_{p,\Delta}(P_n,P)-\sup_{u\in\cU}\Bigl\lVert\frac{\En(u,\cdot)}{h(u,\cdot)}\Bigr\rVert_{L^p(\Delta)}\biggr\rvert
&\le\sup_{u\in\cU}\Bigl\lVert\frac{\Rn(u,\cdot)}{h(u,\cdot)}\Bigr\rVert_{L^p(\Delta)}\\
&\le\frac{(\alpha_+-\alpha_-)^{1/p}}m\,\norm{\Rn}_{\cU\times\Delta},
\end{aligned}
\]
where we used~\eqref{eq:Rn} and $h\ge m$. Theorem~\ref{thm:quant} thus bounds the approximation error with probability
at least $1-2e^{-t}$ whenever $\lambda_t<m\gamma_0\sqrt n$. For fixed $d$, under the hypotheses of
Corollary~\ref{cor:asq}, the approximation error is $O(\ell_n)$ almost surely.

The same estimate holds for the trimmed sliced distance when the supremum over directions is replaced, in both terms,
by the $L^p$ norm with respect to a probability measure on $\cU$. For $\cU=\Sd$, $\Delta=\Delta_\delta=[\delta,1-\delta]$
with $0<\delta<\tfrac12$ and the uniform probability measure on $\Sd$, this distance equals $(1-2\delta)^{1/p}$ times
the trimmed sliced Wasserstein distance of~\cite[Eq.~(9)]{MBW22}. Extending the approximation to $(0,1)$ requires
additional control at extreme quantile levels.
\end{remark}

\appendix
\counterwithin{theorem}{subsection}\counterwithin{equation}{subsection}
\section{Measurability and countable approximation}\label{sec:meas}
\paragraph{Half-spaces, slabs and quantiles.}
The maps
\[
(u,y,x)\longmapsto\ind_{H(u,y)}(x),\qquad(u,a,b,x)\longmapsto\ind_{S(u,a,b)}(x)
\]
are Borel. Integration with respect to $P$ shows that $F_u(y)$ and $P(S(u,a,b))$ are Borel functions of their
parameters. Likewise, $F_{n,u}(y)$ and $P_n(S(u,a,b))$ are jointly Borel in the parameters and the sample.

For every $a\in\R$,
\[
\{(u,\alpha):\ Q(u,\alpha)<a\}=\bigcup_{\substack{r\in\mathbb Q\\ r<a}}\{(u,\alpha):\ F_u(r)\ge\alpha\}.
\]
Thus $Q$ is jointly Borel in $(u,\alpha)$. The same identity with $F_{n,u}$ in place of $F_u$ shows that $Q_n$ is
jointly Borel in $(u,\alpha)$ and the sample. Under Assumption~\ref{ass:B}, $F_u(Q(u,\alpha))=\alpha$ on
$\cU\times\Delta$, so
\[
h(u,\alpha)=\lim_{j\to\infty}j\bigl[F_u(Q(u,\alpha)+j^{-1})-\alpha\bigr].
\]
Hence $h$ is Borel on $\cU\times\Delta$.

\paragraph{Scalar suprema.}
Since $\cU$ is a Borel subset of $\Sd$, the parameter spaces $\cU\times\R$ and $\cU\times(0,1)$ are standard Borel.
For each $\delta>0$, the slab parameter set
\[
\{(u,a,b)\in\cU\times\R^2:\ a\le b,\ P(S(u,a,b))\le\delta\}
\]
is also standard Borel. By the measurable projection theorem, the supremum of a jointly Borel function over any of
these parameter sets is universally measurable as a function of the sample. Indeed, each strict upper level set of
the supremum is the projection of a Borel set.

This gives universal measurability of $\norm{\Lam}_\cU$, $\Om(\delta)$, $\norm{\En}_{\cU\times J}$ and
$\norm{\Kn}_{\cU\times J}$ for every Borel set of levels $J\subseteq(0,1)$. Under Assumption~\ref{ass:B}, it also
gives universal measurability of $\norm{\Rn}_{\cU\times\Delta}$. We work on the completed probability space.

\paragraph{Countable approximation of half-spaces.}
Let $\cU_0'$ be a countable dense subset of $\cU$ and put
\[
\cH_0'=\{H(u,y):\ u\in\cU_0',\ y\in\mathbb Q\}.
\]
When $\cU=\Sd$, we take $\cU_0'=\cU_0$, the set used to define $\omega_n$ in Section~\ref{sec:bounds}.

Fix $H(u,y)\in\cH_\cU$. Choose $u_j\in\cU_0'$ with $\norm{u_j-u}\le j^{-2}$ and $y_j\in\mathbb Q$ with
$y+j^{-1}<y_j<y+2j^{-1}$. For each $x$ with $\sca xu\ne y$, the sign of $\sca x{u_j}-y_j$ eventually agrees with
that of $\sca xu-y$. For $x$ on the boundary, $\sca xu=y$, and
\[
\sca x{u_j}-y_j=\sca x{u_j-u}-(y_j-y)\le\norm x\,j^{-2}-j^{-1}<0
\]
for all sufficiently large $j$. Thus $\ind_{H(u_j,y_j)}\to\ind_{H(u,y)}$ pointwise on $\R^d$.

Dominated convergence under $P$ and $P_n$ gives $\Lam(H(u_j,y_j))\to\Lam(H(u,y))$ for every sample. Consequently,
\[
\norm{\Lam}_\cU=\sup_{H\in\cH_0'}\abs{\Lam(H)}
\]
for every sample. In particular, $\norm{\Lam}_\cU$ is Borel measurable. When $\cU=\Sd$ and $\cU_0'=\cU_0$, this
shows that every $H\in\cH$ is a pointwise limit of indicators of half-spaces in $\cH_0$.

\section{Proofs for Sections~\ref{sec:main}, \ref{sec:det} and~\ref{sec:quant}}\label{app:proofs34}

\subsection{\texorpdfstring{Proof of Lemma~\ref{lem:onedir}}{Proof of the reduction to one direction}}\label{app:onedir}
\begin{proof}[Proof of Lemma~\ref{lem:onedir}]
Write $Y_i=\sca{X_i}{u_0}$, $F=F_{u_0}$ and $Q(\alpha)=Q(u_0,\alpha)$. Since $F$ is continuous, the variables
$U_i=F(Y_i)$ are independent and uniform on $(0,1)$.

By the definition of $Q$, we have $Q(U_i)\le Y_i$ almost surely.
Since $Q(U_i)$ and $Y_i$ have the same law, they are equal almost surely. We work on the probability-one event where
$Y_i=Q(U_i)$ for every $i$.

Continuity of $F$ gives $F(Q(\alpha))=\alpha$ for every $\alpha\in(0,1)$. Hence $Q$ is strictly increasing on $(0,1)$,
so $Y_i\le Q(\alpha)$ if and only if $U_i\le\alpha$. It follows that
\[
F_{n,u_0}\bigl(Q(\alpha)\bigr)=\mathbb G_n(\alpha),\qquad \En(u_0,\alpha)=\mathbb U_n(\alpha).
\]
Let $j=\lceil n\alpha\rceil$. Then $Q_n(u_0,\alpha)=Y_{(j)}$, and monotonicity of $F$ gives
\[
F\bigl(Q_n(u_0,\alpha)\bigr)=F(Y_{(j)})=U_{(j)}=\mathbb G_n^{-1}(\alpha).
\]
This proves~\eqref{eq:onedir}. By the definition of $\Kn$, we obtain $\Kn(u_0,\alpha)=\mathbb U_n(\alpha)+\mathbb V_n(\alpha)$.
\end{proof}

\subsection{\texorpdfstring{Proof of Proposition~\ref{prop:finite}}{Proof of the finite-direction result}}\label{app:finite}
\begin{proof}[Proof of Proposition~\ref{prop:finite}]
For $u\in\cU$, put $U_i^u=F_u(\sca{X_i}{u})$, and let $\mathbb G_n^u$, $\mathbb U_n^u$ and $\mathbb V_n^u$ be defined
from $U_1^u,\dots,U_n^u$ as in Lemma~\ref{lem:onedir}. Put
\[
k_n(u)=\norm{\Kn(u,\cdot)}_{(0,1)},\qquad e_n(u)=\norm{\En(u,\cdot)}_{(0,1)},\qquad s_n=n^{-1/4}(\log n)^{1/2}.
\]
For each $u\in\cU$, continuity of $F_u$ and Lemma~\ref{lem:onedir} give, almost surely, for every $n\ge1$,
\[
\En(u,\cdot)=\mathbb U_n^u,\qquad \Kn(u,\cdot)=\mathbb U_n^u+\mathbb V_n^u\qquad\text{on }(0,1).
\]
As $\cU$ is finite, we work on an event of probability one on which these identities and both relations
in~\eqref{eq:kiefer} hold in every direction. Since $\mathbb G_n^u$ is piecewise constant, it differs from the identity
somewhere on $(0,1)$. Hence $e_n(u)=\norm{\mathbb U_n^u}_{(0,1)}>0$ for every $u$.

For $n\ge2$, put
\[
\eta_n=\max_{u\in\cU}\Bigl\lvert\frac{k_n(u)}{s_n\,e_n(u)^{1/2}}-1\Bigr\rvert.
\]
By the self-normalised relation in~\eqref{eq:kiefer} (\cite{Sho82,DM90}) and finiteness of $\cU$, $\eta_n\to0$. For all sufficiently large
$n$, we have $\eta_n<1$. Since $\norm{\Kn}_{\cU\times(0,1)}=\max_uk_n(u)$ and $\norm{\En}_{\cU\times(0,1)}=\max_ue_n(u)$,
taking maxima in the inequalities
\[
(1-\eta_n)\,s_n\,e_n(u)^{1/2}\le k_n(u)\le(1+\eta_n)\,s_n\,e_n(u)^{1/2}
\]
gives
\[
1-\eta_n\le\frac{\norm{\Kn}_{\cU\times(0,1)}}{s_n\norm{\En}_{\cU\times(0,1)}^{1/2}}\le1+\eta_n.
\]
This proves the first assertion.

For each $u\in\cU$, Kiefer's limsup formula in~\eqref{eq:kiefer} gives
\[
\limsup_{n\to\infty}\frac{k_n(u)}{s_n(\log\log n)^{1/4}}=2^{-1/4}.
\]
The limsup of a finite maximum is the maximum of the individual limsups. Hence
\[
\limsup_{n\to\infty}\frac{\norm{\Kn}_{\cU\times(0,1)}}{s_n(\log\log n)^{1/4}}
=\max_{u\in\cU}\limsup_{n\to\infty}\frac{k_n(u)}{s_n(\log\log n)^{1/4}}=2^{-1/4}.\qedhere
\]
\end{proof}

The proof of Proposition~\ref{prop:finite} requires $\cU$ to be finite and independent of $n$.

\subsection{\texorpdfstring{Proof of Proposition~\ref{prop:global}}{Proof of the global size bound}}\label{app:global}
\begin{proof}[Proof of Proposition~\ref{prop:global}]
By Appendix~\ref{sec:meas}, there is a countable subclass $\cH_0'\subseteq\cH_\cU$ such that every indicator
$\ind_H$, $H\in\cH_\cU$, is a pointwise limit of indicators from $\cH_0'$. Dominated convergence under $P$ and $P_n$
gives, for every sample,
\[
\norm{\Lam}_\cU=\sup_{H\in\cH_0'}\abs{\Lam(H)}.
\]
In particular, $\norm{\Lam}_\cU$ is measurable.

Let $\varepsilon_1,\dots,\varepsilon_n$ be independent Rademacher variables, independent of the sample, and put
\[
Z_H=\frac1{\sqrt n}\sum_{i=1}^n\varepsilon_i\ind_H(X_i).
\]
By symmetrisation~\cite[Lemma~2.3.1]{VW96},
\begin{equation*}
\EE\norm{\Lam}_\cU\le2\,\EE\sup_{H\in\cH_0'}\abs{Z_H}.\tag{$*$}
\end{equation*}
Let $\EE_\varepsilon$ denote expectation over the Rademacher variables, conditionally on the sample. By Hoeffding's
inequality, $H\mapsto Z_H$ has sub-Gaussian increments for the distance
\[
d_{P_n}(H,H')=\norm{\ind_H-\ind_{H'}}_{L^2(P_n)}=\sqrt{P_n(H\triangle H')}.
\]
The $d_{P_n}$-diameter of $\cH_0'$ is at most $1$, so its $\tau$-packing number $D(\tau,\cH_0',d_{P_n})$ equals $1$ for
$\tau>1$. For any fixed $H_0\in\cH_0'$, we have $\EE_\varepsilon\abs{Z_{H_0}}\le\sqrt{P_n(H_0)}\le1$. Dudley's entropy
bound~\cite[Cor.~2.2.8]{VW96} therefore gives
\[
\EE_\varepsilon\sup_{H\in\cH_0'}\abs{Z_H}\le1+K\int_0^1\sqrt{\log D(\tau,\cH_0',d_{P_n})}\,d\tau,
\]
where $K$ is universal.

The VC dimension of $\cH_0'$ is at most $V=d+1$. Since $d_{P_n}(H,H')^2=P_n(H\triangle H')$, Haussler's $L^1(P_n)$
packing bound at radius $\tau^2$~\cite[Cor.~1]{Hau95} gives
\[
D(\tau,\cH_0',d_{P_n})\le e(V+1)\Bigl(\frac{2e}{\tau^2}\Bigr)^V,\qquad 0<\tau\le1.
\]
This bound is non-decreasing in $V$ for $\tau\le1$, so it also holds when the VC dimension is smaller than $V$.
Since $1+\log(V+1)\le2V$ and $\log(2e)<2$,
\[
\log D(\tau,\cH_0',d_{P_n})\le V\bigl(4+2\log(1/\tau)\bigr).
\]
The integral of $\sqrt{4+2\log(1/\tau)}$ over $(0,1)$ is finite. Hence there is a universal $c$ such that
$\EE_\varepsilon\sup_{H\in\cH_0'}\abs{Z_H}\le c\sqrt V$ for every sample. By $(*)$ and $V=d+1\le2d$, there is a
universal $C_0\ge1$ such that
\begin{equation*}
\EE\norm{\Lam}_\cU\le C_0\sqrt d.\tag{$**$}
\end{equation*}

Replacing one observation changes each $\Lam(H)$ by at most $n^{-1/2}$, and hence changes $\norm{\Lam}_\cU$ by at
most $n^{-1/2}$. McDiarmid's inequality~\cite{McD89} gives
\[
\PP\Bigl(\norm{\Lam}_\cU>\EE\norm{\Lam}_\cU+\sqrt{t/2}\Bigr)\le e^{-t},\qquad t\ge0.
\]
By $(**)$, this gives $\PP(\norm{\Lam}_\cU>\lambda_t)\le e^{-t}$ with $\lambda_t=C_0\sqrt d+\sqrt{t/2}$.
\end{proof}

\subsection{\texorpdfstring{Proof of Proposition~\ref{prop:osc}}{Proof of the modulus bound}}\label{app:osc}
\begin{proof}[Proof of Proposition~\ref{prop:osc}]
Recall that $\cH_0=\{H(u,y):\ u\in\cU_0,\ y\in\mathbb Q\}$, where $\cU_0$ is a fixed countable dense subset of $\Sd$,
and that $\cD_0=\{H\setminus H':\ H,H'\in\cH_0\}$.

\emph{(a).} For each $\gamma>0$, $\omega_n(\gamma)$ is measurable because the supremum is countable. It is
non-decreasing in $\gamma$ because the mass constraint increases with $\gamma$.

Fix $A=H\setminus H'\in\cD$ with $P(A)\le\gamma$. By Appendix~\ref{sec:meas}, there are $H_j,H_j'\in\cH_0$ whose
indicators converge pointwise to those of $H$ and $H'$, respectively. Hence $\ind_{A_j}\to\ind_A$ pointwise for
$A_j=H_j\setminus H_j'$. By dominated convergence, $P(A_j)\to P(A)$, and, for every sample, $\Lam(A_j)\to\Lam(A)$.

If $0<\gamma<1$, then $P(A)\le\gamma<\min(2\gamma,1)$, so $A_j$ satisfies the mass constraint for all sufficiently
large $j$. If $\gamma\ge1$, every $A_j$ satisfies it. Thus $\abs{\Lam(A)}\le\omega_n(\gamma)$. Since every slab
belongs to $\cD$, this also gives $\Om(\delta)\le\omega_n(\delta)$ for every $\delta>0$.

\emph{(b).} Fix $0<\gamma\le1$, put $p=\min(2\gamma,1)$, and let
\[
\mathcal F=\{\ind_A:\ A\in\cD_0,\ P(A)\le p\}.
\]
Writing $\Lam(\ind_A)=\Lam(A)$, we have $\omega_n(\gamma)=\sup_{f\in\mathcal F}\abs{\Lam(f)}$. For every
probability measure $\mu$ and $0<\tau\le1$,
\[
N\bigl(\tau,\mathcal F,L^2(\mu)\bigr)\le N\bigl(\tau/4,\cH,L^2(\mu)\bigr)^2\le(A_0/\tau)^{4(d+1)},
\]
where $A_0\ge3\sqrt e$ is universal. Indeed, approximating each of the two half-space indicators within $\tau/4$
approximates their difference-set indicator within $\tau/2$. Choosing one member of $\mathcal F$ from each occupied
ball gives a $\tau$-cover with centres in $\mathcal F$. The second inequality follows from Haussler's packing
bound~\cite[Cor.~1]{Hau95}.

Since $Pf^2\le p$ and $\norm f_\infty\le1$ for every $f\in\mathcal F$, the Rademacher moment bound of Gin\'e and
Guillou~\cite[Prop.~2.1]{GG01}, with $\sigma=\sqrt p$ and $U=1$, together with
symmetrisation~\cite[Lemma~2.3.1]{VW96}, gives
\[
\EE\,\omega_n(\gamma)\le C\Bigl\{\sqrt{pd\log(e/p)}+\frac{d\log(e/p)}{\sqrt n}\Bigr\}.
\]
The entropy exponent is $4(d+1)\le8d$, and $\log(A_0/\sqrt p)\le C\log(e/p)$.

Put $Z=\sqrt n\,\omega_n(\gamma)$. The functions $f-Pf$, $f\in\mathcal F$, are centred, bounded in absolute value
by $1$, and have variance at most $p$. By Bousquet's inequality~\cite[Thm.~2.3]{Bou02}, with probability at least
$1-e^{-x}$,
\[
Z\le\EE Z+\sqrt{2x(np+2\,\EE Z)}+\frac x3\le2\,\EE Z+\sqrt{2npx}+\frac{4x}3,
\]
where we used $2\sqrt{x\,\EE Z}\le x+\EE Z$.

Dividing by $\sqrt n$ and using the expectation bound gives
\[
\omega_n(\gamma)\le C\Bigl\{\sqrt{p\bigl(d\log(e/p)+x\bigr)}+\frac{d\log(e/p)+x}{\sqrt n}\Bigr\}.
\]
Since $p\le2\gamma$ and $\log(e/p)\le\log(e/\gamma)$, there is a universal $C_1\ge1$ such that
\[
\PP\biggl(\omega_n(\gamma)>C_1\Bigl\{\sqrt{\gamma\bigl(d\log(e/\gamma)+x\bigr)}+\frac{d\log(e/\gamma)+x}{\sqrt n}\Bigr\}\biggr)\le e^{-x}.
\]
Part (a) gives the same bound for $\Om(\gamma)$.

\emph{(c).} If $H\subseteq H'$ and $P(H'\setminus H)\le\gamma$, then
\[
\abs{\Lam(H')-\Lam(H)}=\abs{\Lam(H'\setminus H)}\le\omega_n(\gamma)
\]
by (a). For arbitrary $H,H'$ with $P(H\triangle H')\le\gamma$, the sets $H\setminus H'$ and $H'\setminus H$ both have
mass at most $\gamma$. Applying (a) to each gives
\[
\abs{\Lam(H)-\Lam(H')}=\bigl\lvert\Lam(H\setminus H')-\Lam(H'\setminus H)\bigr\rvert\le2\omega_n(\gamma).\qedhere
\]
\end{proof}

\subsection{\texorpdfstring{Proof of Lemma~\ref{lem:blil}}{Proof of the bounded LIL}}\label{app:blil}
\begin{proof}[Proof of Lemma~\ref{lem:blil}]
Let $\cH_0'$ be the countable subclass of $\cH_\cU$ given by Appendix~\ref{sec:meas}. For $H\in\cH_0'$, put
\[
Z_m(H)=\sum_{i=1}^m\bigl(\ind_H(X_i)-P(H)\bigr),\qquad
\norm{Z_m}=\sup_{H\in\cH_0'}\abs{Z_m(H)}=\sqrt m\,\norm{\Lambda_m}_\cU.
\]
Fix $0<\eta<1$, and write $a_N=\sqrt{N\LL N/2}$ for $N\ge3$.

By Proposition~\ref{prop:global}, $\EE\norm{Z_N}\le C_0\sqrt{dN}$. The functions $\ind_H-P(H)$ are centred, bounded
by $1$ in absolute value, and have variance $P(H)(1-P(H))\le\frac14$. Bousquet's inequality~\cite[Thm.~2.3]{Bou02}
gives, with probability at least $1-e^{-x}$,
\[
\norm{Z_N}\le C_0\sqrt{dN}+\sqrt{2x\bigl(N/4+2C_0\sqrt{dN}\bigr)}+\frac x3.
\]
Take $x=(1+\eta)\LL N$. Then $C_0\sqrt{dN}+x/3=o(a_N)$ and
$\sqrt{2x(N/4+2C_0\sqrt{dN})}=\sqrt{1+\eta}\,a_N(1+o(1))$. Since $\sqrt{1+\eta}<1+\eta$, for all sufficiently
large $N$,
\[
\PP\bigl(\norm{Z_N}>(1+\eta)a_N\bigr)\le(\log N)^{-(1+\eta)}.
\]

To control the maximum up to $N$, observe that $Z_N-Z_m$ has the law of $Z_{N-m}$, with $Z_0=0$. By
Proposition~\ref{prop:global} and Markov's inequality, for all sufficiently large $N$,
\[
\max_{1\le m\le N}\PP\bigl(\norm{Z_N-Z_m}>\eta a_N\bigr)\le\frac{C_0\sqrt{dN}}{\eta a_N}\le\frac12.
\]
Let $\tau$ be the first $m\le N$ for which $\norm{Z_m}>(1+2\eta)a_N$, with $\tau=\infty$ if there is no such $m$.
On $\{\tau=m\}$, the inequality $\norm{Z_N-Z_m}\le\eta a_N$ implies $\norm{Z_N}>(1+\eta)a_N$. Since $\cH_0'$ is
countable, each $\norm{Z_m}$ is measurable, and $\{\tau=m\}$ depends only on $X_1,\dots,X_m$. Hence $\{\tau=m\}$ is
independent of $Z_N-Z_m$, and
\[
\begin{aligned}
\PP\bigl(\norm{Z_N}>(1+\eta)a_N\bigr)
&\ge\sum_{m\le N}\PP\bigl(\tau=m,\ \norm{Z_N-Z_m}\le\eta a_N\bigr)\\
&=\sum_{m\le N}\PP(\tau=m)\,\PP\bigl(\norm{Z_N-Z_m}\le\eta a_N\bigr)\\
&\ge\tfrac12\,\PP\Bigl(\max_{1\le m\le N}\norm{Z_m}>(1+2\eta)a_N\Bigr).
\end{aligned}
\]
Therefore
\[
\PP\Bigl(\max_{1\le m\le N}\norm{Z_m}>(1+2\eta)a_N\Bigr)\le2(\log N)^{-(1+\eta)}.
\]

Fix $\theta>1$ and put $N_j=\lfloor\theta^j\rfloor$. Since $\log N_j\sim j\log\theta$, the bound
$2(\log N_j)^{-(1+\eta)}$ is summable in $j$. By the Borel--Cantelli lemma, almost surely,
$\max_{m\le N_j}\norm{Z_m}\le(1+2\eta)a_{N_j}$ for all sufficiently large $j$. Since $a_N$ is non-decreasing for
$N\ge3$, for every $N_{j-1}<n\le N_j$,
\[
\frac{\norm{\Lam}_\cU}{\sqrt{\LL n/2}}=\frac{\norm{Z_n}}{a_n}\le(1+2\eta)\,\frac{a_{N_j}}{a_{N_{j-1}}}.
\]
The ratio $a_{N_j}/a_{N_{j-1}}$ tends to $\sqrt\theta$. Since $\sqrt{\LL n/2}=\frac12\sqrt{2\LL n}$, taking
$\eta\downarrow0$ and $\theta\downarrow1$ along countable sequences gives
\[
\limsup_{n\to\infty}\frac{\norm{\Lam}_\cU}{\sqrt{2\LL n}}\le\frac12\qquad\text{almost surely}.
\]
Since $1/\sqrt2<1$, it follows that, almost surely, $\norm{\Lam}_\cU\le\sqrt{\LL n}$ for all sufficiently large $n$.
\end{proof}

\subsection{A counterexample for \texorpdfstring{$r<1/2$}{r<1/2}}\label{app:critical}
Let $0<r<\tfrac12$, $d=1$ and $\cU=\{1\}$, and let $P$ have density
\[
f_r(y)=c_r(1+\abs y^r)\ind_{[-1,1]}(y),\qquad c_r=\frac{r+1}{2(r+2)},
\]
as in Remark~\ref{rem:critical}. We prove that
\[
n^{r/2}\Rn(\tfrac12)\rightsquigarrow W_r:=-\frac{c_r}{1+r}\operatorname{sgn}(Z)\abs Z^{1+r},\qquad
Z\sim\mathcal N\bigl(0,1/(4c_r^2)\bigr),
\]
and that $W_r$ has no atom at zero.

\begin{proof}
We suppress the single direction and write $F$ for the distribution function of $P$. By symmetry, $Q(\tfrac12)=0$,
and $h(\tfrac12)=f_r(0)=c_r$. For $\abs y\le1$,
\[
F(y)-\tfrac12-c_ry=c_r\int_0^y\abs s^r\,ds=\frac{c_r}{1+r}\operatorname{sgn}(y)\abs y^{1+r}.
\]
Put $q_n=Q_n(\tfrac12)$. Almost surely, $q_n\in[-1,1]$ for every $n$. The definitions of $\Rn$ and $\Kn$ therefore give
\[
n^{r/2}\bigl(\Rn(\tfrac12)-\Kn(\tfrac12)\bigr)=-\frac{c_r}{1+r}\operatorname{sgn}(\sqrt n\,q_n)\,\abs{\sqrt n\,q_n}^{1+r}.
\]
At the median, $F'(0)=c_r>0$, so the quantile central limit theorem gives $\sqrt n\,q_n\rightsquigarrow Z$. Continuity
of $F$ allows us to apply Theorem~\ref{thm:prob} with $d=1$. Together with $r<\tfrac12$, this gives
\[
n^{r/2}\Kn(\tfrac12)=O_\PP\bigl(n^{r/2-1/4}(\log n)^{1/2}\bigr)\longrightarrow0\qquad\text{in probability}.
\]
The continuous mapping theorem and Slutsky's lemma now give $n^{r/2}\Rn(\tfrac12)\rightsquigarrow W_r$. Finally,
$\PP(W_r=0)=\PP(Z=0)=0$.
\end{proof}

\section{External inputs}\label{app:inputs}
We record the probability estimates used in Section~\ref{sec:upper} and Appendix~\ref{app:aux}. Write $\varphi$ and
$\Phibar$ for the standard normal density and upper tail.

\begin{fact}[Petrov's moderate-deviation theorem]\label{inp:petrov}
Let $\xi_1,\xi_2,\dots$ be i.i.d.\ centred random variables with variance $\sigma^2>0$. Suppose that
$\EE e^{t\xi_1}<\infty$ for all $t$ in a neighbourhood of zero, and put $Z_n=\sum_{i=1}^n\xi_i$. For every sequence
$x_n\ge0$ with $x_n=o(n^{1/6})$,
\[
\frac{\PP(Z_n\ge\sigma\sqrt n\,x_n)}{\Phibar(x_n)}\longrightarrow1.
\]
This follows from Petrov~\cite[Ch.~VIII, \S2, Thm.~1]{Pet75}, since $x_n^3/\sqrt n\to0$.
\end{fact}

\begin{fact}[normal tail bounds]\label{inp:mills}
Gordon's inequality~\cite{Gor41} gives
\[
\Phibar(t)\ge\frac t{1+t^2}\,\varphi(t),\qquad t>0.
\]
In particular, $\Phibar(t)\ge\varphi(t)/(2t)$ for $t\ge1$. We also use the comparison
\[
\frac{\Phibar(a)}{\Phibar(b)}\le\exp\bigl((b-a)(\max\{b,0\}+2)\bigr),\qquad-1\le a\le b.
\]
Indeed, the normal hazard rate $g=\varphi/\Phibar$ is increasing, since $g'(t)=g(t)(g(t)-t)$ and
$\varphi(t)=\int_t^\infty s\varphi(s)\,ds>t\Phibar(t)$. Thus $g(t)\le g(1)\le2$ for $t\le1$, by Gordon's inequality
at $t=1$, while Gordon's inequality gives $g(t)\le t+1/t\le t+1$ for $t\ge1$. Integrating $g$ over $[a,b]$ gives
the comparison.
\end{fact}

\begin{fact}[Bernstein bounds]\label{inp:bern}
(a) If $N\sim\mathrm{Bin}(n,p)$, then for every $r>0$,
\[
\PP(\abs{N-np}\ge r)\le2\exp\Bigl(-\frac{r^2}{2(np+r/3)}\Bigr).
\]
Apply Bernstein's inequality~\cite[eq.~(2.10)]{BLM13} to the centred indicators and their negatives, using
$np(1-p)\le np$.

(b) If $Y\sim\Poi(\nu)$, with $\nu\ge0$, then for every $t>0$,
\[
\PP(Y-\nu\ge t)\le\exp\Bigl(-\frac{t^2}{2(\nu+t/3)}\Bigr).
\]
For $\nu>0$, the Chernoff bound is $\exp[-\nu h(t/\nu)]$, where $h(s)=(1+s)\log(1+s)-s$. The inequality
$h(s)\ge s^2/[2(1+s/3)]$ for $s\ge0$ gives the stated bound~\cite[Sect.~2.2 and p.~36]{BLM13}. For $\nu=0$, the
probability is zero.
\end{fact}

\begin{fact}[Hartman--Wintner law of the iterated logarithm]\label{inp:hw}
Let $\xi_1,\xi_2,\dots$ be i.i.d.\ centred random variables with variance $0<\sigma^2<\infty$, and put
$Z_n=\sum_{i=1}^n\xi_i$. Then~\cite{HW41}
\[
\liminf_{n\to\infty}\frac{Z_n}{\sqrt{2\sigma^2n\LL n}}=-1\qquad\text{almost surely}.
\]
\end{fact}

\begin{fact}[half-space empirical process]\label{inp:vw}
The class $\cH$ of closed half-spaces is a VC class with envelope $1$ and admits the countable pointwise
approximation of Appendix~\ref{sec:meas}. Hence, for every $P$,
\[
\Lam\rightsquigarrow\mathbb B_P\qquad\text{in }\ell^\infty(\cH),
\]
where $\mathbb B_P$ is a tight $P$-Brownian bridge~\cite{VW96}. We use the continuous mapping and portmanteau
theorems in the form of~\cite[Thms.~1.3.6 and~1.3.4]{VW96}.
\end{fact}

\section{Auxiliary proofs for the exact constant}\label{app:aux}
\subsection{From the hypotheses of Theorem~\ref{thm:sharp} to the working hypotheses}\label{app:hyp}

\begin{lemma}\label{lem:hypP}
Assume \CH{}. Then \Hone{} holds. Moreover, for every $\delta\in(0,\tfrac12)$, \Hthree{} holds on $\Delta_\delta=[\delta,1-\delta]$, for some $m_\delta>0$ and $\gamma_\delta\in(0,1]$.
\end{lemma}
\begin{proof}
By \CH{}, $P$ has a bounded density $f$ and $P(D)=1$ for a bounded connected open set $D$. Since $D\subseteq B(0,R)$,
this gives \Hone{}.

Fix $0<\delta<\tfrac12$ and put
\[
\mathcal K_\delta=\bigl\{(u,s)\in\Sd\times\R:\ \tfrac\delta2\le F_u(s)\le1-\tfrac\delta2\bigr\}.
\]
Since $P(B(0,R))=1$, $F_u(s)=0$ for $s<-R$ and $F_u(s)=1$ for $s\ge R$. Hence $\mathcal K_\delta\subseteq\Sd\times[-R,R]$.

If $(u_j,s_j)\to(u,s)$, then $\mathbf 1_{H(u_j,s_j)}\to\mathbf 1_{H(u,s)}$ outside the hyperplane $\{x:\sca xu=s\}$. By
\Cone{}, this hyperplane has $P$-mass zero, so dominated convergence gives $F_{u_j}(s_j)\to F_u(s)$. Thus
$\mathcal K_\delta$ is closed and bounded, hence compact.

Fix $(u,s)\in\mathcal K_\delta$. Since $D$ is open and connected, its projection onto $u$ is an open interval
$(s_u^-,s_u^+)$. As $P(D)=1$, we have $F_u(s_u^-)=0$ and $F_u(s_u^+)=1$. Since $0<F_u(s)<1$, monotonicity of $F_u$
gives $s\in(s_u^-,s_u^+)$. Choose $x\in D$ with $\sca xu=s$ and a closed ball $B(x,r)\subset D$. Since $f$ is
continuous and positive on this ball, $b=\min_{B(x,r)}f>0$.

The set
\[
N_{u,s}=\bigl\{(u',s')\in\Sd\times\R:\ \abs{\sca x{u'}-s'}<r/2\bigr\}
\]
is an open neighbourhood of $(u,s)$. For every $(u',s')\in N_{u,s}$, the hyperplane at level $s'$ with normal $u'$ cuts
$B(x,r)$ in a disk of radius at least $\sqrt3\,r/2$. Hence
\[
\int_{(u')^\perp}f(s'u'+w)\,dw\ge b\,\abs{B^{d-1}}\Bigl(\frac{\sqrt3\,r}2\Bigr)^{d-1}.
\]
By compactness, finitely many of the neighbourhoods $N_{u,s}$ cover $\mathcal K_\delta$. Let $m_\delta>0$ be the minimum
of the corresponding lower bounds. Every $(u,s)\in\mathcal K_\delta$ lies in one of these neighbourhoods, so
\[
\int_{u^\perp}f(su+w)\,dw\ge m_\delta,\qquad(u,s)\in\mathcal K_\delta.
\]

With $M$ as in \Cone{}, put $\gamma_\delta=\min\{1,\delta/(2M)\}$. By \Cone{}, $F_u(Q(u,\delta))=\delta$ and
$F_u(Q(u,1-\delta))=1-\delta$. Since $F_u$ is non-decreasing and $M$-Lipschitz, for every
\[
Q(u,\delta)-\gamma_\delta\le s\le Q(u,1-\delta)+\gamma_\delta
\]
we have
\[
\tfrac\delta2\le\delta-M\gamma_\delta\le F_u(s)\le1-\delta+M\gamma_\delta\le1-\tfrac\delta2.
\]
Thus $(u,s)\in\mathcal K_\delta$ throughout this interval. For any $y\le y'$ in the interval, Fubini's theorem gives
\[
F_u(y')-F_u(y)=\int_y^{y'}\int_{u^\perp}f(su+w)\,dw\,ds\ge m_\delta(y'-y).
\]
The constants $m_\delta$ and $\gamma_\delta$ are independent of $u$, which proves \Hthree{}.
\end{proof}

\begin{lemma}\label{lem:hypU}
If $\cU\subseteq\Sd$ is a non-empty compact embedded $C^1$ submanifold of dimension $k\ge1$, with or without boundary,
then \Htwo{} and \Htwop{} hold.
\end{lemma}
\begin{proof}
We use local coordinates in which a grid in $\R^k$ gives both a covering of $\cU$ and a collection of separated
directions near each point of $\cU$.

\emph{Step 1: Charts.} Fix $u\in\cU$. Choose a relatively open neighbourhood $V$ of $u$ in $\cU$ and a $C^1$
homeomorphism $\Psi:O\to V$ with $\Psi(0)=u$ and $\operatorname{rank}\mathrm d\Psi(0)=k$, where $O$ is open in
\[
\begin{cases}
\R^k, & u\text{ an interior point},\\
\R^{k-1}\times[0,\infty), & u\text{ a boundary point}.
\end{cases}
\]
In a boundary chart, $\mathrm d\Psi$ is continuous up to the boundary of the model half-space. Choose $\ell>0$ so that
\[
\mathcal Q=
\begin{cases}
[-\ell,\ell]^k, & u\text{ an interior point},\\
[-\ell,\ell]^{k-1}\times[0,\ell], & u\text{ a boundary point},
\end{cases}
\qquad\mathcal Q\subseteq O.
\]
Let $a_u>0$ be the smallest singular value of $\mathrm d\Psi(0)$. Decreasing $\ell$, we may assume
\[
\sup_{\mathcal Q}\norm{\mathrm d\Psi-\mathrm d\Psi(0)}\le\frac{a_u}2,\qquad b_u:=\sup_{\mathcal Q}\norm{\mathrm d\Psi}<\infty.
\]
Since $\mathcal Q$ is convex, for $s,t\in\mathcal Q$,
\[
\Psi(t)-\Psi(s)-\mathrm d\Psi(0)(t-s)=\int_0^1\bigl(\mathrm d\Psi(s+\theta(t-s))-\mathrm d\Psi(0)\bigr)(t-s)\,d\theta,
\]
and the integral has norm at most $\tfrac{a_u}2\norm{t-s}$. Since $\norm{\mathrm d\Psi(0)(t-s)}\ge a_u\norm{t-s}$, the
reverse triangle inequality and the mean value inequality give
\[
\frac{a_u}2\norm{t-s}\le\norm{\Psi(t)-\Psi(s)}\le b_u\norm{t-s},\qquad s,t\in\mathcal Q.
\]

\emph{Step 2: Uniform bi-Lipschitz bounds.} For each $u\in\cU$, put
\[
\tilde V_u=\Psi\bigl(\{s\in O:\norm s<\ell/2\}\bigr)\subseteq\Psi\bigl(\tfrac12\mathcal Q\bigr).
\]
Since $\Psi$ is a homeomorphism onto a relatively open subset of $\cU$, $\tilde V_u$ is a relatively open neighbourhood
of $u$ in $\cU$. By compactness, finitely many of these neighbourhoods cover $\cU$. Index the corresponding charts and
constants by $i=1,\dots,I$, and put
\[
a=\tfrac12\min_{1\le i\le I}a_i,\qquad b=\max_{1\le i\le I}b_i.
\]
By Step~1,
\begin{equation*}
a\norm{s-t}\le\norm{\Psi_i(s)-\Psi_i(t)}\le b\norm{s-t},\qquad s,t\in\mathcal Q_i,\quad1\le i\le I.\tag{$*$}
\end{equation*}

\emph{Step 3: Covering \Htwo{}.} Fix $0<\varepsilon\le1$ and put $h=\varepsilon/(b\sqrt k)$. In each chart, we take the
images of the points of a grid of mesh $h$ as covering centres. On each coordinate interval $[\sigma,\tau]$ of
$\tfrac12\mathcal Q_i$, take the grid
\[
\{\sigma+jh:\ j=0,\dots,\lfloor(\tau-\sigma)/h\rfloor\}\cup\{\tau\}.
\]
Consecutive grid points are at distance at most $h$. Since $\tau-\sigma\le\ell_i$, each coordinate grid has at most
$\ell_i/h+2$ points.

Let $G_i$ be the product grid. For $s\in\tfrac12\mathcal Q_i$, let $g_m$ be the largest point of the $m$th coordinate
grid with $g_m\le s_m$, $m=1,\dots,k$. Then $g=(g_1,\dots,g_k)\in G_i$ and $0\le s_m-g_m\le h$ for every $m$. By $(*)$,
\[
\norm{\Psi_i(s)-\Psi_i(g)}\le b\norm{s-g}\le b\sqrt k\,h=\varepsilon.
\]
The sets $\Psi_i(\tfrac12\mathcal Q_i)$ cover $\cU$, so the closed balls of radius $\varepsilon$ centred at the points of
$\bigcup_{i=1}^I\Psi_i(G_i)\subseteq\cU$ cover $\cU$. Since $\varepsilon\le1$, the number of centres is at most
\[
\sum_{i=1}^I\abs{G_i}\le\sum_{i=1}^I\Bigl(\frac{b\sqrt k\,\ell_i}\varepsilon+2\Bigr)^k\le C_\cU\,\varepsilon^{-k},\qquad
C_\cU=\sum_{i=1}^I\bigl(b\sqrt k\,\ell_i+2\bigr)^k.
\]

\emph{Step 4: Local packing \Htwop{}.} Put
\[
r_\cU=\min\Bigl\{\frac12,\ \frac{b\sqrt k}2\min_{1\le i\le I}\ell_i\Bigr\},\qquad c_\cU=\Bigl(\frac a{b\sqrt k}\Bigr)^k.
\]
Fix $u_0\in\cU$ and $0<\varepsilon\le r\le r_\cU$. Choose $i$ and $s_0\in\tfrac12\mathcal Q_i$ with $\Psi_i(s_0)=u_0$, and
put $t=r/(b\sqrt k)\le\ell_i/2$. Each coordinate of $s_0$ is at most $\ell_i/2$, so increasing it by at most $t$ keeps it
in its defining interval. Thus $s_0+[0,t]^k\subseteq\mathcal Q_i$, including in a boundary chart. By $(*)$,
\[
\norm{\Psi_i(s)-u_0}\le b\norm{s-s_0}\le b\sqrt k\,t=r,\qquad s\in s_0+[0,t]^k.
\]
Let $A=\bigl(s_0+(\varepsilon/a)\mathbb Z^k\bigr)\cap\bigl(s_0+[0,t]^k\bigr)$. Counting the grid points in each coordinate
gives
\[
\abs A=\Bigl(\Bigl\lfloor\frac{at}\varepsilon\Bigr\rfloor+1\Bigr)^k\ge\Bigl(\frac{at}\varepsilon\Bigr)^k
=c_\cU\Bigl(\frac r\varepsilon\Bigr)^k.
\]
For distinct $s,s'\in A$, some coordinate differs by a non-zero multiple of $\varepsilon/a$. Hence, by $(*)$,
\[
\norm{\Psi_i(s)-\Psi_i(s')}\ge a\norm{s-s'}\ge a\norm{s-s'}_\infty\ge\varepsilon.
\]
To obtain separation in $d_\pm$, it remains to bound $\norm{u+u'}$ from below for $u,u'\in B(u_0,r)$. By the triangle
inequality,
\[
\norm{u+u'}\ge2\norm{u_0}-\norm{u-u_0}-\norm{u'-u_0}\ge2-2r\ge1\ge\varepsilon.
\]
Hence $d_\pm\bigl(\Psi_i(s),\Psi_i(s')\bigr)\ge\varepsilon$ for distinct $s,s'\in A$. Thus
$\Psi_i(A)\subseteq\cU\cap B(u_0,r)$ is $\varepsilon$-separated in $d_\pm$, with
\[
\abs{\Psi_i(A)}=\abs A\ge c_\cU(r/\varepsilon)^k.
\]
This proves \Htwop{}.
\end{proof}

\subsection{\texorpdfstring{Proof of Lemma~\ref{lem:dirint}}{Proof of the slab-intersection lemma}}\label{app:dirint}
\begin{proof}[Proof of Lemma~\ref{lem:dirint}]
\emph{(a).} If $x\in B\cap\bigl(H(u,y)\triangle H(u',y)\bigr)$, then $y$ lies between $\sca xu$ and $\sca x{u'}$. Hence
\[
\abs{\sca xu-y}\le\abs{\sca x{u-u'}}\le R\norm{u-u'}.
\]
Thus $B\cap\bigl(H(u,y)\triangle H(u',y)\bigr)$ is contained in the slab $\{x:\abs{\sca xu-y}\le R\norm{u-u'}\}$. Since
$P(B)=1$ and the projected density in direction $u$ is bounded by $M$ by \Cone{}, the symmetric difference has mass at
most $2MR\norm{u-u'}$.

\emph{(b).} Let $\theta\in(0,\pi)$ be the angle between $u$ and $u'$, and put $V=\operatorname{span}\{u,u'\}$. Choose a
unit vector $e_2\in V$ orthogonal to $u$ such that $u'=\cos\theta\,u+\sin\theta\,e_2$. For $v=su+re_2$, the map
\[
(s,r)\longmapsto\bigl(\sca vu,\sca v{u'}\bigr)=(s,s\cos\theta+r\sin\theta)
\]
has Jacobian determinant $\sin\theta$. The inverse image $\Pi\subseteq V$ of the rectangle $(a,b]\times(a',b']$
therefore has area $(b-a)(b'-a')/\sin\theta$. Since $\sca xu$ and $\sca x{u'}$ depend only on the orthogonal projection
of $x$ onto $V$,
\[
S(u,a,b)\cap S(u',a',b')=\Pi+V^\perp.
\]
For each $v\in\Pi$, the section $B\cap(v+V^\perp)$ has $(d-2)$-dimensional volume at most $\abs{B^{d-2}}R^{d-2}$. When $d=2$,
$V^\perp=\{0\}$, so each section is empty or a singleton. Its $0$-dimensional volume, given by counting measure, is
therefore at most $\abs{B^0}=1$. By
Fubini's theorem and \Hone{}, integration over $\Pi$ gives
\[
P\bigl(S(u,a,b)\cap S(u',a',b')\bigr)\le\norm f_\infty\abs{B^{d-2}}R^{d-2}\,\frac{(b-a)(b'-a')}{\sin\theta}.
\]
Finally, put $\theta'=\min\{\theta,\pi-\theta\}$. Since $d_\pm(u,u')=2\sin(\theta'/2)$ and $\theta'\le\pi/2$,
\[
\sin\theta=d_\pm(u,u')\cos(\theta'/2)\ge\frac{d_\pm(u,u')}{\sqrt2}.
\]
Substitution gives (b).
\end{proof}

\subsection{\texorpdfstring{Proof of Lemma~\ref{lem:net}}{Proof of the net lemma}}\label{app:net}
\begin{proof}[Proof of Lemma~\ref{lem:net}]
\emph{Step 1: Construction.} Put $h=\eta\delta/4$ and $\varepsilon=\eta\delta/(8MR)$, so that $2MR\varepsilon=h$. Since
$MR\ge\frac12$, we have $\varepsilon\le\frac14$. By \Htwo{}, there is an $\varepsilon$-net $\cU_\varepsilon\subseteq\cU$ with
at most $C_\cU\varepsilon^{-k}$ points. Let
\[
G=\{jh:\ j\in\mathbb Z,\ 0\le jh\le1\}\cup\{1\}.
\]
Consecutive elements of $G$ differ by at most $h$, and $\abs G\le1/h+2\le6/(\eta\delta)$. For each
$u'\in\cU_\varepsilon$, put
\[
y(u',0)=-2R,\qquad y(u',1)=2R,\qquad y(u',\beta)=Q(u',\beta)\quad\text{for }\beta\in G\cap(0,1).
\]
By \Hone{} and \Cone{}, $F_{u'}(y(u',\beta))=\beta$ for every $\beta\in G$, and $y(u',\cdot)$ is non-decreasing on $G$.
Let $\cN$ be the family of slabs
\[
S\bigl(u',y(u',\beta),y(u',\beta')\bigr),\qquad u'\in\cU_\varepsilon,\quad\beta,\beta'\in G,\quad
0\le\beta'-\beta\le(1+\eta)\delta.
\]
Each member has mass $\beta'-\beta\le(1+\eta)\delta$.

\emph{Step 2: Approximation.} Let $S(u,a,b)$ be as in Lemma~\ref{lem:net}(b), and choose $u'\in\cU_\varepsilon$ with $\norm{u-u'}\le\varepsilon$. By
Lemma~\ref{lem:dirint}(a),
\[
P\bigl(H(u,s)\triangle H(u',s)\bigr)\le2MR\varepsilon=h,\qquad s\in\{a,b\}.
\]
Let $\beta$ be the largest element of $G$ at most $F_{u'}(a)$, and $\beta'$ the smallest element of $G$ at least
$F_{u'}(b)$. Since $F_{u'}(a)\le F_{u'}(b)$, we have $\beta\le\beta'$. Put $a'=y(u',\beta)$ and $b'=y(u',\beta')$.
Half-spaces with the same normal are nested, so
\[
\begin{aligned}
P\bigl(H(u',a)\triangle H(u',a')\bigr)&=F_{u'}(a)-\beta,\\
P\bigl(H(u',b)\triangle H(u',b')\bigr)&=\beta'-F_{u'}(b).
\end{aligned}
\]
By the choice of $\beta$ and $\beta'$, since consecutive elements of $G$ differ by at most $h$, both $F_{u'}(a)-\beta$ and
$\beta'-F_{u'}(b)$ are at most $h$. The triangle inequality for symmetric differences therefore bounds both endpoint
errors in Lemma~\ref{lem:net}(b) by $2h=\eta\delta/2$. Finally,
\[
\beta'-\beta\le F_{u'}(b)-F_{u'}(a)+2h\le F_u(b)-F_u(a)+4h\le(1+\eta)\delta,
\]
so $S(u',a',b')\in\cN$.

\emph{Step 3: Count.} For each $\beta\in G$, the interval $[\beta,\beta+(1+\eta)\delta]$ contains at most
\[
\frac{(1+\eta)\delta}h+2=\frac{4(1+\eta)}\eta+2\le\frac{10}\eta
\]
elements of $G$, including the possible extra endpoint $1$. Multiplying by $\abs G$ and $\abs{\cU_\varepsilon}$ gives
\[
\abs\cN\le\frac{10}\eta\,\frac6{\eta\delta}\,C_\cU\varepsilon^{-k}=60\,C_\cU(8MR)^k\eta^{-(k+2)}\delta^{-(k+1)}.\qedhere
\]
\end{proof}

\subsection{\texorpdfstring{Proof of Lemma~\ref{lem:block}}{Proof of the almost-sure scale lemma}}\label{app:block}
\begin{proof}[Proof of Lemma~\ref{lem:block}]
Fix $c>0$ and $0<\varepsilon\le1$. Write
\[
\delta_n=c\sqrt{\frac{\LL n}n},\qquad L_n=\log(1/\delta_n),\qquad Z_n(A)=\sqrt n\,\Lam(A).
\]
Put
\[
\tau=\frac{\varepsilon^2(k+1)}{18C_1^2d},\qquad n_j=\lfloor(1+\tau)^j\rfloor,\qquad N_j=n_{j+1}-n_j.
\]
The sequence $n_j$ is strictly increasing for all sufficiently large $j$, and $N_j/n_j\to\tau$. Write
\[
\delta^*_j=\delta_{n_j},\qquad L^*_j=L_{n_j},\qquad b_j=\sqrt{2(k+1)n_j\delta^*_jL^*_j}.
\]

\emph{Step 1: Bound at $n_j$.} Since $\delta^*_j\to0$, $L^*_j\sim\frac12\log n_j$, and
\[
n_j\delta^*_j=c\sqrt{n_j\LL n_j},
\]
the hypotheses of Proposition~\ref{prop:tail} hold at $(n_j,\delta^*_j)$ for all sufficiently large $j$. Hence
\[
\sup_{\substack{S\in\cS_\cU\\P(S)\le\delta^*_j}}\abs{Z_{n_j}(S)}\le(1+4\varepsilon)b_j
\]
outside an event of probability at most $C_\varepsilon(\delta^*_j)^{\varepsilon(k+1)}$. These probabilities are summable in
$j$, since $\delta^*_j\le n_j^{-1/3}$ for all sufficiently large $j$ and $n_j$ grows geometrically.

\emph{Step 2: Between $n_j$ and $n_{j+1}$.} For $1\le m\le N_j$, put $Z^{(j)}_m=Z_{n_j+m}-Z_{n_j}$. Let
\[
\mathcal F_j=\{D\in\cD_0:P(D)\le\min(2\delta^*_j,1)\},\qquad\norm{Z^{(j)}_m}_j=\sup_{D\in\mathcal F_j}\abs{Z^{(j)}_m(D)}.
\]
By Proposition~\ref{prop:osc}(a), applied to the observations $X_{n_j+1},\dots,X_{n_j+m}$, every slab $S$ of mass at most
$\delta^*_j$ satisfies
\[
\abs{Z^{(j)}_m(S)}\le\norm{Z^{(j)}_m}_j.
\]
The variable $\norm{Z^{(j)}_m}_j$ has the same law as $\sqrt m\,\omega_m(\delta^*_j)$. Put
\[
A_j=d\log(e/\delta^*_j)+2\log j,\qquad s_j=C_1\bigl(\sqrt{N_j\delta^*_jA_j}+A_j\bigr).
\]
For each $1\le m\le N_j$, Proposition~\ref{prop:osc}(b) with $\gamma=\delta^*_j$ and $x=2\log j$ gives
\[
\PP\bigl(\norm{Z^{(j)}_m}_j>s_j\bigr)\le j^{-2},
\]
since $C_1\bigl(\sqrt{m\delta^*_jA_j}+A_j\bigr)\le s_j$. Enumerate the countable class $\mathcal F_j$ as $D_1,D_2,\ldots$.
Applying the maximal inequality of de la Pe\~na and Gin\'e~\cite[Prop.~1.1.2]{dlPG99} to
$\bigl(Z^{(j)}_m(D_\ell)\bigr)_{\ell=1}^q$ with the supremum norm and letting $q\to\infty$, we obtain
\[
\PP\Bigl(\max_{1\le m\le N_j}\norm{Z^{(j)}_m}_j>3s_j\Bigr)\le3j^{-2}.
\]
Since $\log j=o(L^*_j)$, we have $A_j/L^*_j\to d$. Also $A_j/b_j\to0$, because $n_j\delta^*_j/L^*_j\to\infty$.
Consequently,
\[
\frac{3s_j}{b_j}=3C_1\sqrt{\frac{N_j}{n_j}\,\frac{A_j}{2(k+1)L^*_j}}+\frac{3C_1A_j}{b_j}
\longrightarrow3C_1\sqrt{\frac{\tau d}{2(k+1)}}=\frac\varepsilon2.
\]
In particular, $3s_j\le\varepsilon b_j$ for all sufficiently large $j$.

\emph{Step 3: Conclusion.} By the Borel--Cantelli lemma, almost surely the bounds at $n_j$ and between $n_j$ and
$n_{j+1}$ hold for all sufficiently large $j$. Fix such a $j$ and let $n_j<n\le n_{j+1}$. Since $\delta_n$ is eventually
decreasing, every slab $S\in\cS_\cU$ with $P(S)\le\delta_n$ also satisfies $P(S)\le\delta^*_j$. Thus
\[
\abs{Z_n(S)}\le\abs{Z_{n_j}(S)}+\abs{Z^{(j)}_{n-n_j}(S)}\le(1+4\varepsilon)b_j+3s_j\le(1+5\varepsilon)b_j.
\]
Both $n\delta_n=c\sqrt{n\LL n}$ and $L_n=\log(1/\delta_n)$ are positive and increasing for all sufficiently large $n$.
Hence $b_j\le\sqrt{2(k+1)n\delta_nL_n}$. Dividing by $\sqrt n$ and taking the supremum over $S$ gives, almost surely,
for all sufficiently large $n$,
\[
\Om(\delta_n)\le(1+5\varepsilon)\sqrt{2(k+1)\delta_n\log(1/\delta_n)}.\qedhere
\]
\end{proof}

\subsection{\texorpdfstring{Proof of Lemma~\ref{lem:geo}}{Proof of the geometry lemma}}\label{app:geo}
\begin{proof}[Proof of Lemma~\ref{lem:geo}]
For $(u,\alpha)\in\cC$ and $0<v\le\zeta$, both $\alpha$ and $\alpha-\sigma v$ lie in
$[\alpha_0-2\zeta,\alpha_0+2\zeta]\subseteq\Delta$. Recall that $2R\,r_n=\zeta/(4M)$ and $w=2\zeta/m+2R\,r_n$.

\emph{(a).} For $x\in B$,
\[
\abs{\sca xu-\sca x{u_0}}\le R\norm{u-u_0}.
\]
Since $P(B)=1$, it follows that $F_{u_0}(y)\le F_u(y+R\norm{u-u_0})$ for every $y$. Taking $y=Q(u_0,\beta)$, \Cone{}
gives $F_{u_0}(Q(u_0,\beta))=\beta$. Hence
\[
Q(u,\beta)\le Q(u_0,\beta)+R\norm{u-u_0}.
\]
Exchanging $u$ and $u_0$ gives the reverse inequality.

For $\beta\in\Delta$, \Cone{} gives $F_{u_0}(Q(u_0,\beta))-F_{u_0}(q_0)=\beta-\alpha_0$. Both quantiles lie in the interval
of \Hthree{}, so \Hthree{} and \Cone{} give
\[
m\,\abs{Q(u_0,\beta)-q_0}\le\abs{\beta-\alpha_0}\le M\,\abs{Q(u_0,\beta)-q_0}.
\]
This gives the two bounds. Since $F_{u_0}$ is non-decreasing, $Q(u_0,\beta)-q_0$ has the sign of $\beta-\alpha_0$.

\emph{(b).} Let $\sigma=+1$, so that $\zeta/4\le\alpha_0-\alpha\le\zeta$, and let $x\in B$. If $\sca xu\le Q(u,\alpha)$,
then by part (a)
\[
\sca x{u_0}\le Q(u,\alpha)+R\,r_n\le Q(u_0,\alpha)+2R\,r_n\le q_0-\frac\zeta{4M}+2R\,r_n=q_0.
\]
If $\sca x{u_0}\le q_0$ and $\sca xu>Q(u,\alpha)$, then by part (a)
\[
\sca x{u_0}>Q(u,\alpha)-R\,r_n\ge Q(u_0,\alpha)-2R\,r_n\ge q_0-\frac\zeta m-2R\,r_n>q_0-w.
\]
This proves both inclusions for $\sigma=+1$. Let $\sigma=-1$, so that $\zeta/4\le\alpha-\alpha_0\le\zeta$, and let
$x\in B$. If $\sca x{u_0}\le q_0$, then by part (a)
\[
\sca xu\le q_0+R\,r_n\le Q(u_0,\alpha)-\frac\zeta{4M}+R\,r_n\le Q(u,\alpha)-\frac\zeta{4M}+2R\,r_n=Q(u,\alpha).
\]
If $\sca xu\le Q(u,\alpha)$ and $\sca x{u_0}>q_0$, then by part (a)
\[
\sca x{u_0}\le Q(u,\alpha)+R\,r_n\le Q(u_0,\alpha)+2R\,r_n\le q_0+\frac\zeta m+2R\,r_n<q_0+w.
\]
This proves both inclusions for $\sigma=-1$.

\emph{(c).} Write $T=T(u,\alpha,v)$, and recall that $T\subseteq B$. Let $\sigma=+1$. By part (b),
$T\subseteq H_\alpha\cap B\subseteq H_0$. For $x\in T$, $\sca xu>Q(u,\alpha-v)$ and $\alpha_0-(\alpha-v)\le2\zeta$, so by
part (a)
\[
\sca x{u_0}>Q(u_0,\alpha-v)-2R\,r_n\ge q_0-\frac{2\zeta}m-2R\,r_n=q_0-w.
\]
Let $\sigma=-1$. By part (b), $T\subseteq B\setminus H_\alpha\subseteq B\setminus H_0$. For $x\in T$,
$\sca xu\le Q(u,\alpha+v)$ and $(\alpha+v)-\alpha_0\le2\zeta$, so by part (a)
\[
\sca x{u_0}\le Q(u_0,\alpha+v)+2R\,r_n\le q_0+\frac{2\zeta}m+2R\,r_n=q_0+w.
\]
In both cases $T\subseteq W$. Since $P(B)=1$, \Cone{} gives
\[
P(T)=\bigl\lvert F_u(Q(u,\alpha-\sigma v))-F_u(Q(u,\alpha))\bigr\rvert=v.
\]
Since $\alpha$ and $\alpha-\sigma v$ lie in $\Delta$, \Hthree{} gives $\abs{Q(u,\alpha-\sigma v)-Q(u,\alpha)}\le v/m$.

\emph{(d).} Since $w\le\gamma_0$, the points $q_0$ and $q_0-\sigma w$ lie in the range of \Hthree{} for $u_0$. Hence,
by \Hthree{} and \Cone{},
\[
mw\le P(W)=\abs{F_{u_0}(q_0-\sigma w)-F_{u_0}(q_0)}\le Mw.
\]
Finally, $mw=2\zeta+m\zeta/(4M)\ge2\zeta$ and $Mw=C_W\zeta$.
\end{proof}

\subsection{Poisson tails}\label{app:poisson}

\begin{lemma}\label{lem:poi}
There is a universal constant $C_P\ge1$ such that for all real $\nu\ge1$ and $0\le x\le\nu^{1/6}$,
\begin{align}
\PP\bigl(\Poi(\nu)-\nu>x\sqrt\nu\bigr)&\ge\Phibar(x)\Bigl(1-C_P\frac{(1+x)^3}{\sqrt\nu}\Bigr),\tag{$*$}\\
\PP\bigl(\Poi(\nu)-\nu\ge x\sqrt\nu\bigr)&\le\Phibar(x)\Bigl(1+C_P\frac{(1+x)^3}{\sqrt\nu}\Bigr).\tag{$**$}
\end{align}
\end{lemma}
\begin{proof}
Fix $\nu\ge1$, let $Y\sim\Poi(\nu)$ and put $W=(Y-\nu)/\sqrt\nu$. Let $U$ be uniform on $[0,1]$, independent of $Y$,
and put $W^*=W+U/\sqrt\nu$. For every absolutely continuous $f$ with bounded derivative, the Poisson identity
$\EE[Yg(Y)]=\nu\,\EE[g(Y+1)]$ gives
\[
\begin{aligned}
\EE[Wf(W)]&=\sqrt\nu\,\EE\bigl[f(W+\nu^{-1/2})-f(W)\bigr]\\
&=\sqrt\nu\int_0^{\nu^{-1/2}}\EE\bigl[f'(W+s)\bigr]\,ds\\
&=\EE\bigl[f'(W^*)\bigr].
\end{aligned}
\]
Thus $W^*$ has the zero-bias distribution of $W$. Since $W$ is centred with variance one and $\abs{W^*-W}\le\nu^{-1/2}$,
\cite[Cor.~3.1]{CFS13} applies with $\delta=\nu^{-1/2}$. It gives a universal constant $C$ such that
\[
\Bigl\lvert\frac{\PP(W\ge y)}{\Phibar(y)}-1\Bigr\rvert\le C\,\frac{1+y^3}{\sqrt\nu},\qquad 0\le y\le\nu^{1/6}.
\]
Take $C_P=\max\{C,1\}$. Since $1+y^3\le(1+y)^3$, this gives $(**)$. For $(*)$, fix $0\le x<\nu^{1/6}$ and apply the
estimate at $y\in(x,\nu^{1/6}]$. As $y\downarrow x$, the events $\{W\ge y\}$ increase to $\{W>x\}$. By continuity
of $\Phibar$,
\[
\PP(W>x)\ge\Phibar(x)\Bigl(1-C\,\frac{1+x^3}{\sqrt\nu}\Bigr)\ge\Phibar(x)\Bigl(1-C_P\frac{(1+x)^3}{\sqrt\nu}\Bigr).
\]
At $x=\nu^{1/6}$, $(*)$ holds trivially, because $C_P(1+x)^3/\sqrt\nu>C_P\ge1$.
\end{proof}

In the proof of Lemma~\ref{lem:core}, we use the next bound to compare slab counts in a sample of fixed size $N$ with
those in a Poisson process whose total number of points has law $\Poi(N)$.

\begin{lemma}\label{lem:median}
There is a universal constant $c_0>0$ such that, for every integer $N\ge1$,
\[
\PP\bigl(\Poi(N)\le N\bigr)\ge c_0.
\]
\end{lemma}
\begin{proof}
Let $Y\sim\Poi(N)$. The upper bound of Lemma~\ref{lem:poi} at $x=0$ gives
\[
\PP(Y\le N)\ge1-\PP(Y\ge N)\ge\frac12\Bigl(1-\frac{C_P}{\sqrt N}\Bigr).
\]
This is at least $\tfrac14$ for $N\ge4C_P^2$. For $N<4C_P^2$, $\PP(Y\le N)\ge\PP(Y=0)=e^{-N}\ge e^{-4C_P^2}$. Take
$c_0=\min\{\tfrac14,e^{-4C_P^2}\}$.
\end{proof}

\subsection{\texorpdfstring{Proof of Lemma~\ref{lem:core}}{Proof of the second-moment lemma}}\label{app:core}

\begin{proof}[Proof of Lemma~\ref{lem:core}]
Let $P'$ be a probability measure, $L\ge8$, and $T_1,\dots,T_L$ measurable sets with $P'(T_l)=\vartheta$ and
$P'(T_l\cap T_{l'})\le\eta'\vartheta$ for $l\ne l'$. For $N$ independent observations $Y_1,\dots,Y_N$ with law $P'$,
write $\Lambda_N=\sqrt N(P'_N-P')$ and $\mu=N\vartheta$. Let $\varepsilon\in(0,\tfrac12]$, and put
\[
b=\log L,\qquad z=(1-\varepsilon)\sqrt{2b},\qquad\Theta_L=\sqrt{\eta'}\,b+\frac{b^{3/2}}{\sqrt\mu}.
\]
Note that $b>2$. We prove that there exists a universal constant $C_\star$ such that
\begin{equation*}
\PP\Bigl(\max_{1\le l\le L}\Lambda_N(T_l)\le z\sqrt\vartheta\Bigr)\le
C_\star\Bigl\{\sqrt b\,L^{-(2\varepsilon-\varepsilon^2)}+\Theta_L\Bigr\}.\tag{$*$}
\end{equation*}

\emph{Step 1: Reduction.} Let $C_P\ge1$ and $c_0\in(0,1]$ be the constants of Lemmas~\ref{lem:poi} and~\ref{lem:median},
respectively. Put
\[
C_\psi=17+80C_P,\qquad c_*=\frac1{4C_\psi},\qquad C_\star=\frac{4C_\psi}{c_0}.
\]
If $\Theta_L>c_*$, then $C_\star\Theta_L>1/c_0\ge1$, so $(*)$ holds. We may therefore assume $\Theta_L\le c_*$.

\emph{Step 2: Poissonisation.} Let $E$ be the set of finite counting measures $\xi$ such that $\xi(T_l)\le\mu+z\sqrt\mu$ for
every $l$. We have $\Lambda_N(T_l)\le z\sqrt\vartheta$ if and only if $\#\{i:Y_i\in T_l\}\le\mu+z\sqrt\mu$. Hence the
event in $(*)$ is $\{\sum_{i=1}^N\delta_{Y_i}\in E\}$.

Let $\Pi$ be a Poisson process with intensity $NP'$. Then its total number of points $J$ has law $\Poi(N)$.
Conditionally on $J=j$, the points of $\Pi$ are $j$ independent observations with law $P'$. Put
$g(j)=\PP(\Pi\in E\mid J=j)$. Since the threshold $\mu+z\sqrt\mu$ is fixed and adding a point can only increase the
counts, $g$ is non-increasing, and $g(N)=\PP(\sum_{i=1}^N\delta_{Y_i}\in E)$. Since $N\ge1$ is an integer,
Lemma~\ref{lem:median} gives
\begin{equation*}
\PP(\Pi\in E)\ge\PP(J\le N)\,g(N)\ge c_0\,\PP\Bigl(\sum_{i=1}^N\delta_{Y_i}\in E\Bigr).\tag{$**$}
\end{equation*}

\emph{Step 3: First moment.} Put $M_l=\Pi(T_l)\sim\Poi(\mu)$, let $\mathcal M$ be the number of $l$ with
$M_l-\mu>z\sqrt\mu$, and put $p=\PP(M_l-\mu>z\sqrt\mu)$. Then $\EE\mathcal M=Lp$ and $\{\Pi\in E\}=\{\mathcal M=0\}$.
Put $y=z^3/\sqrt\mu$. Since $b>2$ and $0<\varepsilon\le\tfrac12$,
\[
1\le\sqrt{b/2}\le z\le\sqrt{2b},\qquad y\le\frac{2^{3/2}b^{3/2}}{\sqrt\mu}\le2^{3/2}\Theta_L\le2^{3/2}c_*,\qquad
\mu\ge\frac{b^3}{c_*^2}\ge2.
\]
In particular $\mu\ge1$ and $z\le\mu^{1/6}$ (as $y\le1$), so Lemma~\ref{lem:poi} applies at $(\mu,z)$. Since
$(1+z)^3\le8z^3$ and $8C_Py\le8\cdot2^{3/2}C_Pc_*\le\tfrac12$, its lower bound gives
\[
p\ge\Phibar(z)(1-8C_Py)\ge\tfrac12\Phibar(z).
\]
Input~\ref{inp:mills} gives $\Phibar(z)\ge\varphi(z)/(2z)$. Put $C_1^\circ=8\sqrt\pi$. Since
$e^{-z^2/2}=L^{-(1-\varepsilon)^2}$ and $z\le\sqrt{2b}$,
\[
\frac1{Lp}\le4\sqrt{2\pi}\,z\,L^{-(2\varepsilon-\varepsilon^2)}\le C_1^\circ\sqrt b\,L^{-(2\varepsilon-\varepsilon^2)}.
\]
If $Lp\le1$, then $C_1^\circ\sqrt b\,L^{-(2\varepsilon-\varepsilon^2)}\ge1$, and $(*)$ holds since
$C_\star\ge4C_\psi\ge68>C_1^\circ$. We may therefore assume $Lp>1$.

\emph{Step 4: Two overlapping sets.} Fix $l\ne l'$ and put
\[
I=T_l\cap T_{l'},\qquad A=T_l\setminus I,\qquad A'=T_{l'}\setminus I.
\]
The counts $\Pi(I)$, $\Pi(A)$, $\Pi(A')$ are independent Poisson variables with means
\[
\mu_I=NP'(I)\le\eta'\mu,\qquad\mu_A=\mu_{A'}=\mu-\mu_I\ge\mu/2,
\]
where $\mu_A\ge\mu/2$ because $\sqrt{\eta'}\le\Theta_L/b\le c_*/2$, so that $\eta'\le\tfrac12$. Put
\[
t=4\bigl(\sqrt{\eta'\mu b}+b\bigr),\qquad h=t/\sqrt\mu.
\]
Input~\ref{inp:bern}(b) gives
\[
\PP\bigl(\Pi(I)-\mu_I\ge t\bigr)\le\exp\Bigl(-\frac{t^2}{2(\mu_I+t/3)}\Bigr)\le L^{-3}.
\]
Indeed, if $\mu_I\ge t/3$, the exponent is at most $-t^2/(4\mu_I)\le-4b$. If $\mu_I<t/3$, it is at most
$-3t/4\le-3b$.

Since $z\le\sqrt{2b}$,
\[
zh=4z\Bigl(\sqrt{\eta'b}+\frac b{\sqrt\mu}\Bigr)\le4\sqrt2\Bigl(\sqrt{\eta'}\,b+\frac{b^{3/2}}{\sqrt\mu}\Bigr)
=4\sqrt2\,\Theta_L\le4\sqrt2\,c_*\le\tfrac14.
\]
As $z\ge1$, this gives $h\le z/4$, so $z-h\ge\tfrac34z\ge\tfrac34$. On $\{\Pi(I)-\mu_I<t\}$, the inequality
$M_l-\mu>z\sqrt\mu$ implies
\[
\Pi(A)-\mu_A>(z-h)\sqrt\mu\ge(z-h)\sqrt{\mu_A},
\]
and the same holds for $A'$. Since $\mu_A\ge\mu/2\ge1$ and $(z-h)^3/\sqrt{\mu_A}\le\sqrt2\,y\le1$,
Lemma~\ref{lem:poi} applies at $(\mu_A,z-h)$. Since $(1+z-h)^3\le8z^3$ and $\sqrt{\mu_A}\ge\sqrt{\mu/2}$, its upper
bound gives
\[
\PP\bigl(\Pi(A)-\mu_A>(z-h)\sqrt{\mu_A}\bigr)\le\Phibar(z-h)\bigl(1+8\sqrt2\,C_Py\bigr)\le\Phibar(z-h)\,e^{12C_Py}.
\]
Input~\ref{inp:mills} gives $\Phibar(z-h)/\Phibar(z)\le\exp\bigl(h(z+2)\bigr)\le\exp(3zh)\le e^{17\Theta_L}$. Since
$8C_Py\le\tfrac12$ and $1/(1-a)\le e^{2a}$ for $0\le a\le\tfrac12$, the lower bound on $p$ gives
$\Phibar(z)\le p\,e^{16C_Py}$. Since $y\le2^{3/2}\Theta_L$ and $28\cdot2^{3/2}\le80$,
\[
\PP\bigl(\Pi(A)-\mu_A>(z-h)\sqrt{\mu_A}\bigr)\le p\,e^{17\Theta_L+28C_Py}\le p\,e^\psi,\qquad
\psi:=C_\psi\Theta_L\le\tfrac14.
\]
The same bound holds for $A'$. On $\{\Pi(I)-\mu_I<t\}$, the inequalities $M_l-\mu>z\sqrt\mu$ and
$M_{l'}-\mu>z\sqrt\mu$ require both $\Pi(A)-\mu_A$ and $\Pi(A')-\mu_{A'}$ to exceed $(z-h)\sqrt{\mu_A}$. These two
counts are independent, and $\PP(\Pi(I)-\mu_I\ge t)\le L^{-3}$. Hence
\[
q_{ll'}:=\PP\bigl(M_l-\mu>z\sqrt\mu,\ M_{l'}-\mu>z\sqrt\mu\bigr)\le L^{-3}+p^2e^{2\psi}.
\]

\emph{Step 5: Second moment.} Summing over ordered pairs,
\[
\EE\mathcal M^2=Lp+\sum_{l\ne l'}q_{ll'}\le Lp+L^{-1}+(Lp)^2e^{2\psi}.
\]
Since $2\psi\le\tfrac12$, $e^{2\psi}-1\le2\psi e^{1/2}\le4\psi$. Chebyshev's inequality and $Lp>1$ give
\[
\PP(\mathcal M=0)\le\frac{\mathrm{Var}\,\mathcal M}{(Lp)^2}\le\frac1{Lp}+\frac1{L(Lp)^2}+e^{2\psi}-1
\le C_1^\circ\sqrt b\,L^{-(2\varepsilon-\varepsilon^2)}+\frac1L+4C_\psi\Theta_L.
\]
Since $2\varepsilon-\varepsilon^2<1$ and $b>1$, $1/L\le\sqrt b\,L^{-(2\varepsilon-\varepsilon^2)}$. As
$C_1^\circ+1<68\le4C_\psi$,
\[
\PP(\mathcal M=0)\le4C_\psi\Bigl\{\sqrt b\,L^{-(2\varepsilon-\varepsilon^2)}+\Theta_L\Bigr\}.
\]
Dividing by $c_0$ in $(**)$ gives $(*)$.
\end{proof}

\subsection{\texorpdfstring{Proof of Lemma~\ref{lem:lil}}{Proof of the one-sided LIL}}\label{app:lil}
\begin{proof}[Proof of Lemma~\ref{lem:lil}]
Recall from Section~\ref{sec:lowas} that $u_0\in\cU$, $0<\varepsilon\le\tfrac14$ and $\theta\ge9$ are fixed, that
$n_j=\lfloor\theta^j\rfloor$ and $H_0=H(u_0,Q(u_0,\tfrac12))$, that $c_n=\sqrt n\,(P_n(H_0)-\tfrac12)$, and that
\[
\kappa_\theta=\sqrt{1-\theta^{-1}}-\theta^{-1/2},\qquad c_\theta=\frac{(1-\varepsilon)\kappa_\theta}{\sqrt2}.
\]
By \Cone{}, $P(H_0)=\tfrac12$. Put
\[
\xi_i=\ind_{H_0}(X_i)-\tfrac12,\qquad Z_n=\sum_{i=1}^n\xi_i=\sqrt n\,c_n.
\]
The variables $\xi_i$ are independent and identically distributed, with mean zero and variance $\tfrac14$. Since
$\xi_i$ is bounded, Cram\'er's condition holds.

For $j\ge2$, let $m_j=n_j-n_{j-1}$ and $V_j=Z_{n_j}-Z_{n_{j-1}}$. The variables $V_j$ are independent, and $V_j$ has
the law of $Z_{m_j}$. Put
\[
\varepsilon'=\frac{\varepsilon\kappa_\theta}4,\qquad x_j=(1-\varepsilon')\sqrt{2\LL n_j}.
\]
The integers $m_j$ are distinct, since $m_{j+1}-m_j\ge\theta^{j-1}(\theta-1)^2-2>0$. We may therefore define a sequence
of thresholds by setting $a_{m_j}=x_j$ for $j\ge2$ and $a_m=0$ elsewhere. Since $m_j\sim(1-\theta^{-1})\theta^j$ and
$\LL n_j\sim\log j$, we have $a_m^3/\sqrt m\to0$, that is, $a_m=o(m^{1/6})$. Petrov's moderate-deviation theorem
(Input~\ref{inp:petrov}), applied along this sequence, gives
\[
\frac{\PP(V_j\ge x_j\sqrt{m_j}/2)}{\Phibar(x_j)}\longrightarrow1.
\]

For all sufficiently large $j$, this ratio is at least $\tfrac12$ and $x_j\ge1$. By the normal tail bound of
Input~\ref{inp:mills},
\[
\PP\bigl(V_j\ge x_j\sqrt{m_j}/2\bigr)\ge\frac{\varphi(x_j)}{4x_j}
=\frac{(\log n_j)^{-(1-\varepsilon')^2}}{4\sqrt{2\pi}\,x_j}\ge\frac c{j^{(1-\varepsilon')^2}\sqrt{\log j}},
\]
where $c>0$ depends only on $\theta$ and $\varepsilon$, since $\log n_j\sim j\log\theta$ and $x_j\le\sqrt{2\LL n_j}$. As
$(1-\varepsilon')^2<1$, the series of these probabilities diverges. By independence and the second Borel--Cantelli
lemma, almost surely,
\[
V_j\ge(1-\varepsilon')\sqrt{\frac{m_j\LL n_j}2}\qquad\text{for infinitely many }j.
\]

The Hartman--Wintner law of the iterated logarithm (Input~\ref{inp:hw}) gives, almost surely, for all sufficiently
large $j$,
\[
Z_{n_{j-1}}\ge-(1+\varepsilon')\sqrt{\frac{n_{j-1}\LL n_{j-1}}2}.
\]
Since $Z_{n_j}=V_j+Z_{n_{j-1}}$ and $\LL n_{j-1}\le\LL n_j$, it follows that, almost surely, for infinitely many $j$,
\[
c_{n_j}\ge\sqrt{\frac{\LL n_j}2}\left[(1-\varepsilon')\sqrt{\frac{m_j}{n_j}}-(1+\varepsilon')\sqrt{\frac{n_{j-1}}{n_j}}\right].
\]
Now $n_{j-1}/n_j\to\theta^{-1}$ and $m_j/n_j\to1-\theta^{-1}$. Since $\sqrt{1-\theta^{-1}}+\theta^{-1/2}\le2$, the
bracket tends to
\[
\kappa_\theta-\varepsilon'\bigl(\sqrt{1-\theta^{-1}}+\theta^{-1/2}\bigr)\ge\kappa_\theta-2\varepsilon'
=(1-\varepsilon/2)\kappa_\theta.
\]
Since $\kappa_\theta>0$, the bracket exceeds $(1-\varepsilon)\kappa_\theta$ for all sufficiently large $j$. Thus
$c_{n_j}\ge c_\theta\sqrt{\LL n_j}$ for infinitely many $j$, almost surely.
\end{proof}

\bibliographystyle{abbrv}
\bibliography{BKSW_2026_F}

@misc{AB16,
	archiveprefix = {arXiv},
	author = {Ahidar-Coutrix, Adil and Berthet, Philippe},
	howpublished = {Preprint, arXiv:1607.02604},
	eprint = {1607.02604},
	primaryclass = {math.ST},
	title = {Convergence of Multivariate Quantile Surfaces},
	url = {https://arxiv.org/abs/1607.02604},
	year = {2016}}

@inproceedings{XNW22,
	author = {Xi, Jiaqi and Niles-Weed, Jonathan},
	booktitle = {Advances in Neural Information Processing Systems},
	doi = {10.52202/068431-1015},
	pages = {13961--13973},
	title = {Distributional Convergence of the Sliced {W}asserstein Process},
	url = {https://arxiv.org/abs/2206.00156},
	volume = {35},
	year = {2022}}

@article{CFS13,
	author = {Chen, Louis H. Y. and Fang, Xiao and Shao, Qi-Man},
	date = {2013/1/1},
	doi = {10.1214/12-AOP746},
	journal = {The Annals of Probability},
	number = {1},
	pages = {262--293},
	title = {From {S}tein identities to moderate deviations},
	url = {https://doi.org/10.1214/12-AOP746},
	volume = {41},
	year = {2013}}

@book{Pet75,
	address = {Berlin; New York},
	author = {Petrov, Valentin V.},
	doi = {10.1007/978-3-642-65809-9},
	publisher = {Springer-Verlag},
	series = {Ergebnisse der Mathematik und ihrer Grenzgebiete},
	title = {Sums of Independent Random Variables},
	volume = {82},
	year = {1975}}

@article{Gor41,
	author = {Gordon, Robert D.},
	date = {1941/9/1},
	doi = {10.1214/aoms/1177731721},
	journal = {The Annals of Mathematical Statistics},
	number = {3},
	pages = {364--366},
	title = {Values of {M}ills' Ratio of Area to Bounding Ordinate and of the Normal Probability Integral for Large Values of the Argument},
	url = {https://doi.org/10.1214/aoms/1177731721},
	volume = {12},
	year = {1941}}

@article{HW41,
	author = {Hartman, Philip and Wintner, Aurel},
	doi = {10.2307/2371287},
	journal = {American Journal of Mathematics},
	number = {1},
	pages = {169--176},
	publisher = {Johns Hopkins University Press},
	title = {On the Law of the Iterated Logarithm},
	url = {http://www.jstor.org/stable/2371287},
	volume = {63},
	year = {1941}}

@article{Stu82,
	author = {Stute, Winfried},
	date = {1982/2/1},
	doi = {10.1214/aop/1176993915},
	journal = {The Annals of Probability},
	number = {1},
	pages = {86--107},
	title = {The Oscillation Behavior of Empirical Processes},
	url = {https://doi.org/10.1214/aop/1176993915},
	volume = {10},
	year = {1982}}

@book{VW96,
	address = {New York},
	author = {van der Vaart, Aad W. and Wellner, Jon A.},
	isbn = {978-0-387-94640-5},
	publisher = {Springer-Verlag},
	series = {Springer Series in Statistics},
	title = {Weak Convergence and Empirical Processes: With Applications to Statistics},
	year = {1996}}

@inproceedings{Tuk75,
	address = {Montreal, Canada},
	author = {Tukey, John W.},
	booktitle = {Proceedings of the International Congress of Mathematicians, Vancouver, 1974},
	pages = {523--531},
	publisher = {Canadian Mathematical Congress},
	title = {Mathematics and the Picturing of Data},
	volume = {2},
	year = {1975}}

@article{Stu84,
	author = {Stute, Winfried},
	date = {1984/5/1},
	doi = {10.1214/aop/1176993295},
	journal = {The Annals of Probability},
	number = {2},
	pages = {361--379},
	title = {The oscillation behavior of empirical processes: the multivariate case},
	url = {https://doi.org/10.1214/aop/1176993295},
	volume = {12},
	year = {1984}}

@article{Sho82,
	author = {Shorack, Galen R.},
	date = {1982/09/01},
	doi = {10.1007/BF00539836},
	isbn = {1432-2064},
	journal = {Zeitschrift f{\"u}r Wahrscheinlichkeitstheorie und Verwandte Gebiete},
	number = {3},
	pages = {369--373},
	title = {{K}iefer's theorem via the {H}ungarian construction},
	url = {https://doi.org/10.1007/BF00539836},
	volume = {61},
	year = {1982}}

@inproceedings{RPDB12,
	address = {Berlin},
	author = {Rabin, Julien and Peyr{\'e}, Gabriel and Delon, Julie and Bernot, Marc},
	booktitle = {Scale Space and Variational Methods in Computer Vision},
	isbn = {978-3-642-24785-9},
	pages = {435--446},
	publisher = {Springer},
	volume = {6667},
	series = {Lecture Notes in Computer Science},
	title = {Wasserstein Barycenter and Its Application to Texture Mixing},
	year = {2012}}

@inproceedings{McD89,
	author = {McDiarmid, Colin},
	booktitle = {Surveys in Combinatorics, 1989: Invited Papers at the Twelfth British Combinatorial Conference},
	editor = {Siemons, J.},
	pages = {148--188},
	address = {Cambridge},
	publisher = {Cambridge University Press},
	series = {London Mathematical Society Lecture Note Series},
	volume = {141},
	title = {On the method of bounded differences},
	year = {1989}}

@article{KZ16,
	author = {Kuelbs, James and Zinn, Joel},
	doi = {10.1016/j.spa.2016.04.011},
	issn = {0304-4149},
	journal = {Stochastic Processes and their Applications},
	number = {12},
	pages = {3681-3700},
	title = {Convergence of quantile and depth regions},
	url = {https://www.sciencedirect.com/science/article/pii/S0304414916300333},
	volume = {126},
	year = {2016}}

@article{KM12,
	author = {Kong, Linglong and Mizera, Ivan},
	doi = {10.5705/ss.2010.224},
	journal = {Statistica Sinica},
	number = {4},
	pages = {1589--1610},
	title = {Quantile tomography: using quantiles with multivariate data},
	volume = {22},
	year = {2012}}

@inproceedings{Kie70,
	address = {London-New York},
	author = {Kiefer, Jack},
	booktitle = {Nonparametric Techniques in Statistical Inference (Proc. Sympos., Indiana Univ., Bloomington, Ind., 1969)},
	editor = {Puri, Madan Lal},
	mrnumber = {277071},
	pages = {299--319},
	publisher = {Cambridge University Press},
	title = {Deviations between the sample quantile process and the sample $\mathrm{df}$},
	year = {1970}}

@article{Kie67,
	author = {Kiefer, Jack},
	doi = {10.1214/aoms/1177698690},
	journal = {The Annals of Mathematical Statistics},
	number = {5},
	pages = {1323--1342},
	publisher = {Institute of Mathematical Statistics},
	title = {On {B}ahadur's representation of sample quantiles},
	url = {https://doi.org/10.1214/aoms/1177698690},
	volume = {38},
	year = {1967}}

@article{KM18,
	author = {Kevei, P{\'e}ter and Mason, David M.},
	date = {2018/03/01},
	doi = {10.1007/s10998-017-0214-z},
	isbn = {1588-2829},
	journal = {Periodica Mathematica Hungarica},
	number = {1},
	pages = {95--113},
	title = {{B}ahadur--{K}iefer representations for time dependent quantile processes},
	url = {https://doi.org/10.1007/s10998-017-0214-z},
	volume = {76},
	year = {2018}}

@article{Hau95,
	author = {Haussler, David},
	doi = {10.1016/0097-3165(95)90052-7},
	issn = {0097-3165},
	journal = {Journal of Combinatorial Theory, Series A},
	number = {2},
	pages = {217-232},
	title = {Sphere packing numbers for subsets of the {B}oolean $n$-cube with bounded {V}apnik--{C}hervonenkis dimension},
	url = {https://www.sciencedirect.com/science/article/pii/0097316595900527},
	volume = {69},
	year = {1995}}

@article{GG01,
	author = {Gin{\'e}, Evarist and Guillou, Armelle},
	doi = {10.1016/S0246-0203(01)01081-0},
	issn = {0246-0203},
	journal = {Annales de l'Institut Henri Poincar{\'e} (B) Probability and Statistics},
	number = {4},
	pages = {503-522},
	title = {On consistency of kernel density estimators for randomly censored data: rates holding uniformly over adaptive intervals},
	url = {https://www.sciencedirect.com/science/article/pii/S0246020301010810},
	volume = {37},
	year = {2001}}

@article{Ein96,
	author = {Einmahl, John H. J.},
	doi = {10.1214/aop/1042644730},
	journal = {The Annals of Probability},
	number = {1},
	pages = {526--531},
	publisher = {Institute of Mathematical Statistics},
	title = {A short and elementary proof of the main {B}ahadur--{K}iefer theorem},
	url = {https://doi.org/10.1214/aop/1042644730},
	volume = {24},
	year = {1996}}

@article{DM90,
	author = {Deheuvels, Paul and Mason, David M.},
	doi = {10.1214/aop/1176990852},
	journal = {The Annals of Probability},
	number = {2},
	pages = {669--697},
	publisher = {Institute of Mathematical Statistics},
	title = {{B}ahadur--{K}iefer-type processes},
	url = {https://doi.org/10.1214/aop/1176990852},
	volume = {18},
	year = {1990}}

@article{Deh09,
	author = {Deheuvels, Paul},
	date = {2009/12/01},
	doi = {10.1007/s10958-009-9681-y},
	isbn = {1573-8795},
	journal = {Journal of Mathematical Sciences},
	number = {4},
	pages = {382--398},
	title = {A multivariate {B}ahadur--{K}iefer representation for the empirical copula process},
	url = {https://doi.org/10.1007/s10958-009-9681-y},
	volume = {163},
	year = {2009}}

@book{dlPG99,
	address = {New York},
	author = {de la Pe{\~n}a, V{\'\i}ctor H. and Gin{\'e}, Evarist},
	doi = {10.1007/978-1-4612-0537-1},
	isbn = {978-0-387-98616-6},
	pages = {xv+392},
	publisher = {Springer},
	series = {Probability and Its Applications},
	subtitle = {Randomly Stopped Processes, U-Statistics and Processes, Martingales and Beyond},
	title = {Decoupling: From Dependence to Independence},
	year = {1999}}

@article{Bou02,
	author = {Bousquet, Olivier},
	doi = {10.1016/S1631-073X(02)02292-6},
	issn = {1631-073X},
	journal = {Comptes Rendus Math{\'e}matique},
	number = {6},
	pages = {495-500},
	title = {A {B}ennett concentration inequality and its application to suprema of empirical processes},
	url = {https://www.sciencedirect.com/science/article/pii/S1631073X02022926},
	volume = {334},
	year = {2002}}

@article{BRPP15,
	author = {Bonneel, Nicolas and Rabin, Julien and Peyr{\'e}, Gabriel and Pfister, Hanspeter},
	date = {2015/01/01},
	doi = {10.1007/s10851-014-0506-3},
	isbn = {1573-7683},
	journal = {Journal of Mathematical Imaging and Vision},
	number = {1},
	pages = {22--45},
	title = {Sliced and {R}adon {W}asserstein barycenters of measures},
	url = {https://doi.org/10.1007/s10851-014-0506-3},
	volume = {51},
	year = {2015}}

@book{BLM13,
	author = {Boucheron, St{\'e}phane and Lugosi, G{\'a}bor and Massart, Pascal},
	doi = {10.1093/acprof:oso/9780199535255.001.0001},
	isbn = {9780199535255},
	publisher = {Oxford University Press},
	title = {Concentration Inequalities: A Nonasymptotic Theory of Independence},
	url = {https://doi.org/10.1093/acprof:oso/9780199535255.001.0001},
	year = {2013}}

@article{Bah66,
	author = {Bahadur, Raghu Raj},
	doi = {10.1214/aoms/1177699450},
	journal = {The Annals of Mathematical Statistics},
	number = {3},
	pages = {577--580},
	publisher = {Institute of Mathematical Statistics},
	title = {A note on quantiles in large samples},
	url = {https://doi.org/10.1214/aoms/1177699450},
	volume = {37},
	year = {1966}}

@article{Ale87,
	author = {Alexander, Kenneth S.},
	date = {1987/07/01},
	doi = {10.1007/BF00318708},
	isbn = {1432-2064},
	journal = {Probability Theory and Related Fields},
	number = {3},
	pages = {379--423},
	title = {Rates of growth and sample moduli for weighted empirical processes indexed by sets},
	url = {https://doi.org/10.1007/BF00318708},
	volume = {75},
	year = {1987}}

@article{IMT25,
	author = {Ilienko, Andrii and Molchanov, Ilya and Turin, Riccardo},
	title = {Strong limit theorems for empirical halfspace depth trimmed regions},
	journal = {Bernoulli},
	volume = {31},
	number = {1},
	pages = {816--841},
	year = {2025},
	doi = {10.3150/24-BEJ1751}}

@article{HdBCM21,
	author = {Hallin, Marc and del Barrio, Eustasio and Cuesta-Albertos, Juan and Matr{\'a}n, Carlos},
	title = {Distribution and quantile functions, ranks and signs in dimension {$d$}: a measure transportation approach},
	journal = {The Annals of Statistics},
	volume = {49},
	number = {2},
	pages = {1139--1165},
	year = {2021},
	doi = {10.1214/20-AOS1996}}

@article{GS22,
	author = {Ghosal, Promit and Sen, Bodhisattva},
	title = {Multivariate ranks and quantiles using optimal transport: consistency, rates and nonparametric testing},
	journal = {The Annals of Statistics},
	volume = {50},
	number = {2},
	pages = {1012--1037},
	year = {2022},
	doi = {10.1214/21-AOS2136}}

@article{MBW22,
	author = {Manole, Tudor and Balakrishnan, Sivaraman and Wasserman, Larry},
	title = {Minimax confidence intervals for the {S}liced {W}asserstein distance},
	journal = {Electronic Journal of Statistics},
	volume = {16},
	number = {1},
	pages = {2252--2345},
	year = {2022},
	doi = {10.1214/22-EJS2001}}

@inproceedings{NSGK22,
	author = {Nietert, Sloan and Sadhu, Ritwik and Goldfeld, Ziv and Kato, Kengo},
	title = {Statistical, robustness, and computational guarantees for sliced {W}asserstein distances},
	booktitle = {Advances in Neural Information Processing Systems},
	volume = {35},
	pages = {28179--28193},
	year = {2022},
	doi = {10.52202/068431-2043}}

\end{document}